\documentclass[11pt]{report}

\PassOptionsToPackage{hypertexnames=false}{hyperref}
\usepackage{upennstyle} 
\usepackage[numbers,nonamebreak]{natbib}
\usepackage{lmodern,microtype,needspace}
\AddToHook{cmd/section/before}{\Needspace{6\baselineskip}}
\AddToHook{cmd/subsection/before}{\Needspace{4\baselineskip}}
\AddToHook{cmd/subsubsection/before}{\Needspace{5\baselineskip}\phantomsection}
\usepackage{xcolor,tikz}
\definecolor{ink}{HTML}{193D58}
\definecolor{tealblue}{HTML}{00665F}
\definecolor{clay}{HTML}{A04021}
\usetikzlibrary{arrows.meta,decorations.markings}
\tikzset{
  bubblepic/.style={font=\small, line cap=round,line join=round,
    text=ink,>=Stealth,baseline=(current bounding box.center),
    every node/.style={inner sep=2.1pt}},
  freeedge/.style={draw=ink,line width=.9pt},
  seamline/.style={draw=tealblue,line width=1.35pt},
  insideedge/.style={draw=clay,line width=1.12pt},
  guide/.style={draw=ink!78,line width=.55pt,densely dashed},
  action/.style={-{Stealth[length=5.3pt]},draw=ink,line width=.72pt},
  along/.style={postaction={decorate},decoration={markings,
    mark=at position #1 with {\arrow{Stealth[length=5.9pt,width=5.1pt]}}}},
  contact/.style={fill=ink,circle,inner sep=1.68pt},
  bulkpt/.style={fill=clay,circle,inner sep=1.65pt},
  vertex/.style={circle,fill=white,draw=ink,line width=.78pt,inner sep=1.22pt},
  flabel/.style={font=\footnotesize\sffamily},
  region/.style={fill=tealblue!7},
  innermost/.style={fill=clay!7}}
\newcommand{\onebubble}[1]{%
  \path[seamline,region,along=.32]
    (0,0) .. controls (.71,.21) and (1.31,.94) .. (.8,1.57)
          .. controls (.31,2.24) and (-1.12,1.89) .. (-.99,1.06)
          .. controls (-.91,.49) and (-.32,.47) .. (0,0);
  \draw[freeedge] (-1.62,0)--(1.62,0);
  \node[contact,label=below:{$#1$}] at (0,0) {};}

\newcommand{\exteriorpic}[4]{%
  \path[fill=ink!4] (0,.99) circle (.99);
  \draw[freeedge] (0,1.98) arc (90:270:.99);
  \draw[seamline,along=.36] (0,1.98) arc (90:-90:.99);
  \node[contact,label=above:{$#1$}] at (0,1.98) {};
  \node[contact,label=below:{$#2$}] at (0,0) {};
  \node at (0,.99) {$W$};
  \node[left] at (-1.02,.99) {#3};
  \node[right] at (1.02,.99) {$#4$};}

\newcommand{\cutfigure}{%
\begin{tikzpicture}[bubblepic]
  \onebubble{0}
  \node[bulkpt,label=right:{$i$}] at (0,1.04) {};
  \node at (-1.44,1) {$W$};
  \node[right] at (1.12,1.42) {$\eta$};
  \draw[action] (1.87,.99)--node[above,flabel]{cut} (3.21,.99);
  \begin{scope}[xshift=5.23cm]
    \exteriorpic{0^+}{0^-}{\footnotesize\sffamily free}{\ell}
  \end{scope}
  \node at (7.26,.99) {$\times$};
  \begin{scope}[xshift=9.17cm]
    \path[seamline,region,along=.19] (0,0) arc (-90:270:.99);
    \node[contact,label=below:{$0$}] at (0,0) {};
    \node[bulkpt,label=right:{$i$}] at (0,.99) {};
    \node[left] at (-1.02,.99) {$\ell$};
  \end{scope}
\end{tikzpicture}}

\newcommand{\uniformfigure}{%
\begin{tikzpicture}[bubblepic]
  \onebubble{0}
  \node at (0,1) {$2$};
  \node at (-1.41,1) {$W$};
  \draw[action] (2.06,.96)--node[above] {$f\in\conf(\mathbb H)$}
    node[below] {$p=f(0)$} (5.68,.96);
  \begin{scope}[xshift=7.76cm]
    \onebubble{p}
    \node[right] at (1.14,1.39) {$\eta$};
    \node at (-1.4,1) {$\phi$};
  \end{scope}
\end{tikzpicture}}

\newcommand{\limitfigure}{%
\begin{tikzpicture}[bubblepic]
  \draw[freeedge] (-1.64,0)--(2.4,0);
  \draw[insideedge] (0,0)--(.72,0);
  \draw[guide] (1.15,0) arc (0:180:1.15);
  \node[left] at (-1.05,.47) {$S$};
  \draw[seamline,along=.44] (.72,0)
     .. controls (1.97,1.29) and (.34,2.39) .. (-.54,1.78)
     .. controls (-1.29,1.18) and (-.66,.44) .. (0,0);
  \node[contact,label=below:{$0$}] at (0,0) {};
  \node[contact,label=below:{$\varepsilon$}] at (.72,0) {};
  \draw[clay,line width=.65pt] (.96,-.045)--(1.48,-.36);
  \node[vertex,draw=clay] at (.93,0) {};
  \node[right] at (1.46,-.38) {$\varepsilon^+$};
  \draw[action] (2.77,.99)--node[above] {$\varepsilon\downarrow0$}
    node[below,flabel] {weak limit} (5.35,.99);
  \begin{scope}[xshift=7.42cm]
    \onebubble{0}
    \draw[guide] (1.15,0) arc (0:180:1.15);
    \node[left] at (-1.05,.47) {$S$};
  \end{scope}
\end{tikzpicture}}

\newcommand{\arcfigure}{%
\begin{tikzpicture}[bubblepic]
  \path[region] (-.64,0) arc (180:0:1.01 and 1.94) -- cycle;
  \draw[freeedge] (-1.75,0)--(-.64,0) (1.38,0)--(2.34,0);
  \draw[insideedge,along=.54] (-.64,0)--(1.38,0);
  \node[below] at (.37,-.06) {$b$};
  \draw[seamline,along=.58] (1.38,0) arc (0:180:1.01 and 1.94);
  \node[contact,label=below:{$0$}] at (-.64,0) {};
  \node[contact,label=below:{$r$}] at (1.38,0) {};
  \node[bulkpt,label=right:{$i$}] at (0,.85) {};
  \node at (-1.18,.29) {$A$};
  \node at (1.56,1.34) {$p$};
  \draw[action] (2.36,.99)--node[above,flabel]{cut} (3.63,.99);
  \begin{scope}[xshift=5.53cm]
    \exteriorpic{r}{0}{$A$}{p}
  \end{scope}
  \node at (7.60,.99) {$\times$};
  \begin{scope}[xshift=9.64cm]
    \path[region] (0,.99) circle (.99);
    \draw[seamline,along=.36] (0,1.98) arc (90:270:.99);
    \draw[insideedge,along=.46] (0,0) arc (-90:90:.99);
    \node[bulkpt,label=right:{$i$}] at (-.07,.99) {};
    \node[left] at (-1.02,.99) {$p$};
    \node[right] at (1.02,.99) {$b$};
    \node[contact,label=below:{$0$}] at (0,0) {};
    \node[contact,label=above:{$r$}] at (0,1.98) {};
  \end{scope}
\end{tikzpicture}}

\newcommand{\beadfigure}{%
\begin{tikzpicture}[bubblepic]
  \path[region] (0,1.7) .. controls (.29,-.36) and (3.21,-.36) ..
    (3.5,1.7) -- cycle;
  \draw[freeedge,along=.55] (0,1.7)--(3.5,1.7);
  \draw[seamline,along=.54] (0,1.7) .. controls (.29,-.36) and
     (3.21,-.36) .. (3.5,1.7);
  \node[above] at (1.75,1.76) {$X_n(I_{nj})$};
  \node[below] at (1.75,.11) {$S_n(J_{nj})$};
  \node[contact] at (0,1.7) {};
  \node[contact] at (3.5,1.7) {};
  \node at (1.75,.98) {bead $j$};
  \begin{scope}[xshift=5.88cm]
    \fill[ink!7] (1.12,1.7)--(4.06,1.7)--(5.1,.16)--(2.95,.16)--cycle;
    \draw[guide] (1.12,1.7)--(2.95,.16) (4.06,1.7)--(5.1,.16);
    \foreach \y in {.16,1.7}{
      \draw[ink!60,line width=.69pt] (0,\y)--(6.11,\y);
      \foreach \x in {0,6.11}{\draw[ink] (\x,\y) ++(0,-.07)--++(0,.14);}
      \node[left] at (0,\y) {$0$};
      \node[right] at (6.11,\y) {$1$};}
    \node[left,flabel] at (-.47,1.7) {free};
    \node[left,flabel] at (-.47,.16) {seam};
    \draw[freeedge,line width=1.7pt] (1.12,1.7)--(4.06,1.7);
    \draw[seamline,line width=1.7pt] (2.95,.16)--(5.10,.16);
    \node[contact,label=above:{$a$}] at (1.12,1.7) {};
    \node[contact,label=above:{$a'$}] at (4.06,1.7) {};
    \node[contact,label=below:{$d$}] at (2.95,.16) {};
    \node[contact,label=below:{$d'$}] at (5.10,.16) {};
    \node[above] at (2.59,1.75) {$I_{nj}$};
    \node[below] at (4.02,.11) {$J_{nj}$};
  \end{scope}
\end{tikzpicture}}

\newcommand{\twosidesfigure}{%
\begin{tikzpicture}[bubblepic]
  \def\oldtop{(0,1) .. controls (.51,2.12) and (1.02,2.12) .. (2.1,2.12)
      --(8.30,2.12) .. controls (9.38,2.12) and (9.89,2.12) .. (10.4,1)}
  \def\oldbottom{(0,1) .. controls (.51,-.12) and (1.02,-.12) .. (2.1,-.12)
      --(8.3,-.12) .. controls (9.38,-.12) and (9.89,-.12) .. (10.4,1)}
  \def\newchord{(0,1) .. controls (.98,.48) and (1.86,2.12) .. (2.76,2.12)
      .. controls (3.92,2.12) and (4.19,-.12) .. (5.2,-.12)
      .. controls (6.21,-.12) and (6.48,2.12) .. (7.64,2.12)
      .. controls (8.55,2.12) and (9.42,.48) .. (10.4,1)}
  \path[region,even odd rule] \oldtop -- cycle \newchord -- cycle;
  \path[fill=ink!4,even odd rule] \oldbottom -- cycle \newchord -- cycle;
  \draw[insideedge] \oldtop;
  \draw[freeedge] \oldbottom;
  \draw[seamline,along=.38] \newchord;
  \foreach \pt in {(0,1),(2.76,2.12),(5.2,-.12),(7.64,2.12),(10.4,1)}
     \node[contact] at \pt {};
  \node[above] at (1.72,2.15) {$\eta_I$};
  \node at (5.2,1.26) {$D$};
  \node at (2.61,.74) {$O$};
  \node at (7.79,.74) {$O$};
  \node[above,flabel] at (5.2,2.47) {one gap on the inner side};
  \draw[ink!80,line width=.55pt] (2.76,2.33)--(2.76,2.48)--(7.64,2.48)--(7.64,2.33);
  \node[below,flabel] at (5.2,-.31) {ambient boundary};
  \node[tealblue] at (9.04,.51) {$\eta_O$};
  \draw[tealblue,line width=.52pt] (9.04,.73)--(9.04,1.12);
\end{tikzpicture}}

\newcommand{\erasedfigure}{%
\begin{tikzpicture}[bubblepic]
  \onebubble{0}
  \path[insideedge,innermost] (0,0)
    .. controls (.70,.56) and (.96,1.24) .. (0,1.24)
    .. controls (-.68,1.24) and (-.23,.54) .. (0,0);
  \node[contact] at (0,0) {};
  \node at (0,1.54) {$w$};
  \node at (-1.39,.99) {$W_1$};
  \node[bulkpt,label=right:{$i$}] at (.06,.76) {};
  \draw[action] (1.56,1)--node[above,flabel] {forget $\eta_I$} (3.37,1);
  \begin{scope}[xshift=5.31cm]
    \onebubble{0}
    \node[bulkpt,label=right:{$i$}] at (0,1.26) {};
    \node at (0,.64) {$W$};
    \node at (-1.4,.99) {$W_1$};
  \end{scope}
  \draw[action] (6.95,1)--node[above,flabel]{erase $i$}
    node[below,flabel]{re-embed} (9.14,1);
  \begin{scope}[xshift=11.12cm]
    \onebubble{p}
    \node at (0,1) {$W$};
    \node at (-1.42,1) {$W_1$};
    \node[right] at (1.12,1.44) {$\eta_O$};
  \end{scope}
\end{tikzpicture}}

\newcommand{\nestedfigure}{%
\begin{tikzpicture}[bubblepic]
  \foreach \shift in {0,6.57}{
    \begin{scope}[xshift=\shift cm]
      \draw[freeedge] (-2.26,0)--(2.26,0);
      \path[seamline,region] (0,0)
        .. controls (2.33,.38) and (2.24,2.68) .. (0,2.68)
        .. controls (-2.24,2.68) and (-2.33,.38) .. (0,0);
      \ifdim\shift pt=0pt
        \path[insideedge,innermost] (0,0)
          .. controls (1.06,.46) and (1.44,1.65) .. (0,1.65)
          .. controls (-1.44,1.65) and (-1.06,.46) .. (0,0);
        \node at (0,2.15) {$W_1$};
        \node[clay] at (.48,1.22) {$\ell$};
        \node[below,flabel] at (0,-.55) {$W_1\ge\kappa/2$};
      \else
        \path[insideedge,innermost] (0,0)
          .. controls (1.28,.61) and (1.36,2.68) .. (0,2.68)
          .. controls (-1.36,2.68) and (-1.28,.61) .. (0,0);
        \node[contact] at (0,2.68) {};
        \node[clay] at (.66,1.37) {$\ell$};
        \draw[ink,line width=.56pt] (1.32,1.21)--(2.05,1.50) node[right] {$W_1$};
        \node[below,flabel] at (0,-.55) {$0<W_1<\kappa/2$};
      \fi
      \node[contact,label=below:{$0$}] at (0,0) {};
      \node at (0,.85) {$W$};
      \node at (-2.14,1.31) {$W_2$};
      \node[tealblue] at (1.75,2.20) {$r$};
    \end{scope}}
\end{tikzpicture}}

\newcommand{\cyclefigure}{%
\begin{tikzpicture}[bubblepic]
  \begin{scope}
    \path[fill=ink!4] (72:1.31) \foreach \s in {108,144,...,396}{--(\s:1.31)} --cycle;
    \draw[freeedge] (72:1.31) \foreach \s in {108,144,...,288}{--(\s:1.31)};
    \draw[seamline,along=.36] (72:1.31) \foreach \s in {36,0,-36,-72}{--(\s:1.31)};
    \foreach \s in {0,36,...,324} \node[vertex] at (\s:1.31) {};
    \node[contact,label=above:{$a$}] at (72:1.31) {};
    \node[contact,label=below:{$b$}] at (-72:1.31) {};
    \node[left] at (-1.39,0) {$2j$};
    \node[right] at (1.39,0) {$2k$};
    \node[flabel] at (0,0) {outside};
  \end{scope}
  \node at (2.66,0) {$+$};
  \begin{scope}[xshift=4.67cm]
    \path[seamline,region,along=.375] (0,-1.1)--(1.1,0)--(0,1.1)--(-1.1,0)--cycle;
    \node[contact,label=below:{$c$}] at (0,-1.1) {};
    \foreach \s in {0,90,180}\node[vertex] at (\s:1.1) {};
    \node[above] at (0,1.17) {$2k$};
    \node[flabel] at (0,0) {inside};
  \end{scope}
  \draw[action] (6.16,0)--node[above,flabel]{glue} (7.86,0);
  \begin{scope}[xshift=9.81cm]
    \path[freeedge,fill=ink!4] (-90:1.52)
       \foreach \s in {-30,30,...,210}{--(\s:1.52)} --cycle;
    \foreach \s in {-30,30,...,210} \node[vertex] at (\s:1.52) {};
    \path[seamline,region,along=.375] (0,-1.52)--(.99,-.53)--(0,.46)--(-.99,-.53)--cycle;
    \foreach \pt in {(.99,-.53),(0,.46),(-.99,-.53)} \node[vertex] at \pt {};
    \node[contact,label=below:{$a\sim b\sim c$}] at (0,-1.52) {};
    \node at (0,-.53) {$2k$};
    \node[right] at (1.38,.36) {$2j$};
  \end{scope}
\end{tikzpicture}}

\newcommand{\chainfigure}{%
\begin{tikzpicture}[bubblepic]
  \draw[ink!70,line width=.69pt] (0,0)--(12,0);
  \draw[seamline] (1.4,0)--(10.6,0);
  \node[contact,label=above:{$0$}] at (0,0) {};
  \node[contact,label=above:{$1$}] at (12,0) {};
  \draw[insideedge,along=.53] (4.35,0)
      .. controls (3.87,1.37) and (5.82,1.54) .. (5.55,0);
  \draw[insideedge,densely dashed,along=.52] (5.55,0)
      .. controls (5.37,-1.03) and (8.38,-1.29) .. (8.68,0);
  \draw[insideedge,along=.51] (8.68,0)
      .. controls (8.99,1.30) and (7.28,1.68) .. (7.31,0);
  \node[contact,label=below:{$u$}] at (4.35,0) {};
  \node[contact,label=below:{$v$}] at (7.31,0) {};
  \node[vertex,draw=clay,label=above right:{$s_1$}] at (5.55,0) {};
  \node[vertex,draw=clay,label=above right:{$s_2$}] at (8.68,0) {};
  \node[flabel] at (1.64,.62) {first side};
  \node[flabel] at (1.64,-.59) {second side};
  \foreach \x/\z/\y/\tag in {4/8/-1.13/J,2.8/9.2/-1.59/K,1.4/10.6/-2.05/I}{
     \draw[ink!83,line width=.63pt] (\x,\y)++(0,.08)--++(0,-.16)
       (\x,\y)--node[midway,fill=white,inner sep=1.1pt]{$\tag$}(\z,\y)
       ++(0,.08)--++(0,-.16);}
\end{tikzpicture}}

\newcommand{\stripfigure}{%
\begin{tikzpicture}[bubblepic]
  \fill[ink!3] (-2.15,0) rectangle (2.15,1.96);
  \draw[insideedge,along=.84] (-2.15,1.96)--(2.15,1.96);
  \draw[freeedge,along=.84] (-2.15,0)--(2.15,0);
  \draw[seamline,along=.39] (0,0)--(0,1.96);
  \node[contact,label=above:{$i\pi$}] at (0,1.96) {};
  \node[contact,label=below:{$0$}] at (0,0) {};
  \node[bulkpt,label=right:{$i\theta$}] at (0,1.307) {};
  \node at (-1.74,.96) {$-\infty$};
  \node at (1.72,.96) {$+\infty$};
  \node at (-.81,1.4) {$\mathcal S$};
  \draw[action] (2.57,1)--node[above] {$z\mapsto e^z$} (4.96,1);
  \begin{scope}[xshift=7.79cm]
    \draw[insideedge,along=.25] (0,0)--(-2.49,0);
    \draw[freeedge,along=.89] (0,0)--(2.49,0);
    \draw[seamline,along=.38] (1.39,0) arc (0:180:1.39);
    \node[contact,label=below:{$-1$}] at (-1.39,0) {};
    \node[contact,label=below:{$1$}] at (1.39,0) {};
    \node[contact,label=below:{$0$}] at (0,0) {};
    \node[bulkpt,label=above left:{$e^{i\theta}$}] at (120:1.39) {};
    \node at (1.88,1.38) {$\mathbb H$};
  \end{scope}
\end{tikzpicture}}

\newcommand{\hullfigure}{%
\begin{tikzpicture}[bubblepic]
  \def\hullarc{(0,0) .. controls (-.47,1.65) and (2.12,1.43) .. (1.66,0)}
  \path[fill=tealblue!13] \hullarc --cycle;
  \draw[freeedge] (-1.24,0)--(3.35,0);
  \draw[seamline,along=.39] \hullarc
      .. controls (2.06,.31) and (3.1,.56) .. (2.71,1.31)
      .. controls (2.41,1.89) and (1.73,1.26) .. (1.48,1.96);
  \node[contact,label=below:{$0$}] at (0,0) {};
  \node[bulkpt,label=right:{$z$}] at (.63,.46) {};
  \node[contact,label=above:{$\eta(t)$}] at (1.48,1.96) {};
  \node at (-.36,1.53) {$\mathbb H\setminus K_t$};
  \draw[action] (3.68,.99)--node[above] {$g_t$} (5.88,.99);
  \begin{scope}[xshift=8.57cm]
    \draw[freeedge] (-2.22,0)--(2.22,0);
    \node[contact,label=below:{$W_t$}] at (.4,0) {};
    \node at (0,1.12) {$\mathbb H$};
  \end{scope}
\end{tikzpicture}}

\newcommand{\forcefigure}{%
\begin{tikzpicture}[bubblepic]
  \draw[freeedge] (-2.32,0)--(2.32,0);
  \draw[seamline] (0,0)--(0,1.84);
  \node[contact,label=above:{$2i\sqrt t$}] at (0,1.84) {};
  \node[contact] at (0,0) {};
  \draw[ink!85,line width=.55pt] (-.06,.06)--(-.78,.66) (.06,.06)--(.78,.66);
  \node[above left] at (-.72,.62) {$0^-$};
  \node[above right] at (.72,.62) {$0^+$};
  \draw[action] (2.56,1)--node[above] {$g_t$} (4.82,1);
  \begin{scope}[xshift=7.74cm]
    \draw[freeedge] (-2.55,0)--(2.55,0);
    \draw[seamline] (-1.65,0)--(1.65,0);
    \node[contact,label=above:{$V_t^-$},label=below:{$-2\sqrt t$}] at (-1.65,0) {};
    \node[contact,label=above:{$W_t$},label=below:{$0$}] at (0,0) {};
    \node[contact,label=above:{$V_t^+$},label=below:{$2\sqrt t$}] at (1.65,0) {};
    \node at (0,1.53) {$\mathbb H$};
  \end{scope}
\end{tikzpicture}}

\definecolor{thesisink}{HTML}{193D58}
\definecolor{thesiscite}{HTML}{00665F}
\hypersetup{linkcolor=thesisink,citecolor=thesiscite,urlcolor=thesiscite,
  bookmarksnumbered=true,pdfdisplaydoctitle=true,
  pdftitle={Topics in Random Conformal Geometry},
  pdfauthor={Da Wu},pdfsubject={Revised working dissertation}}
\title{Topics in Random Conformal Geometry: SLE Bubble Measures, Conformal Weldings of Liouville Quantum Gravity Surfaces, and Applications}
\author{Da Wu}
\gradgroup{Mathematics} 
\date{2023} 
\supervisor{Xin Sun}
\supervisortitle{Assistant Prof. of Mathematics}
\cosupervisor{Robin Pemantle} 
\cosupervisortitle{Merriam Term Prof. of Mathematics} 
\gradchair{Ron Donagi, Thomas A. Scott Professor of Mathematics}
\committee{Xin Sun, Assistant Professor of Mathematics}
\committee{Robin Pemantle, Merriam Term Professor of Mathematics}
\committee{Bhaswar Bhattacharya, Associate Professor of Statistics and Data Science} 
\authorlegal{Da Wu} 
\dedication{\textit{To my grandfather, Songnian Zou (1932--2023), for always asking me to not give up.}\par
\textit{To Kobe Bryant (1978-2020), for all the inspirations and memories in purple and gold.}
 } 
\acknowledgement{I would like to express my deepest gratitude to my thesis advisors, committee members, colleagues, friends and family for their unwavering support over the course of writing this dissertation.
\par
I am particularly grateful to Xin Sun for his patience, wisdom, and expertise. His insightful feedback and valuable suggestions have been invaluable in shaping my research and improving the quality of my work. Special thanks to Xin for inviting me to visit IAS in \textquotesingle 22 fall, where I am amazed by how much new math I can learn from those great minds during the afternoon tea time. 
\par
I am also deeply grateful to Robin Pemantle for giving me maximum freedom to work on various different topics, and for always keeping our math discussions fun and engaging. Talking math with Robin without blackboards on different occasions$\relbar$walking, sharing a ride to Temple, on Zoom, in office, etc.$\relbar$is something that I would surely miss.
\par
Special thanks are due to Dapeng Zhan, for explaining to me the constructions of $\sle_\kappa(\rho)$ bubbles using radial Bessel processes, which lay down the foundation of this thesis.  
\par
Special thanks to Morris Ang for pointing out a mistake in the early draft of this thesis, and for the helpful discussions regarding the uniform embedding of quantum surfaces. 
\par 
I certainly want to thank Reshma for all the help over the years, from my open house visit to graduation. Without you, the math department would've probably fallen apart already. 
\par 
Over the past five years, I had the pleasure of getting to know several faculty members in the Wharton Statistics Department: Bhaswar Bhattacharya, Tony Cai, Paul Shaman and Dylan Small (in alphabetical order). I am thankful for all the wonderful Statistics lectures, inspiring discussions on research, and invaluable professional advice. Special thanks are due to Paul Shaman for helping me improve the writing of my master's thesis.
\par 
As an undergraduate, I benefited greatly from the guidance of several professors in the McGill mathematics department: Henri Darmon, Vojkan Jaksic, Mikael Pichot and Maksym Radziwill (again, in alphabetical order). I especially thank Henri Darmon and Mikael Pichot for supervising me on the summer research project in \textquotesingle 17 and teaching me elliptic curves and modular forms. I also thank Vojkan Jaksic for teaching me all the Analysis courses $\&$ two topic courses on Entropy, and most importantly, letting me know the importance of Probability Theory. I thank Maksym Radziwill for his topic course on Analytic Number Theory, candid career advice, and encouraging me to work on ``concrete'' problems in graduate school.
\par 
Next, I would like to take a moment to express my sincerest gratitude to my friends scattered across the world:
\begin{itemize}
	\item Thank my officemates Yidi Wang and Marielle Ong for making 3N4A a warm and peaceful place to do math. We made it through all the ups and downs in graduate school.
	\item Thank Jingye Yang for all the fun stuff we did together, including murder mystery games, cats, and exploring cool restaurants in NYC and Philly.
	\item Thank Andy Zeng for the tabletop games, trips to Delaware to shop without tax, and the professional advice.
	\item Thank Jiajun for all the DOTA2 games, being a competent point guard in intramural basketball games (many double-digit wins!), and several road trips to New England and Washington, D.C.
	\item Thank Weiping for all the time (especially late night) we spent in libraries and taking me to the Orchestre Symphonique de Montr\'{e}al (OSM).
	\item Thank Jiakai Li for all the interesting discussions on math, brunches, all the memes that made us laugh so hard, and hosting my visit to Harvard in \textquotesingle 20.
	\item Thank my childhood friend Zihan Rui for all the fun times we spent on the basketball court since primary school (that's 20 years!), helping me build muscle since college, attending Kobe Bryant's last game against Boston Celtics  with me at Staples Center in \textquotesingle 16, and the road trip from Vegas to L.A. to San Francisco in \textquotesingle 19.
\end{itemize}
There are really too many names and too many things that I want to share. Please forgive me, but there is no way that I can write it all down in this limited space. Thank you all for your camaraderie, support, and long-lasting friendship. I am glad to have you guys in my life.
\par
Lastly, I would like to thank my family, including our newest member Riki, for their endless support and encouragements. Their love and belief in me have been a constant source of inspiration and motivation.
\par
Best of luck to all.
\begin{flushright}
	Da Wu\\
Philadelphia, PA\\
02/26/2023
\end{flushright}
} 
\abstract{How does a boundary-rooted Schramm--Loewner evolution
(SLE) bubble divide a Liouville quantum gravity surface?
For $0<\kappa=\gamma^2<4$ and $\rho>-2$, we condition the bubble
to surround a bulk mark. For a suitable independent field, the
interior is an ordinary marked quantum disk and the exterior has
weight $W=\rho+2$. Their measures combine by matching the interior
perimeter to one exterior side. We obtain the cut by averaging a
chordal welding over the logarithm of a shrinking boundary length.
We track both sides of each exterior component and use separated
boundary samples and Dirichlet energy estimates when $W\ge\kappa$.
Forgetting the mark gives a welding in law. We also change the
interior weight by a second cut and show why the field and loop
can no longer remain independent after inverse-area erasure for
interior weight above two. We derive a two-force limit for
nonnegative inner force, conformal radius moments for ordinary
SLE and a bulk-boundary identity for thin exteriors. Finally, we
prove a metric scaling limit for a quadrangulated disk with a
simple cycle meeting its boundary at one vertex.}
\theoremstyle{plain}
\newtheorem{Th}{Theorem}[section]
\newtheorem{Lemma}[Th]{Lemma}
\newtheorem{Cor}[Th]{Corollary}
\newtheorem{Prop}[Th]{Proposition}
\theoremstyle{definition}
\newtheorem{Def}[Th]{Definition}
\newtheorem{rem}[Th]{Remark}

\newtheorem{Rem}[Th]{Remark}
\newtheorem{?}[Th]{Problem}

 \DeclareOldFontCommand{\rm}{\normalfont\rmfamily}{\mathrm}

\newcommand{\sph}{{\rm{sph}}}

\newcommand{\lo}{{\rm{loop}}}

\newcommand{\disk}{\mathrm{disk}}
\newcommand{\LF}{\mathrm{LF}}
\newcommand{\sle}{\mathrm{SLE}}
\newcommand{\qd}{\mathrm{QD}}
\newcommand{\qs}{\mathrm{QS}}

\newcommand{\bubble}{\mathrm{Bubble}}
\newcommand{\bub}{\mathrm{bubble}}

\newcommand{\conf}{\mathrm{conf}}
\newcommand{\cont}{\mathrm{Cont}}
\newcommand{\weld}{\mathrm{Weld}}

\newcommand{\rad}{\mathrm{rad}}

\begin{document}
\maketitle 
\setcounter{page}{2}
\makecopyright 
\makededication 
\newpage
\vspace*{\fill}
\begin{center}
{\large\bfseries Note on this edition}\\[.5em]
14 December 2026
\end{center}
\noindent
This is a research revision of my 2023 University of Pennsylvania
dissertation. The degree information and acknowledgments refer to the
original dissertation. The revisions include new proofs and results,
as well as references to work published since the defense.

Chapters 2 and 3 develop the background on random fields, quantum
surfaces and random curves. Chapters 1 and 4--6 share statements and
proofs with my revised paper \emph{The SLE Bubble Measure via Conformal
Welding of Quantum Surfaces} (arXiv:2302.13992). The two texts use
the same normalizations.

\medskip
\noindent\emph{Use of generative AI.}
For this revision I used OpenAI Codex to help develop and check proofs,
draft and edit text, prepare diagrams and verify references.
\par\vspace*{\fill}
\newpage
\makeabstract
\makeacknowledgement
\newpage
\tableofcontents
\clearpage \phantomsection \addcontentsline{toc}{chapter}{LIST OF ILLUSTRATIONS} \listoffigures 
\begin{mainf} 
\titleformat{\chapter}[display]{\large\centering\bfseries}{CHAPTER \thechapter}{0pt}{}
\chpt{INTRODUCTION}
What happens to a random interface when its two endpoints merge?
A chord joining two boundary points of a disk cuts the disk into
pieces. If the endpoints approach one another while the chord still
surrounds a fixed interior point, the limiting curve closes at a
boundary root. We call this curve a \emph{bubble}. This thesis asks
which random surfaces lie on its two sides and how to recover the
bubble by gluing them together.

Two theories describe the ingredients of this question. Schramm--Loewner
evolution (SLE) gives a conformally invariant law for an interface.
Liouville quantum gravity (LQG) equips a surface with random measures
of area and boundary length. In a \emph{conformal welding}, two boundary
arcs of equal quantum length are identified, starting from specified
ends and matching equal amounts of length. The image of the identified
arcs is the interface. For an account of how these ideas connect
random planar maps with conformal field theory, see the survey
of Holden and Sun \cite{HS26}.

Sheffield's quantum zipper \cite{She16} and the welding theory of
Duplantier, Miller and Sheffield \cite{DMS14} relate SLE to the
gluing of infinite-area quantum surfaces. For surfaces of finite
area, Ang, Holden and Sun obtained two geometries that help frame
our question. Welding one side of each of two marked disks gives a
chordal interface \cite[Theorem 2.2]{Weldisk}. Welding the entire boundaries of
two unmarked disks gives a loop on a sphere
\cite[Theorem 1.1]{SLEloopviawelding}.
A boundary bubble combines features of both constructions. The whole
boundary of the interior disk becomes the seam, while the exterior
retains a free boundary. The two ends of the seam meet at the root.

We use the following parameters throughout the welding argument.
\begin{equation}\label{parameters}
 0<\gamma<2,\quad\kappa=\gamma^2,\quad Q=2/\gamma+\gamma/2,\quad
 \beta_x=\gamma+(2-x)/\gamma,\quad \Delta_x=\tfrac{x}{2}(Q-x/2).
\end{equation}
Here $\beta_x$ converts a disk weight $x$ into a boundary charge,
whereas $\Delta_x$ is the conformal weight of a charge $x$.
The exterior disk has weight $W>0$ and the corresponding force
parameter of the curve is $\rho=W-2$.

Ang, R\'emy and Sun \cite[Theorem 4.1]{FZZ} obtained the cut law
at $W=\kappa/2$, with a marked point inside the bubble. Zhan
\cite[Theorem 3.10(ii)]{SLEbubble} constructed rooted bubble measures
by shrinking the Euclidean separation of chord endpoints. For the
welding problem we must also follow the field as the \emph{quantum
length} of a boundary arc tends to zero. The field determines that
length, so this limiting procedure changes the weighting of the field.
Section~\ref{sec: curve law} computes the resulting charge at the root.
An earlier account appears in \cite{Wu23}. For works with a linked
arXiv version, numbered citations throughout this thesis refer to
that version.
\section{Statements of the main results}\label{sec:main theorem} 
\subsection{SLE bubble measures via conformal weldings of quantum disks}\label{subsec: SLE bubble statements}
Let $\bubble_{\mathbb H}(p)$ consist of oriented simple loops in
$\overline{\mathbb H}$ rooted at $p\in\mathbb R$.
Write $D_\eta(p)$ for the bounded Jordan interior of $\eta$.
We orient the loop counterclockwise, so the interior is on the left.
If the trace meets the real line only at $p$, the exterior
$D_\eta(\infty)$ has two prime ends $p^-,p^+$ above $p$.
With additional boundary contacts we record all exterior components
in order along the real boundary, starting at the root. Their end
points are the ends of the respective boundary arcs. The collection
is a beaded surface.
Write $m_0=\sle_{\kappa,0}^{\bub}(\rho)$ for Zhan's rooted measure
\cite{SLEbubble}, with normalization fixed in
Definition~\ref{Def of rooted SLE bubble}.\par

\par
Write $\mathcal M^{\disk}_{0,2}(W)$ for the measure on
two-ended quantum disks of weight $W>0$. Its samples are single
disks for $W\ge\kappa/2$ and ordered chains of disks for $W<\kappa/2$
(Definitions~\ref{Def: thick quantum disk} and~\ref{Def: thin quantum disk}).
At $W=2$ the two ends are typical boundary length marks and the
measure is $\qd_{0,2}$ by \cite[Proposition 2.11]{FZZ}. The measures
$\qd_{0,1}$ and $\qd_{1,1}$ have one typical boundary mark and,
in the latter case, one typical area mark
(Definition~\ref{qd with arbitrary marked points}).
\par
For $j=0,1$ write $\qd_{j,1}=\int_0^\infty\qd_{j,1}(\ell)\,d\ell$.
The kernels are supported on perimeter $\ell$ and specified almost
everywhere by this disintegration. We specify the value at unit free
length for a two-sided disk by scaling in \eqref{scale-disk}. Similarly $\mathcal M^{\disk}_{0,2}(W;\cdot,\ell)$
fixes the length on the side to be joined. Welding identifies the two
arcs in opposite boundary orientations by matching quantum length.
\par 
To describe the welded surface in coordinates we use
Liouville conformal field theory (LCFT).
An \emph{insertion} prescribes a logarithmic singularity at a
marked point. The charge specifies its strength. We give the
conventions here and derive the factors in
Section~\ref{sec:prelim on LCFT}.
We write $P_{\mathbb H}$ for the free boundary Gaussian free field
normalized to have average zero on $\partial\mathbb D\cap\mathbb H$.
The Liouville field measure $\LF_{\mathbb H}$ adds the deterministic
background $-2Q\log|z|_+$ and integrates the additive constant $c$ with
density $e^{-Qc}dc$. The precise insertion factors appear in
Definition~\ref{Def one bulk one boundary}.
\par
For $p\in\mathbb R$ and $q\in\mathbb H$ let
$\bubble_{\mathbb H}(p,q)$ be the loops in $\bubble_{\mathbb H}(p)$
with $q\in D_\eta(p)$. Restricting the rooted measure at zero to
enclosure of $i$ and dividing by this event's mass gives a probability
on $\bubble_{\mathbb H}(0,i)$ by Corollary~\ref{conditional convergence lemma}.
\AddToHookNext{env/figure/after}{%
  \Needspace{3\baselineskip}%
  \AddToHookNext{env/Th/before}{\Needspace{5\baselineskip}}}
\begin{Th}[Pinned cut identity]\label{Conditional Welding}
Fix $W>0$, $0<\gamma<2$, $\kappa=\gamma^2$, $\rho=W-2$ and $v=\beta_{2W+2}$.
For a suitable constant $K_W\in(0,\infty)$ consider the product measure
\[
 K_W\LF_{\mathbb H}^{(\gamma,i),(v,0)}(d\phi)\,
 \sle_{\kappa,0}^{\bub}(\rho)(d\eta\mid i\in D_\eta(0)).
\]
Cut along the loop and record, in order, the exterior with its
two ends and the interior with bulk mark $i$ and boundary root $0$.
The image measure is
\begin{equation}\label{qs:conditionalwelding}
 \int_0^\infty\mathcal M^{\disk}_{0,2}(W;\cdot,\ell)
 \times\qd_{1,1}(\ell)\,d\ell .
\end{equation}
The free exterior boundary is the first length coordinate. The seam
is the second and has length $\ell$, the perimeter of the interior.
When $W<\kappa/2$ the exterior includes all its beads in order.
\end{Th}

\begin{figure}[htbp]
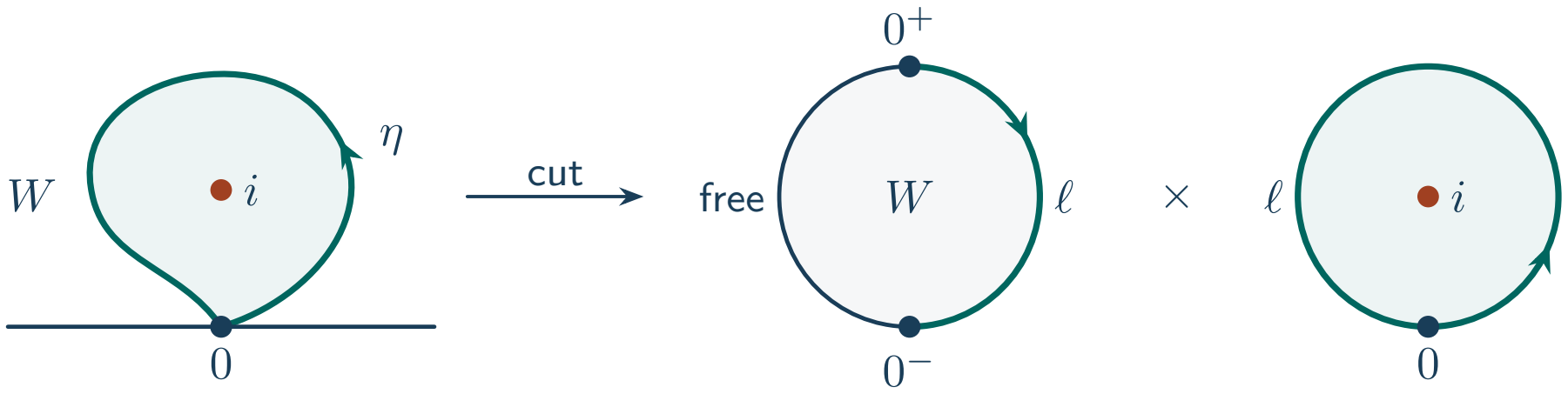

\centering\cutfigure
\caption[The two sides of the pinned cut]{Cutting along $\eta$
gives a weight-$W$ exterior and an ordinary interior with the
bulk mark. The arrows follow the same traversal of the seam,
of length $\ell$ on each disk. The exterior has two prime ends
over the root.}\label{fig: Main_welding_thm}
\end{figure}

Figure~\ref{fig: Main_welding_thm} shows a thick exterior.
We list its ends in the order $0^-,0^+$, opposite the direction of
the loop. The same convention orders the beads in the thin case. At
$W=\kappa/2$ we have $v=0$. The cut then characterizes the
loop law \cite[Theorem 4.1]{FZZ}. Here we identify it with
Zhan's conditioned law at force $\kappa/2-2$.
The proof starts by averaging over a
shrinking boundary arc in Section~\ref{sec: curve law}, and identifies
both cut surfaces in Section~\ref{sec:field law}. For $W\ge\kappa$ the total-length
moment used for the smaller weights is unavailable. We introduce a
separation condition on boundary samples in Section~\ref{sec:large-field}
and remove it by the uniform mass estimate \eqref{uniform-cut-error}.
The two boundary parametrizations in Lemma~\ref{closed-cuts}
identify the limiting beads. The tail bound \eqref{bead-tails}
controls components whose rank tends to infinity.

The second theorem reverses the cut and dispenses with the
bulk point. To interpret its statement, first choose a representative
of the welded surface and then integrate over its conformal images.
Write $\mathbf m_{\mathbb H}$ for Haar measure on the conformal automorphism
group of $\mathbb H$. Its action on fields is
\begin{equation}\label{eqn:equiv trans rule}
 f\bullet_\gamma\phi=\phi\circ f^{-1}+Q\log|(f^{-1})'| .
\end{equation}
Re-embedding moves the marks and the curve by the same map.
For $j=0,1$ write $\mathcal P_j$ for the measure on pairs given
by \eqref{qs:conditionalwelding} with $\qd_{j,1}$ in the second
slot. Section~\ref{sec:prob-kernel} constructs probability kernels
$\mathsf K_j$ for welding these pairs. The output marginal is
$\mathcal W_j=\int \mathsf K_j(D,V;\cdot)\,\mathcal P_j(dD,dV)$.
Thus $\times$ in \eqref{qs:conditionalwelding} records the two
inputs. The kernel specifies how to join them, including the law
of the interface. We assert existence in law and leave uniqueness
of the welding aside.

\begin{Th}[Uniform embedding of a welding]\label{Main welding theorem}
For $W>0$ and $v=\beta_{2W+2}$ there exists a welding kernel
whose output $\mathcal W_0$ satisfies, up to positive finite constants,
\begin{align}
 \mathbf m_{\mathbb H}\ltimes\mathcal W_0
 &\ \propto\ \LF_{\mathbb H}^{(v,p)}(d\phi)\,m_p(d\eta)\,dp ,
 \label{eqn:ue in main}\\
 \mathbf m_{\mathbb H,0}\ltimes\mathcal W_0
 &\ \propto\ \LF_{\mathbb H}^{(v,0)}(d\phi)\,m_0(d\eta).
 \label{eqn:ue in main fixed root}
\end{align}
Here $m_p$ is the rooted bubble measure and $\mathbf m_{\mathbb H,0}$
is right Haar measure on the stabilizer of zero. The symbol
$\ltimes$ means integration over conformal re-embeddings.
\end{Th}

\begin{figure}[htbp]
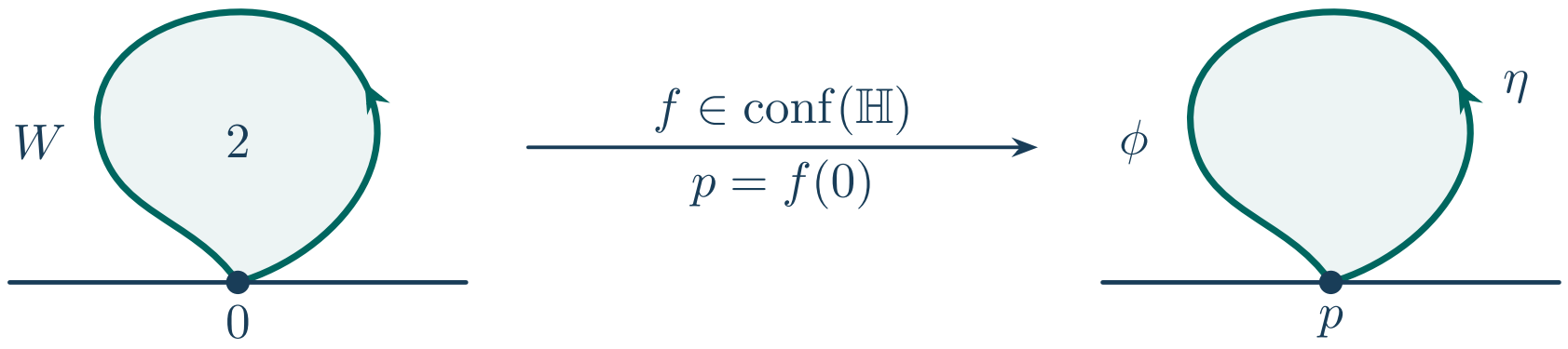

\centering\uniformfigure
\caption[Uniform embedding with a moving root]{Start with a welded
surface rooted at zero and integrate over conformal re-embeddings
$f$ with Haar measure. The root moves to $p=f(0)$ in
\eqref{eqn:ue in main}. Using right Haar measure on the stabilizer of zero
gives \eqref{eqn:ue in main fixed root}.}\label{fig:main_welding}
\end{figure}

Here and below $dp$ is Lebesgue measure. The choice of right Haar
measure makes the law independent of the initial representative.
Section~\ref{sec:proof of main based on conditional welding} gives the
change of variables for Figure~\ref{fig:main_welding}. Independently
of the welding argument, bubble covariance gives
\begin{equation}\label{eqn:law of bubble surrounds q}
 m_p\{q\in D_\eta(p)\}=m_0\{i\in D_\eta(0)\}
 \left(\frac{\Im q}{|q-p|^2}\right)^{W(W+2)/\kappa-W/2}.
\end{equation}
This is a mass under an infinite measure. Its decomposition into
conditional probabilities is \eqref{eqn:decomp of bubble in the main}.

\medskip\noindent\textbf{Two extensions.}
Changing the bulk charge in Theorem~\ref{Conditional Welding}
gives Theorem~\ref{welding of generalized weight} and the thin-disk
moment calculation. For ordinary bubbles
Proposition~\ref{main prop: conformal radius} has an independent
SLE proof.

Changing the interior weight has a different effect. In both main theorems $W$ is the \emph{exterior} weight and the
interior is an ordinary disk of weight two. In
Section~\ref{sec:two-cuts} we instead denote the exterior weight by
$W_1$ and vary the \emph{interior} weight $W$. For $W_1\ge\kappa/2$
and $W>2$, Proposition~\ref{conj:cond_gen_SLE_bubble} constructs the
outer loop while retaining a bulk point. Proposition~\ref{thin-extension}
extends the construction to $0<W_1<\kappa/2$. Proposition~\ref{no-product}
explains why the proposed independent field law fails for this change
of interior weight after inverse-area erasure.
Propositions~\ref{change-point} and~\ref{dependent-cut} give the
change of point formula and the dependent replacement. The
coalescing chords in Proposition~\ref{collapse} give one-force
bubbles when the inner force is nonnegative. These results leave
the exterior range of Theorems~\ref{Conditional Welding}
and~\ref{Main welding theorem} unchanged.

\begin{Rem}[Scaling limits of random planar maps decorated by self-avoiding bubbles]
For $\kappa=8/3$ and $W=2$, Theorem~\ref{disk-metric} relates
a disk decorated by a simple cycle to the ordinary welding.
Proposition~\ref{disk-count} specifies the rooting and boundary weights.
\end{Rem}	
\subsection{Quantum bubble zippers with generic insertions and applications}\label{sec:generalization and application}
A typical area mark corresponds to the bulk charge $\gamma$.
Changing that charge to $\alpha$ changes the law of the curve
through a single geometric observable, the conformal radius.
\subsubsection{The conformal radius of a bubble surrounding $i$}
For $\eta\in\bubble_{\mathbb H}(0,i)$ let
$\psi_\eta:\mathbb H\to D_\eta(0)$ be the conformal map fixing
$i$ and carrying $0$ to the root. These two conditions determine
the map uniquely. Write $\mathsf P^\circ=m_0(\,\cdot\mid i\in D_\eta(0))$
for the probability law from Theorem~\ref{Conditional Welding}.
For a real charge $\alpha$, define the unnormalized tilt $\mathsf P^\circ_\alpha$ by
\begin{equation}\label{twisted SLE bubble: RN derivative}
	\frac{d\mathsf P^\circ_\alpha}{d\mathsf P^\circ}(\eta)=|\psi'_\eta(i)|^{2\Delta_\alpha-2}.
\end{equation}
Since $\Delta_\gamma=1$, this gives $\mathsf P^\circ_\gamma=\mathsf P^\circ$.
For other charges we retain the total mass of the tilt, which can
be infinite.

For $\beta<Q$, disintegrate $\LF_{\mathbb H}^{(\alpha,i),(\beta,0)}$
over the total boundary length $\ell$. Let $h_0$ be the field of
Definition~\ref{Def one bulk one boundary} with additive constant zero,
$L=\nu_{h_0}(\mathbb R)$ and $j=2(\alpha+\beta/2-Q)/\gamma$.
Solving $\ell=e^{\gamma c/2}L$ for $c$ gives the fixed-length kernel
as the law of $h_0+(2/\gamma)\log(\ell/L)$ under the measure
\[
 2^{-\alpha^2/2}\frac{2}{\gamma}\,\ell^{j-1}L^{-j}P_{\mathbb H}(dh).
\]
Write $\qd_{1,1}(\alpha,\beta;\ell)$ for its image on marked surfaces.
The kernel includes the density in $\ell$.
\begin{Th}[Generic bulk charge]\label{welding of generalized weight}
Let $W>0$ and $v=\beta_{2W+2}$. For $\alpha\in\mathbb R$ the cut law, recorded in
interior then exterior order, satisfies
\begin{equation}\label{general welding equation}
 \begin{split}
 &\operatorname{Cut}_*\left(\LF_{\mathbb H}^{(v,0),(\alpha,i)}(1)
       \times\mathsf P^\circ_\alpha\right)\\
 &\qquad=C_W\int_0^\infty \qd_{1,1}(\alpha,\gamma;\ell)
       \times\mathcal M^{\disk}_{0,2}(W;1,\ell)\,d\ell .
 \end{split}
\end{equation}
The unrestricted identity is obtained by omitting $(1)$ on the left
and replacing $(W;1,\ell)$ by $(W;\cdot,\ell)$ on the right.
The constant $C_W=c_{\rm disk}/K_W$ is independent of $\alpha$,
where $c_{\rm disk}$ is fixed by \eqref{eq:ordinary-marked-field}.
For $\alpha\ge Q$ we use distributions
and boundary lengths only, without assuming finite area at the mark.
\end{Th}

The derivative in the tilt \eqref{twisted SLE bubble: RN derivative}
has a geometric interpretation. In the pinned chart let $\varphi_\eta=g\circ\psi_\eta^{-1}$, where
$g(z)=(z-i)/(z+i)$. The conformal radius at $i$ is
\begin{equation}\label{def:cr}
 \mathrm{Rad}(D_\eta(0),i)=|\varphi_\eta'(i)|^{-1}
 =2|\psi_\eta'(i)|.
\end{equation}
The factor two is the conformal radius of $\mathbb H$ at $i$.

\begin{Prop}[Ordinary SLE bubbles]\label{main prop: conformal radius}\label{Prop: conformal radius W=2}
Let $0<\kappa<4$, $\gamma=\sqrt{\kappa}$,
$Q=2/\gamma+\gamma/2$ and $\Delta_\alpha=\alpha(Q-\alpha/2)/2$.
For a rooted $\sle_\kappa$ bubble ($\rho=0$) conditioned to surround $i$,
put $R=\mathrm{Rad}(D_\eta(0),i)/2$. For real $\alpha$,
\[
 \mathbb E[R^{2\Delta_\alpha-2}]=
 \frac{\Gamma(2\alpha/\gamma-1)\Gamma(8/\kappa+1-2\alpha/\gamma)}
      {\Gamma(8/\kappa-1)}
 \quad\text{if }\gamma/2<\alpha<Q+2/\gamma .
\]
Outside this open interval the expectation is infinite.
\end{Prop}
The proof uses the chordal angle diffusion and does not require the
welding argument. At $\alpha=\gamma$ and $\alpha=4/\gamma$ the
exponent vanishes and the ratio equals one in both cases.

\subsubsection{The bulk-boundary correlation function}\label{subsubsec: two-pointed correlation function}
Fix $0<W<\kappa/2$, $v=\beta_{2W+2}\in(0,\gamma)$ and
$Q-v/2<\alpha<Q$. For $\mu,\mu_\partial>0$ define
\[
 G_{\mu,\mu_\partial}(\alpha,v)=
 \LF_{\mathbb H}^{(\alpha,i),(v,0)}
 [\exp\{-\mu\mu_\phi(\mathbb H)-\mu_\partial\nu_\phi(\mathbb R)\}].
\]
For marks at $z\in\mathbb H$ and $s\in\mathbb R$, the same
correlation equals
\[
 (\Im z)^{\Delta_v-2\Delta_\alpha}|z-s|^{-2\Delta_v}
 G_{\mu,\mu_\partial}(\alpha,v).
\]
Indeed the automorphism taking $(0,i)$ to $(s,z)$ has boundary
derivative $|z-s|^2/\Im z$ and bulk derivative of modulus $\Im z$.
Apply Proposition~\ref{pushforward of LCFT} and invariance of total
area and length.
The bounds $\alpha+v/2>Q$, $\alpha,v<Q$ are the disk Seiberg
bounds \cite[Theorem 3.1]{HRV18}. The positive zero-mode exponent
makes the integral converge at $c=-\infty$ without subtraction. Setting $v=0$ would violate the
hypotheses. For $2/\gamma<\alpha<Q$, the one-point function in
\cite[Definition 2.5 and Theorem 1.1]{FZZ} subtracts $1$ from the
exponential before integration.

\begin{Prop}[Bulk-boundary identity]\label{Prop:bulk-boundary}
Let $L_W,R_W,A_W$ denote the matched length, free length and area of the
exterior weight-$W$ disk. Write $a=2(Q-\alpha)/\gamma$,
$k_\mu=\sqrt{\mu/\sin(\pi\kappa/4)}$ and
$K_a(x)=\int_0^\infty e^{-x\cosh t}\cosh(at)\,dt$ for $x>0$.
Write $B_v(\alpha)$ for the mass of
$\LF_{\mathbb H}^{(\alpha,i),(v,0)}(1)$ and $J_W(-a)$ for the
integral of $L_W^{-a}$ under the exterior disk measure at free
length one, with the convention of \eqref{scale-disk}. Both
quantities are finite and strictly positive. We have
\begin{equation}\label{eqn:two-pointed corr with joint law of weight W disk}
 \begin{split}
 G_{\mu,\mu_\partial}(\alpha,v)
 &=\frac{2B_v(\alpha)}{\Gamma(a)J_W(-a)}
 (k_\mu/2)^a\\
 &\quad{}\times \mathcal M_{0,2}^{\disk}(W)
 [e^{-\mu_\partial R_W-\mu A_W}K_a(k_\mu L_W)].
 \end{split}
\end{equation}
\end{Prop}
Integrating out the interior area gives the Bessel factor $K_a$
in Section~\ref{sec:computation of conformal radius}. Ang, R\'emy, Sun and Zhu \cite[Proposition 4.2]{ARSZ23}
use an earlier form of the relation at $\mu=1$.
Their $\beta$ is $v$, so their disk has weight
$\gamma(\gamma-\beta)/2=W$ and their $(L_1,L_2)$ are our
$(R_W,L_W)$. Nolin, Qian, Sun and Zhuang
\cite[Proposition C.1 and Appendix C.1]{NQSZ} sketch the pinned
welding for $\rho=\kappa-4$, $2<\kappa<4$, corresponding here to
$W=\kappa-2$. Our proofs are independent of both works.

\begin{samepage}
\subsubsection{Two reference cases}
It helps to keep two choices of exterior weight in mind. The first
is the transition in the geometry of the exterior. The second
removes the force on the curve. Substituting
$v=\gamma-2W/\gamma$ and $\lambda=W(W+2)/\kappa-W/2$
gives the following values.
\begin{center}
\begin{tabular}{@{}lcccc@{}}
\toprule
 & Exterior $W$ & Force $\rho$ & Charge $v$ & Exponent $\lambda$\\
\midrule
Threshold disk & $\kappa/2$ & $\kappa/2-2$ & $0$ & $1$\\
Ordinary SLE & $2$ & $0$ & $\gamma-4/\gamma$ & $8/\kappa-1$\\
\bottomrule
\end{tabular}
\end{center}
At the threshold the boundary charge vanishes. This explains why
the field in \cite[Theorem 4.1]{FZZ} has just a bulk insertion.
For ordinary SLE the force vanishes but the boundary charge is
strictly negative throughout $0<\kappa<4$. In particular, even
when the curve has no force point, the field still records the root.
\end{samepage}

\section{Organization of the thesis}
Chapter~\ref{chpt: LQG and LCFT} constructs the field measures
and explains area and length marking. Chapter~\ref{chpt:SLE}
derives the bubble diffusion and states the endpoint limit.
Readers familiar with these topics can start at the chordal cut
(Theorem~\ref{Disk welding theorem}) and the enclosure limit
(Corollary~\ref{conditional convergence lemma}).

Chapter~\ref{chpt:proof of main results} identifies the cut
surfaces in the joint limit and removes the area mark.
Chapter~\ref{chpt:generalization and applications} varies the
charges and disk weights and computes radius moments and
bulk-boundary correlations. Chapter~\ref{chpt:open problems and future research}
treats coalescence, nested interfaces and a discrete disk with a
distinguished simple cycle.

\chpt{LIOUVILLE FIELDS AND QUANTUM SURFACES}\label{chpt: LQG and LCFT}
A disk cut out by a bubble can be described in two ways. In a fixed
domain we can ask for the law of the field near a marked point.
On the surface itself we can ask for the area of a region or the
length of a boundary arc. The proof of the welding theorem moves
between these descriptions. We begin with the Gaussian free field,
construct the Liouville field measures in the coordinates used here,
and then identify the information that survives a change of coordinates.

\section{Notation and measure conventions}
The parameters are as in \eqref{parameters}.
Write $\mathbb H=\{z:\Im z>0\}$, $\mathcal S=\mathbb R\times(0,\pi)$
and $\mathbb D=\{z:|z|<1\}$. For a simply connected domain use the
prime end boundary. In particular $\partial\mathbb H=\mathbb R\cup
\{\infty\}$ and $\partial\mathcal S$ consists of the lines of heights
zero and $\pi$ together with the two ends. We use $C_0^\infty(D)$ for
smooth compactly supported test functions on $D$.

We write $d^2z=dx\,dy$ for planar Lebesgue measure, where $z=x+iy$.
A sequence of test functions tends to zero in $C_0^\infty(D)$ if
their supports lie in a common compact subset of $D$ and the functions
and all their derivatives tend uniformly to zero. A distribution $h$
is a continuous linear functional on this space. We denote its value
on a real test function $f$ by $(h,f)$. For an ordinary function $h$
this pairing is $\int_D hf\,d^2z$.

Many laws below have infinite total mass. For a measurable map $X$
on a space with measure $M$, the law of $X$ is the image measure
$X_*M$. We write $M[F]=\int F\,dM$ and use $F\,dM$ for weighting by
a nonnegative function $F$. For an event $E$ with $0<M(E)<\infty$,
the restriction $M(\,\cdot\,;E)$ has mass $M(E)$, and
$M(\,\cdot\mid E)=M(\,\cdot\,;E)/M(E)$ is a probability measure.
For $0<|M|:=M[1]<\infty$ write $M^\#=M/|M|$.

A different operation occurs when we fix a continuous quantity such
as the perimeter $L$. If $M=\int M(\ell)\,d\ell$ with $M(\ell)$
supported on $L=\ell$, the kernel $M(\ell)$ includes the density of
the perimeter law whenever that density is finite. For instance,
\[
 M[F\,\mathbf 1_{\{a<L<b\}}]=\int_a^b M(\ell)[F]\,d\ell.
\]
Replacing each kernel by its normalization would change this identity.
This distinction will matter when we integrate over a common seam length.

\section{Liouville conformal field theory}\label{sec:prelim on LCFT}
\subsection{From energy to a random field}
Polyakov's approach to random metrics \cite{Pol81} expresses the
metric in a fixed conformal class through a scalar field. The
probabilistic construction of Liouville conformal field theory
separates the quadratic energy of this field from its exponential
interaction. David, Kupiainen, Rhodes and Vargas carried out this
construction on the sphere \cite{DKRV16}. Huang, Rhodes and Vargas
treated the disk \cite{HRV18}, where a second interaction records
boundary length. The same approach extends to tori \cite{DRV16},
annuli \cite{Rem18} and surfaces of higher genus \cite{GRV19}.
We use the sphere to explain the role of the constant mode and the
disk for the actual welding. Sheffield \cite{She22} gives a broader
account of the different models of random surfaces.

A one-dimensional calculation illustrates what the energy specifies.
For a standard Brownian motion in $\mathbb R^d$ started at zero,
write $0=t_0<\cdots<t_n=T$, $y_0=0$ and $\Delta t_j=t_j-t_{j-1}$.
Independence of the increments gives the joint distribution of the
positions at $t_1,\ldots,t_n$ as
\[
 \prod_{j=1}^n(2\pi\Delta t_j)^{-d/2}
 \exp\left\{-\frac{|y_j-y_{j-1}|^2}{2\Delta t_j}\right\}d^dy_j .
\]
The sum in the exponent, with its sign reversed, equals
$\frac12\int_0^T|\dot\sigma(t)|^2dt$ for the linear interpolation
$\sigma$ of these positions. Brownian paths themselves almost surely
have infinite energy. The energy specifies a Gaussian law through
finite-dimensional approximations. In two dimensions the corresponding
quadratic form is the Dirichlet energy, and the limiting field is a
distribution.

For a smooth reference metric $g(z)|dz|^2$ on the sphere, put
$dA_g=g\,d^2z$ and let $R_g=-g^{-1}\Delta\log g$ denote its scalar
curvature. The Liouville action for a smooth real field $X$ is
\begin{equation}\label{eqn:Path integral def on sphere}
 S_L(X;g)=\frac1{4\pi}\int_{\widehat{\mathbb C}}
 \bigl(|\nabla_g X|^2+Q R_g X+4\pi\mu e^{\gamma X}\bigr)\,dA_g .
\end{equation}
The formal path integral weights fields by $e^{-S_L(X;g)}\,DX$.
There is no translation-invariant Lebesgue measure $DX$ on this
function space. Instead, the first term determines Gaussian
fluctuations, the second weights their additive constant, and the
last contributes $e^{-\mu A}$ for a renormalized random area $A$.
We first set the cosmological constant $\mu$ to zero. We return to
the area term in Section~\ref{sec:prelim on LQG}.

\subsection{Gaussian free fields}\label{sec:gaussian-fields}
\subsubsection{The zero-boundary field}
Let $D$ be a proper simply connected planar domain. Following
\cite{She07}, equip $C_0^\infty(D)$ with the Dirichlet inner product
\begin{equation}\label{eqn:dirichlet inner product}
 \langle f,g\rangle_\nabla=\frac1{2\pi}\int_D\nabla f\cdot\nabla g\,d^2z.
\end{equation}
Write $H_0(D)$ for its completion. The zero-boundary Gaussian free
field (GFF) is the random series
\begin{equation}\label{eqn: GFF sum}
 h=\sum_{i\ge1}\alpha_i f_i,
\end{equation}
where $(f_i)$ is an orthonormal basis of $H_0(D)$ and the
$\alpha_i$ are independent standard normal variables. This means
that $\langle h,u\rangle_\nabla=\sum_i\alpha_i\langle f_i,u\rangle_\nabla$
converges in Gaussian mean square for every $u\in H_0(D)$. The
covariance of two such variables is the Dirichlet inner product of
their indices. Let $G_D$ have zero boundary data and normalization
$-\Delta_zG_D(z,w)=2\pi\delta_w(z)$. For smooth compactly supported
real tests $f,g$ write $G_D f(z)=\int_D G_D(z,w)f(w)\,d^2w$. The
distributional pairing and its covariance are
\begin{align*}
 (h,f)&=\langle h,G_D f\rangle_\nabla,\\
 \mathbb E[(h,f)(h,g)]&=\iint_{D^2}f(z)G_D(z,w)g(w)\,d^2z\,d^2w.
\end{align*}
The second identity follows by integration by parts. These formulas
determine the law independently of the basis.

\subsubsection{Free-boundary and whole-plane fields}
For the half-plane, strip and whole plane use the Dirichlet space
of finite-energy functions modulo constants, with no zero trace
condition. Take the same Gaussian series in an orthonormal basis of
this space. Initially test against functions $f$ of integral zero,
using the finite-energy weak solution of $-\Delta u=2\pi f$
with Neumann data when there is a boundary. Solutions are taken
modulo constants. On these tests the whole-plane kernel is
$-\log|z-w|$ and the half-plane kernel is
$-\log|z-w|-\log|z-\bar w|$, by reflection.
To choose a representative, fix a compactly supported probability
$\sigma$ on the closure with finite logarithmic energy and set
\[
 (h_\sigma,f)=\bigl(h,f\,d^2z-\sigma\textstyle\int_D f\,d^2z\bigr).
\]
In the plane we use the uniform probability on the unit circle, and
in $\mathbb H$ the uniform probability on the upper unit semicircle.
The signed measure on the right has mass zero. Smoothing it and taking
the Gaussian mean-square limit defines the pairing. This choice sets
the corresponding average of $h_\sigma$ to zero.

\subsubsection{Circle and semicircle averages}
For $\overline{B(z,\epsilon)}\subset D$ let $\sigma_{z,\epsilon}$
be the uniform probability on $\partial B(z,\epsilon)$. We define
$h_\epsilon(z)=(h,\sigma_{z,\epsilon})$ by the same approximation,
fixing the additive constant first if necessary. At a straight
boundary arc we use the inward semicircle. The logarithmic
singularity is integrable against these averaging measures. In
particular, with the circle normalizations above, for fixed
interior $z$ and regular free boundary point $x$,
\[
 \operatorname{Var} h_\epsilon(z)=\log(1/\epsilon)+O(1),
 \qquad
 \operatorname{Var} h_\epsilon(x)=2\log(1/\epsilon)+O(1)
\]
as $\epsilon\downarrow0$, with free boundary conditions in the
second formula. Rescaling the circle gives the first logarithm.
Reflection across the boundary gives a second logarithm at $x$.
These coefficients determine the powers of $\epsilon$ in both
the insertion and the length formulas below.

\subsection{The sphere and the constant mode}\label{subsec:path integral construction}
We use the coordinates of \cite[Lecture 3]{Var17}. Put
$|z|_+=\max(1,|z|)$ and $g_0(z)=|z|_+^{-4}$. The metric
$g_0(z)|dz|^2$ is flat on either side of the unit circle, as is
seen outside by inversion. Its curvature is interpreted weakly.
If $\sigma$ is the uniform \emph{probability} on the unit circle, then
\[
 R_{g_0}\,dA_{g_0}=-\Delta\log g_0\,d^2z=8\pi\,\sigma(dz).
\]
Indeed the outward radial derivative of $4\log|z|_+$ jumps from
zero to four at radius one. Integrating against a smooth test
function gives four times its arclength integral on the circle.

Let $H$ be the whole-plane GFF with zero unit-circle average. Its
covariance kernel in the plane chart is
\[
 K(z,w)=-\log|z-w|+\log|z|_++\log|w|_+.
\]
To verify the centering, average the first term against $\sigma(dz)$
and use $\int\log|z-w|\,\sigma(dz)=\log|w|_+$. In particular the
curvature average of $H$ vanishes.

The relation with the Gaussian part of \eqref{eqn:Path integral def on sphere}
can be seen using finitely many modes. Let $e_j$ be an orthonormal
basis of nonconstant Laplace eigenfunctions in the mean-zero subspace
of $L^2(dA_{g_0})$, with $-\Delta_{g_0}e_j=\lambda_j e_j$ and
$\lambda_j>0$. For
\begin{equation}\label{eqn: decomp of varphi}
 X_N=c+\sum_{j=1}^N a_j e_j,\qquad
 \frac1{4\pi}\int|\nabla_{g_0}X_N|^2\,dA_{g_0}
 =\frac1{4\pi}\sum_{j=1}^N\lambda_j a_j^2 ,
\end{equation}
normalizing the density in $(a_1,\ldots,a_N)$ gives independent
centered Gaussians with variances $2\pi/\lambda_j$. These are
precisely the coefficients from \eqref{eqn: GFF sum} on the sphere
modulo constants, since $\sqrt{2\pi/\lambda_j}\,e_j$ has unit
Dirichlet norm. The constant $c$ is still integrated against $dc$.

There are two choices of average in this calculation. The eigenfunctions
have zero \emph{area} average, while $H$ has zero \emph{circle} average.
For a fluctuation $X^0$ with the first centering, set
$b=(X^0,\sigma)$. Then
\[
 X^0+c=(X^0-b)+(c+b).
\]
For every fixed fluctuation the substitution $c\mapsto c+b$ preserves
Lebesgue measure. Thus we may use the circle-centered representative
before applying the curvature weight. For $H+c$ that weight is
$e^{-2Qc}$, since $\int R_{g_0}\,dA_{g_0}=8\pi$. Finally the field
in a Euclidean chart includes the background
$\frac Q2\log g_0(z)=-2Q\log|z|_+$.

\begin{Def}[Sphere field, {\cite[Definition 2.24]{InteofSLE}}]
Write $P_{\widehat{\mathbb C}}$ for the law of $H$.
The Liouville field measure $\LF_{\widehat{\mathbb C}}$ is the
image of $P_{\widehat{\mathbb C}}(dH)e^{-2Qc}\,dc$ under
\[
 (H,c)\longmapsto \phi=H-2Q\log|\cdot|_++c .
\]
\end{Def}
This definition uses a probability law for the fluctuation and an
infinite measure for the constant. In particular, an expectation
over $H$ alone does not integrate out $c$.

\subsubsection{Vertex operators and correlation functions}
The notation $V_\alpha(z)=e^{\alpha\phi(z)}$ for a \emph{vertex
operator} is shorthand for an insertion in an integral. In a plane
chart we use the regularized factor
$\epsilon^{\alpha^2/2}e^{\alpha\phi_\epsilon(z)}$.
For distinct finite $z_j$ and real $\alpha_j$, the sphere correlation
$\langle\prod_j V_{\alpha_j}(z_j)\rangle_{\gamma,\mu}$ includes
these factors and an area weight $e^{-\mu A}$, with $\mu>0$.
The powers of $\epsilon$ compensate for the variance divergence
at each mark. The remaining question is whether integration over
all fields gives a finite, nonzero number.

One can see the role of the constant mode before removing the
regularization. Write $A_0>0$ for the regularized area with $c=0$
and put $s=(\sum_j\alpha_j-2Q)/\gamma$. Adding $c$ multiplies
the area by $e^{\gamma c}$. For $s>0$, the substitution
$u=\mu A_0 e^{\gamma c}$ gives
\[
 \int_{\mathbb R} e^{\gamma s c-\mu A_0 e^{\gamma c}}\,dc
 =\frac{(\mu A_0)^{-s}}{\gamma}
   \int_0^\infty u^{s-1}e^{-u}\,du
 =\frac{\Gamma(s)}{\gamma(\mu A_0)^s}.
\]
For $s\le0$ the integral diverges at $-\infty$. This explains the
global condition $\sum_j\alpha_j>2Q$ in the Seiberg bounds.
The local conditions $\alpha_j<Q$ control the singularities at
the individual marks. Under both strict bounds the probabilistic
construction gives finite positive correlations
\cite[Theorem 3.2]{DKRV16}. These restrictions concern the
integrated correlation. In the welding problem we also use
infinite field measures, for which the constant mode can be
localized before taking an insertion limit.

\subsection{The half-plane field and its insertions}\label{sec:half-plane-field}
We now pass to the disk, using the upper half-plane as its chart.
The two changes that enter the welding calculation are the reflected
term in the covariance and the density of the additive constant.
To specify a space for the fields, we first choose a smooth auxiliary
metric. This metric is used only for Sobolev norms.

Use the conformal metric $g(z)|dz|^2$ with $g(z)=4/(1+|z|^2)^2$.
Its completion is a closed hemisphere, a compact manifold with boundary
homeomorphic to a closed disk. Let $H^1(\mathbb H)$ be the Sobolev space
on this hemisphere with squared norm
$\int_{\mathbb H} (|\nabla f|^2+g|f|^2)\,d^2z$.
Its Hilbert dual is $H^{-1}(\mathbb H)$. For local distributional
convergence we work in $H^{-2}_{\rm loc}$, metrized by multiplying by
a sequence of smooth cutoffs equal to one on a compact exhaustion.

Centering the reflected kernel on the unit semicircle gives
\[
 G_{\mathbb H}(x,y)=-\log|x-y|-\log|x-\bar y|
                     +2\log|x|_++2\log|y|_+ .
\]
Here $|x|_+=\max(|x|,1)$. Interpret the kernel in distributional
pairings. For $f,g\in C_0^\infty(\mathbb H)$ this means
\[
 \mathbb E[(h,f)(h,g)]=\iint f(x)G_{\mathbb H}(x,y)g(y)\,d^2x\,d^2y .
\]
Write $P_{\mathbb H}$ for this free boundary Gaussian free field law.
The semicircle average at radius one about zero vanishes since averaging
the kernel in one variable gives zero. The Dirichlet pairing is
$(h,f)_\nabla=(h,-\Delta f/(2\pi))$. Integration by parts gives
\[
 \mathbb E[(h,f)_\nabla (h,g)_\nabla]
 =\frac{1}{2\pi}\int_{\mathbb H}\nabla f\cdot\nabla g\,d^2z .
\]
Indeed the terms depending on just one variable drop out because the
integrals of both Laplacians vanish. The reflected logarithm is harmonic
in the interior and $-\Delta_x\log(1/|x-y|)=2\pi\delta_y$.

The curvature term in the disk action includes the boundary curvature
\cite{HRV18}. In a smooth reference metric the sum of the integrated
scalar curvature and twice the integrated geodesic curvature is
$4\pi$ by Gauss--Bonnet. A shift by $c$ therefore contributes
$e^{-Qc}$, in agreement with the following half-plane convention.

\begin{Def}[Half-plane field, {\cite[Definition 2.4]{InteofSLE}}]
The law of $\phi=h-2Q\log|\cdot|_++c$ under
$P_{\mathbb H}(dh)e^{-Qc}\,dc$ is denoted by $\LF_{\mathbb H}$.
\end{Def}

\subsubsection{An interior insertion}
A bulk insertion of charge $\alpha$ at $q\in\mathbb H$ means weighting
by a renormalized version of $e^{\alpha\phi(q)}$. We explain the
normalization since it enters the fixed-length kernels in
Chapter~\ref{chpt:generalization and applications}. We test the following
limits on bounded continuous functions of finitely many smooth field
averages, multiplied by a continuous compactly supported cutoff in
one average against a smooth probability density. The cutoff makes
the integration over $c$ finite. All marks are distinct.

\begin{Lemma}[{\cite[Lemma 2.2]{FZZ}}]\label{lem:bulk-insertion-review}
For $\alpha\in\mathbb R$ and $q\in\mathbb H$, the limit
\[
 \LF_{\mathbb H}^{(\alpha,q)}
 =\lim_{\epsilon\downarrow0}
   \epsilon^{\alpha^2/2}e^{\alpha\phi_\epsilon(q)}\LF_{\mathbb H}(d\phi)
\]
is the law of $h-2Q\log|\cdot|_++\alpha G_{\mathbb H}(\cdot,q)+c$
under the measure
\[
 (2\Im q)^{-\alpha^2/2}|q|_+^{-2\alpha(Q-\alpha)}
 P_{\mathbb H}(dh)e^{(\alpha-Q)c}\,dc .
\]
\end{Lemma}
\begin{proof}
The circle average of the covariance gives
\[
 \operatorname{Var} h_\epsilon(q)
 =-\log\epsilon-\log(2\Im q)+4\log|q|_++o(1).
\]
The Gaussian exponential tilt shifts the fluctuation by
$\alpha\operatorname{Cov}(h,h_\epsilon(q))$, which converges on
smooth tests to $\alpha G_{\mathbb H}(\cdot,q)$. Its normalizing
factor is $\exp\{\alpha^2\operatorname{Var}h_\epsilon(q)/2\}$.
Multiplying this by $\epsilon^{\alpha^2/2}$ and the exponential
of the deterministic background gives the prefactor in the
statement. The term $e^{\alpha c}$ changes the constant density.
After the shift, the cutoff restricts $c$ to an interval of bounded
length whose center is bounded by a constant plus the absolute
value of a fixed Gaussian average. Its exponential moments justify
dominated convergence.
\end{proof}

\subsubsection{Boundary and mixed insertions}
The boundary convention uses $e^{\beta\phi_\epsilon(s)/2}$.
The factor $1/2$ in the exponent and the doubled variance give the
renormalization $\epsilon^{\beta^2/4}$. The same Gaussian tilt now
adds $(\beta/2)G_{\mathbb H}(\cdot,s)$ to the field. With several
marks one also picks up the covariance of every pair.

\begin{Def}[Boundary insertions, {\cite[Definitions 2.5 and 2.8]{InteofSLE}}]
\label{LCFT with boundary insertions}
Let $s_1,\ldots,s_m$ be distinct points of $\mathbb R\cup\{\infty\}$
with real charges $\beta_j$. Put $I=\{j:s_j\ne\infty\}$ and write
$b$ for the charge at infinity, taking $b=0$ in its absence.
We denote by $\LF_{\mathbb H}^{(\beta_j,s_j)_j}$ the law of
\[
 \phi=h+(b-2Q)\log|\cdot|_+
       +\frac12\sum_{j\in I}\beta_jG_{\mathbb H}(\cdot,s_j)+c
\]
under $C_{\mathbb H}P_{\mathbb H}(dh)
 e^{(\frac12\sum_{j=1}^m\beta_j-Q)c}\,dc$, where
\[
 C_{\mathbb H}=
 \prod_{j\in I}|s_j|_+^{-\beta_j(Q-\beta_j/2-b/2)}
 \exp\left\{\sum_{\substack{i<j\\i,j\in I}}
       \frac{\beta_i\beta_j}{4}G_{\mathbb H}(s_i,s_j)\right\}.
\]
An empty family of marks gives $\LF_{\mathbb H}$.
\end{Def}
For example, if a finite mark $r$ goes to $+\infty$, the terms
$-2\log|r|$ and $2\log|r|_+$ in $G_{\mathbb H}(z,r)$ cancel in
the limit, leaving $2\log|z|_+$. The pair interactions then give
exactly the terms involving $b$ in $C_{\mathbb H}$.

\begin{Lemma}[{\cite[Lemma 2.9]{InteofSLE}}]
With all $s_j$ finite, the same test class gives
\[
 \lim_{r\to+\infty}r^{2\Delta_\beta}
 \LF_{\mathbb H}^{(\beta,r),(\beta_j,s_j)_j}
 =\LF_{\mathbb H}^{(\beta,\infty),(\beta_j,s_j)_j}.
\]
\end{Lemma}
The next definition combines a bulk insertion with this boundary
law. If there is a mark at infinity, list it first.
\begin{Def}\label{Def one bulk one boundary}
Take distinct finite boundary points $p_j$ and $q\in\mathbb H$. To add a bulk
insertion $(\alpha,q)$ to the preceding boundary law, translate its field by
$\alpha G_{\mathbb H}(\cdot,q)$ and multiply its density in $(h,c)$ by
\[
 e^{\alpha c}(2\Im q)^{-\alpha^2/2}|q|_+^{-2\alpha(Q-\alpha)}
 \exp\left\{\frac{\alpha}{2}\sum_j\beta_jG_{\mathbb H}(q,p_j)\right\}.
\]
Here $|z|_+=\max(1,|z|)$. If $p_1=\infty$, use the preceding infinity convention
for the boundary law, omit $j=1$ from this sum and include the factor
$|q|_+^{\alpha\beta_1}$. This follows by letting $p_1$ tend to infinity after
multiplication by $|p_1|^{2\Delta_{\beta_1}}$. Write the resulting measure as
$\LF_{\mathbb H}^{(\alpha,q),(\beta_j,p_j)_j}$. For several distinct bulk points
use one such factor per point and include
$\exp\{\sum_{i<j}\alpha_i\alpha_jG_{\mathbb H}(q_i,q_j)\}$.
\end{Def}

For the pair $(q,p)=(i,0)$, both background logarithms vanish and
$G_{\mathbb H}(i,0)=0$. Thus the field and its sampling measure are
\begin{align*}
 \phi&=h-2Q\log|\cdot|_+
       +\alpha G_{\mathbb H}(\cdot,i)+\tfrac\beta2G_{\mathbb H}(\cdot,0)+c,\\
 dM&=2^{-\alpha^2/2}P_{\mathbb H}(dh)
                   e^{(\alpha+\beta/2-Q)c}\,dc .
\end{align*}
This is the origin of the factor $2^{-\alpha^2/2}$ in
Section~\ref{sec:generalization and application}.

\subsection{Changing coordinates and passing to the strip}
Write $\conf(D)$ for the conformal automorphisms of $D$. We use the
image convention of \eqref{eqn:equiv trans rule}. A map $f$ carries
a mark $z$ to $f(z)$, while the new field at the image is obtained
by composing with $f^{-1}$ and adding $Q\log|(f^{-1})'|$.
The unmarked half-plane law is invariant. Every marked point contributes
a derivative factor, with different powers for interior and boundary
marks.
\begin{Prop}\label{pushforward of LCFT}
Let $f$ be an automorphism of $\mathbb H$ and let $f_*$ act on fields by
$\phi\mapsto\phi\circ f^{-1}+Q\log|(f^{-1})'|$. For finite marks with finite images,
\[
 f_*\LF_{\mathbb H}^{(\alpha_i,z_i)_i,(\beta_j,s_j)_j}
 =\left(\prod_i |f'(z_i)|^{2\Delta_{\alpha_i}}\right)
 \left(\prod_j |f'(s_j)|^{\Delta_{\beta_j}}\right)
 \LF_{\mathbb H}^{(\alpha_i,f(z_i))_i,(\beta_j,f(s_j))_j}.
\]
\end{Prop}
\begin{proof}
For the corresponding partition functions on the disk and on
smooth Jordan domains see \cite[Theorem 3.5 and Proposition 3.7]{HRV18}.
For the field measure here, start from unmarked invariance
\cite[Proposition 2.7]{InteofSLE}. Regularize bulk and boundary
marks on circles and semicircles with respective factors
$\epsilon^{\alpha^2/2}e^{\alpha\phi_\epsilon}$ and
$\epsilon^{\beta^2/4}e^{\beta\phi_\epsilon/2}$. In the image chart the radius is
$|f'|\epsilon(1+O(\epsilon))$. The coordinate shift gives powers $\alpha Q$
and $\beta Q/2$, while the radius change subtracts $\alpha^2/2$ and $\beta^2/4$.
Use bounded continuous cylinder tests with a factor
$\chi(\langle\phi,g\rangle)$ for smooth compactly supported $\chi,g$
with $\int g=1$. After the Gaussian shift the potentials converge
in $L^1_{\rm loc}$ even at a bulk mark by translation continuity
of the logarithm. Cross terms converge by continuity. For the self-pairing,
after removing the logarithm of the radius, the change in the logarithmic
kernel on the rescaled circle is uniformly $O(\epsilon)$ by the divided
difference of $f$ (also for the reflected kernel at a boundary point).
The cutoff makes the zero-mode integral finite with a uniform Gaussian
bound in the tails. Exhausting the cutoff proves the identity. The infinity convention
uses the local coordinate $-1/z$.
\end{proof}

The exponential map takes the strip $\mathcal S$ to $\mathbb H$ and
its two ends to $0$ and $\infty$. Figure~\ref{fig:strip-map}
shows why the semicircle average becomes a vertical average.

\begin{figure}[htbp]
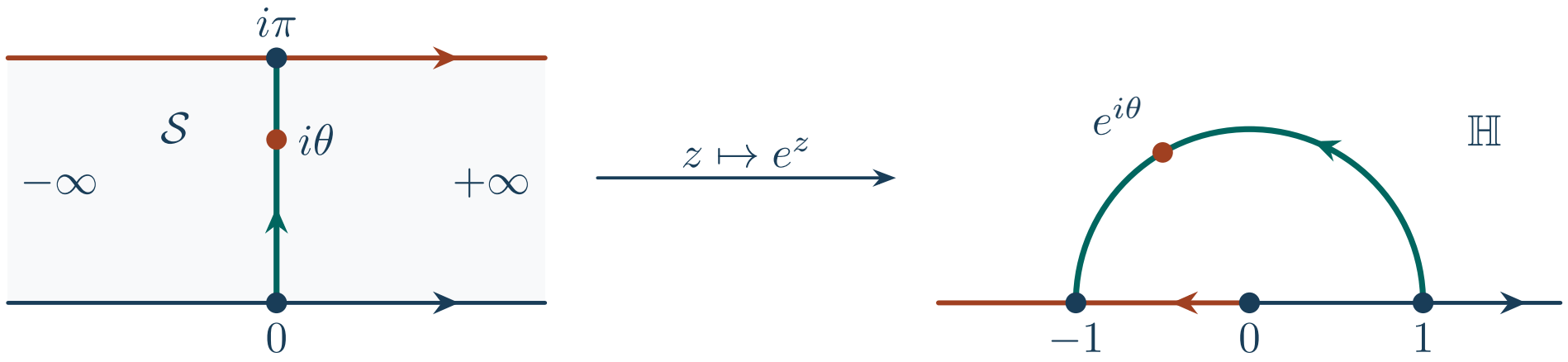

\centering\stripfigure
\caption[From the strip to the half-plane]{The segment from $0$
to $i\pi$ maps to the unit semicircle from $1$ to $-1$.
The lower and upper sides of the strip map to the positive and
negative rays, respectively. At $i\theta$ the derivative has modulus
one, so the two averages use the same parameter $\theta$.}
\label{fig:strip-map}
\end{figure}

Write $P_{\mathcal S}$ for the
law of $h_{\mathcal S}=h\circ\exp$ when $h$ has law $P_{\mathbb H}$.
This free-boundary field has zero average on the vertical segment
from $0$ to $i\pi$. Its covariance is
\begin{align*}
 G_{\mathcal S}(z,w)&=G_{\mathbb H}(e^z,e^w)\\
 &=-\log|e^z-e^w|-\log|e^z-e^{\bar w}|
     +2(\Re z)_++2(\Re w)_+ ,
\end{align*}
where $t_+=\max(t,0)$ for real $t$. To pull back a \emph{Liouville}
field we must also add $Q\log|e^z|=Q\Re z$. For equal end charges
$\beta$, the boundary potential at zero contributes
$\frac{\beta}{2}(-2t+2t_+)$ at $t=\Re z$, and the charge at
infinity contributes $\beta t_+$. Together with the background
and the change of coordinates the drift is
\[
 -2Qt_++Qt+\beta(2t_+-t)=-(Q-\beta)|t|.
\]

\begin{Def}[Strip field, {\cite[Definition 2.10]{InteofSLE}}]
Let $\beta,\beta_3\in\mathbb R$ and let $s_3$ lie on a horizontal
side of the strip. Write $\LF_{\mathcal S}^{(\beta,\pm\infty),(\beta_3,s_3)}$
for the law of
\[
 h_{\mathcal S}(z)-(Q-\beta)|\Re z|+\tfrac{\beta_3}2G_{\mathcal S}(z,s_3)+c
\]
under the measure
\[
 e^{(\beta\beta_3/2-\Delta_{\beta_3})|\Re s_3|}
 P_{\mathcal S}(dh_{\mathcal S})\,e^{(\beta+\beta_3/2-Q)c}\,dc .
\]
For $\beta_3=0$ abbreviate this law to
$\LF_{\mathcal S}^{(\beta,\pm\infty)}$.
\end{Def}
For the bulk mark in the strip we use the convention of
\cite[Definition 3.11]{FZZ}. At $i\theta$ the exponential map has
derivative of modulus one. The strip field with equal end charges $u$ and
bulk charge $\gamma$ at $i\theta$ therefore maps to the half-plane field
with boundary charges $u$ at zero and infinity and bulk charge $\gamma$
at $e^{i\theta}$. This also follows directly from
$G_{\mathcal S}(z,w)=G_{\mathbb H}(e^z,e^w)$ and the coordinate shift.

\section{Liouville quantum gravity}\label{sec:prelim on LQG}
\subsection{Area, length and a change of chart}
For a smooth field, the metric $e^{\gamma h(z)}|dz|^2$ would assign
area density $e^{\gamma h}$ and boundary length density
$e^{\gamma h/2}$. A Gaussian free field has no pointwise values.
The variance estimates in Section~\ref{sec:gaussian-fields} tell us
how to compensate for the growth of the two exponentials as we
remove a cutoff. The resulting random measures are examples of
\emph{Gaussian multiplicative chaos} \cite{DS11,RVmom}.

\begin{Def}[Local regularity, {\cite[Definition 3.8]{GHS19}}]\label{Def: GFF-like}
A random distribution is \emph{GFF-like} near an interior point
if, on some disk about that point, its law is absolutely continuous
with respect to the law of a zero-boundary GFF plus a random
continuous function. The field and function may be coupled. At a
regular boundary point use a chart with a straight boundary and
the local law of a free-boundary GFF plus a function continuous up
to that boundary.
\end{Def}

For $0<\gamma<2$ and a field of this type, define the quantum area
measure in the interior and the quantum length measure on a straight
boundary arc by the local limits
\begin{equation}\label{eqn:LQG area measure}
 \begin{aligned}
 \mu_h(d^2z)&=\lim_{\epsilon\downarrow0}
      \epsilon^{\gamma^2/2}e^{\gamma h_\epsilon(z)}\,d^2z,\\
 \nu_h(dx)&=\lim_{\epsilon\downarrow0}
      \epsilon^{\gamma^2/4}e^{\gamma h_\epsilon(x)/2}\,dx .
 \end{aligned}
\end{equation}
Here convergence is tested against continuous compactly supported
functions in the appropriate chart. The first average is over a
circle and the second over an inward semicircle. We use the
constructions and coordinate change results of \cite{DS11,SWfield}.
The formulas extend locally to continuous perturbations by uniform
convergence of their averages on compact sets. We work away from
logarithmic insertions first and take increasing unions of these
sets. Finiteness of mass near an insertion is a separate question.

For a conformal map $\psi:\widetilde D\to D$, set
\begin{equation}\label{eqn:coord change rule}
 \widetilde h=h\circ\psi+Q\log|\psi'|.
\end{equation}
Then $\mu_{\widetilde h}(E)=\mu_h(\psi(E))$ for Borel sets $E$
in $\widetilde D$. The corresponding length identity holds on
regular boundary arcs, and we transport length in conformal charts
to other boundary prime ends. A dilation $\psi(z)=az$, $a>0$,
explains the value of $Q$. In the area approximation, replacing
$\epsilon$ by $a\epsilon$ leaves a factor $a^{\gamma Q-\gamma^2/2}=a^2$.
For length it leaves $a^{\gamma Q/2-\gamma^2/4}=a$. These are the
two Euclidean Jacobians.

Adding a constant $c$ in a fixed chart changes the
geometry by
\begin{equation}\label{eq:constant-scaling-review}
 \mu_{h+c}=e^{\gamma c}\mu_h,\qquad
 \nu_{h+c}=e^{\gamma c/2}\nu_h .
\end{equation}
For example, a surface of perimeter $L$ and area $A$ acquires unit
perimeter and area $A/L^2$ when we add $-(2/\gamma)\log L$.
In LCFT notation, including the area and boundary interactions
means weighting the field by
$\exp\{-\mu\mu_h(D)-\mu_\partial\nu_h(\partial D)\}$ for positive
couplings $\mu,\mu_\partial$. The bulk-boundary correlation in
Section~\ref{subsubsec: two-pointed correlation function} uses this
weight with two insertions.

\subsection{Quantum surfaces and embeddings}
The coordinate rules \eqref{eqn:equiv trans rule} and
\eqref{eqn:coord change rule} express the same change of chart in
opposite directions. We write $\sim_\gamma$ for the equivalence of representatives
defined below.
Fix $0<\gamma<2$. A marked quantum surface is an equivalence
class of tuples $(D,h,\mathbf z,\boldsymbol\omega)$, with $h$ a
distribution on the open domain $D$. The ordered interior marks
$\mathbf z$ and boundary prime ends $\boldsymbol\omega$ are part of
the data. A conformal isomorphism $\psi:D\to\widetilde D$ must
carry each mark to its namesake and act on the field by
\begin{equation}\label{quantum equivalence relation}
 \widetilde h=\psi\bullet_\gamma h
   =h\circ\psi^{-1}+Q\log|(\psi^{-1})'|.
\end{equation}
A representative is an \emph{embedding}. Write $\mathscr D_{m,n}$
for the disk-type classes with $m$ interior and $n$ boundary marks,
and $\mathscr D=\mathscr D_{0,0}$. A beaded surface also records the
order of its components and their end identifications.

For a single disk, take representatives in $\mathbb H$ with the
product $\sigma$-field of distributional test pairings, the $m$
points in $\mathbb H$ and the $n$ points in $\mathbb R\cup\{\infty\}$,
using the Borel sets for the point coordinates. A set of classes
is measurable if its inverse image in this product is measurable.
We disintegrate only in the explicit normalized charts of
Sections~\ref{sec:matching} and~\ref{sec:prob-kernel}. In particular
we need no standard Borel assumption on a general orbit space.
In these charts we use $H^{-2}_{\rm loc}$ fields. This is a Polish
space, realized by compatible localizations on a countable exhaustion.
Its Borel sets are generated by smooth test pairings, since each
local Sobolev norm is a supremum over a countable dense set of tests
in the dual unit ball. The fields here have this regularity locally
by their logarithmic covariance and locally square integrable
insertions. The same applies after adding a continuous function or
making a smooth conformal change on compact subsets. For a chain of
disks we use the countable record in Section~\ref{sec:matching}.

\subsection{Two-ended quantum disks}\label{sec:review-disks}
The strip makes the distinction between thick and thin disks
particularly explicit. We follow the disk convention of
\cite[Definition 2.1]{Weldisk}. The two marked ends are $-\infty$
and $+\infty$. At fixed real part $t$, decompose a free strip field
into its vertical average and its fluctuation about that average.
These components are independent. Indeed, their Dirichlet subspaces
are orthogonal, since the integral in the vertical direction of
a mean-zero fluctuation and hence of its horizontal derivative
vanishes. Write $h^\ell$ for the mean-zero or \emph{lateral} part.

For a function $a(t)$ constant along vertical lines, the squared
Dirichlet norm is $\tfrac12\int_{\mathbb R}|a'(t)|^2dt$. Hence the
vertical average pinned at $t=0$ is a two-sided Brownian motion
of variance rate two. For a disk we change this average process
while keeping the lateral part. The relevant drift is
\[
 m=Q-\beta_W=\frac{W-\kappa/2}{\gamma}.
\]
Its sign accounts for the threshold $W=\kappa/2$.

\begin{Def}[Thick quantum disk]\label{Def: thick quantum disk}
Let $W\ge\kappa/2$. For $t\ge0$ take two independent copies $Y^+,Y^-$
of $B_{2t}-mt$ started from zero and conditioned to stay negative,
in the entrance-law sense specified below. Define $Y_t=Y^+_t$
for $t\ge0$ and $Y_t=Y^-_{-t}$ for $t<0$. Independently take the
lateral field $h^\ell$ and integrate $c$ against
$\frac{\gamma}{2}e^{-mc}\,dc$. The law of the marked surface
\[
 (\mathcal S,\phi,-\infty,+\infty)/{\sim_\gamma},\qquad
 \phi(z)=Y_{\Re z}+h^\ell(z)+c
\]
is the weight-$W$ disk measure $\mathcal M^{\disk}_{0,2}(W)$.
\end{Def}

For the conditioning, start the positive process $x+B_{2t}+mt$
at $x>0$ and kill it at zero. Its generator is
$\partial_x^2+m\partial_x$. Apply the Doob transform by the
positive harmonic function $1-e^{-mx}$ if $m>0$, or by $x$ if
$m=0$. Take the entrance limit $x\downarrow0$ and reverse the
sign. At $m=0$ this is the negative of a three-dimensional Bessel
process run at twice its usual speed. This prescription fixes the
horizontal translation by placing the maximum of the vertical
average at zero.

\begin{Def}[Thin quantum disk, {\cite[Definition 2.15]{Weldisk}}]
\label{Def: thin quantum disk}
Let $0<W<\kappa/2$. Integrate over $T>0$ with measure
$(1-2W/\kappa)^{-2}\,dT$. Given $T$, take a Poisson point process
of pairs $(u,\mathcal D_u)$ with intensity
\[
 \mathbf 1_{[0,T]}(u)\,du\,\mathcal M^{\disk}_{0,2}(\kappa-W)(d\mathcal D_u).
\]
Order the disks by their parameter $u$ and concatenate them as
a two-ended beaded surface. Its measure is
$\mathcal M^{\disk}_{0,2}(W)$.
\end{Def}
Each bead is thick because $\kappa-W>\kappa/2$. The two side
lengths of the chain are the sums of the corresponding lengths
of the beads. The parameter $u$ records their order and is distinct
from quantum boundary length. In the bubble problem one side will
be the seam and the other the free boundary. The order is therefore
part of the data to be recovered from the limiting curve.

\subsection{Typical marks and the ordinary disk}
At $W=2$ the two distinguished ends are typical for boundary length
\cite[Definition 2.10 and Proposition 2.11]{FZZ}. The word \emph{typical} incorporates a
weighting of the surface law. To see why, let $A=\mu_\phi(D)$
and $L=\nu_\phi(\partial D)$ denote the total area and perimeter.

\begin{Def}[Marked quantum disks]\label{qd with arbitrary marked points}
Weight $\mathcal M^{\disk}_{0,2}(2)$ by $L^{-2}$ and forget the
two ends. Denote the resulting measure on unmarked disks by $\qd$.
For integers $m,n\ge0$, first weight $\qd$ by $A^mL^n$ and,
given the surface, take $m$ independent interior marks with law
$\mu_\phi^\#$ and $n$ independent boundary marks with law
$\nu_\phi^\#$, independently of the interior marks. Denote this
measure on $\mathscr D_{m,n}$ by $\qd_{m,n}$.
\end{Def}
Thus $\qd_{0,2}=\mathcal M^{\disk}_{0,2}(2)$. For one interior
and one boundary mark the definition amounts to the identity
\[
 \qd_{1,1}[F]
 =\int\qd(d\mathcal D)\int_D\mu_\phi(d^2z)
       \int_{\partial D}\nu_\phi(dx)\,F(\mathcal D,z,x)
\]
for nonnegative measurable $F$, using any embedding $(D,\phi)$
of $\mathcal D$. If $F$ ignores $z$, integrating in $z$ leaves
the factor $A$. Consequently forgetting the interior point of
$\qd_{1,1}$ gives $A\,\qd_{0,1}$. Weighting by $A^{-1}$ before
forgetting it gives $\qd_{0,1}$. This calculation underlies the
erasure argument in Section~\ref{sec:proof of main based on conditional welding}.

\subsection{The corresponding sphere construction}
For comparison with the loop welding in Chapter~\ref{chpt:SLE},
replace the strip by the cylinder
$\mathcal C=\mathbb C/(2\pi i\mathbb Z)$. The exponential map
identifies its two ends with $0$ and $\infty$ on the sphere.
Pulling back the circle-centered Gaussian field gives the kernel
\[
 G_{\mathcal C}(z,w)=-\log|e^z-e^w|+(\Re z)_++(\Re w)_+ .
\]
Write $h_{\mathcal C}^\ell$ for the lateral projection, now with
mean zero on each vertical circle. The squared Dirichlet norm of
$a(\Re z)$ is $\int_{\mathbb R}|a'(t)|^2dt$ because the circumference
is $2\pi$. Accordingly the average has variance rate one.

\begin{Def}[Two-pointed quantum sphere, {\cite[Definition B.1]{InteofSLE}}]
For $W>0$ set $\alpha=Q-W/(2\gamma)$ and $m=Q-\alpha$.
Take independent copies on the two half-lines of $B_t-mt$
conditioned to stay negative, joined at zero to form $Y$.
Here the positive process used in the entrance construction has
variance rate one and transform function $1-e^{-2mx}$.
Independently take $h_{\mathcal C}^\ell$ and integrate $c$ against
$\frac{\gamma}{2}e^{-2mc}\,dc$. The field
$\phi(z)=Y_{\Re z}+h_{\mathcal C}^\ell(z)+c$ on $\mathcal C$ with
its two ends marked defines $\mathcal M^{\sph}_2(W)$.
\end{Def}
When $W=4-\gamma^2$, the charge $\alpha$ equals $\gamma$ and
the two ends are typical area marks \cite[Appendix B]{InteofSLE}.
Weighting by $A^{-2}$ and forgetting the marks gives the unmarked
sphere measure $\qs$. To obtain $\qs_m$, weight $\qs$ by $A^m$
and sample $m$ independent points from normalized area. In
particular $\qs_2=\mathcal M^{\sph}_2(4-\gamma^2)$.

\subsection{Identifying a surface law in coordinates}\label{subsec:relationships with LCFT}
The disk constructions used a special choice of origin for a
Brownian motion. The Liouville fields of Section~\ref{sec:prelim on LCFT}
used a deterministic choice of circle average for their Gaussian
parts. To compare laws obtained from these two descriptions, we must
first specify how an abstract surface is placed in a domain.

Three distinct ordered points on a sphere determine a unique
M\"obius map to a prescribed triple. The analogous statement holds
for three boundary points of a disk with prescribed cyclic order.
Aru, Huang and Sun \cite[Theorem 1.1]{AHS17} identified the two
constructions of the unit-area sphere with three marks.
Cercl\'e \cite[Theorem 1.1]{Cer21} did so for the area and length
measures of the unit-boundary-length disk with three boundary marks.
Fixing the area or perimeter sets the additive constant. Fixing
the marks selects coordinates. In particular, pinning a bubble
at $i$ and $0$ still leaves its quantum boundary length random.

\subsubsection{Averaging over the remaining conformal maps}
Let $G$ be the group of conformal automorphisms preserving the
marks, with right Haar measure $\mathbf m_G$. For a surface law
$M$ choose representatives $\phi_{\mathcal D}$. Its \emph{uniform
embedding} acts on nonnegative tests by
\[
 (\mathbf m_G\ltimes M)[F]=
 \int M(d\mathcal D)\int_G
 F(f\bullet_\gamma\phi_{\mathcal D})\,\mathbf m_G(df).
\]
The map $f$ transports all other marks and curves. A change of
representative by $g\in G$ replaces $f$ by $f\circ g$, leaving
the integral unchanged by right invariance. A noncompact $G$ has
infinite Haar mass. The full automorphism groups of the sphere
and disk are unimodular, so left and right Haar measures agree
up to scale. For the subgroup fixing only the boundary root
the choice of right Haar measure matters.

\begin{Th}[Uniform embedding, {\cite[Theorem 1.2]{InteofSLE}}]
With $\mathbf m_D$ a Haar measure on $\conf(D)$, there exist
$C_1,C_2\in(0,\infty)$ such that
\begin{equation}\label{eqn:ue of qd and qs}
 \mathbf m_{\widehat{\mathbb C}}\ltimes\qs=C_1\LF_{\widehat{\mathbb C}},
 \qquad
 \mathbf m_{\mathbb H}\ltimes\qd=C_2\LF_{\mathbb H}.
\end{equation}
\end{Th}

\subsubsection{Two marked ends}
On $\mathcal S$ the automorphisms fixing each end are exactly the
translations $z\mapsto z+t$. Indeed, after exponentiation they are
the positive dilations of $\mathbb H$. We use $dt$ for Haar measure
and write $\mathbf m_{\mathcal S,-\infty,+\infty}$ for this choice.

\begin{Th}[The translated disk, {\cite[Theorem 3.12]{FZZ}}]
\label{Th:LCFT des of two-pointed disk}
Let $W>\kappa/2$ and use the field $\phi$ of
Definition~\ref{Def: thick quantum disk}. Integrating the law of
$z\mapsto\phi(z+t)$ over $t\in\mathbb R$ gives
\begin{equation}\label{en:ue of 02}
 \mathbf m_{\mathcal S,-\infty,+\infty}\ltimes\mathcal M^{\disk}_{0,2}(W)
 =\frac{\gamma}{2(Q-\beta_W)^2}\LF_{\mathcal S}^{(\beta_W,\pm\infty)} .
\end{equation}
\end{Th}
The strict inequality matters. At the threshold the drift
$Q-\beta_W$ vanishes and the prefactor is undefined. At $W=2$
we have $\beta_2=\gamma$ and hence
\begin{equation}\label{eqn: ue of qd02}
 \mathbf m_{\mathcal S,-\infty,+\infty}\ltimes\qd_{0,2}
 =\frac{\gamma}{2(Q-\gamma)^2}\LF_{\mathcal S}^{(\gamma,\pm\infty)} .
\end{equation}
On the cylinder use Lebesgue measure on translations and uniform
probability on rotations for $\mathbf m_{\mathcal C,-\infty,+\infty}$.
By rotational invariance and \cite[Theorem B.5]{InteofSLE},
\begin{equation}\label{eqn:ue of qs02}
 \mathbf m_{\mathcal C,-\infty,+\infty}\ltimes\qs_2
 =\frac{\gamma}{4(Q-\gamma)^2}\LF_{\mathcal C}^{(\gamma,\pm\infty)} .
\end{equation}
Here the field on the right is the circle-centered cylinder GFF
minus $(Q-\gamma)|\Re z|$, plus $c$ integrated against
$e^{2(\gamma-Q)c}\,dc$. The factor two between the denominators
in \eqref{eqn: ue of qd02} and \eqref{eqn:ue of qs02} reflects
the two variance rates computed above.

\subsubsection{A disk with a root and an interior point}
The marks $i,0$ fix the chart. We compute the constant of
proportionality in \cite[Proposition 3.9]{FZZ} for our choice of measures.
\begin{equation}\label{eq:ordinary-marked-field}
 \qd_{1,1}=c_{\rm disk}\,\qd_{1,1}(\gamma,\gamma),
 \qquad c_{\rm disk}=\frac{\gamma}{2(Q-\gamma)^2}.
\end{equation}
Here $\qd_{1,1}(\gamma,\gamma)$ is the surface law of
$\LF_{\mathbb H}^{(\gamma,i),(\gamma,0)}$.
By \cite[Theorem 3.4, p.~17]{FZZ}, $\LF_{\mathbb H}^{(\gamma,i)}$
induces $2\pi(Q-\gamma)^2\qd_{1,0}/\gamma$.
A length mark replaces $\qd_{1,0}$ by $\qd_{1,1}$ and adds
$(\gamma,x)$ and $dx$ on the field side
\cite[proof of Proposition 3.9, p.~20]{FZZ}. Integrating the same
length kernel on both sides preserves the coefficient in Theorem~3.4.
The proof on p.~20 of the cited preprint prints its reciprocal
here, so we track the coefficient explicitly.
The map $z\mapsto(z-x)/(1+xz)$ fixes $i$ and sends $x$ to zero.
Its derivative has modulus one at $i$ and $(1+x^2)^{-1}$ at $x$.
By Proposition~\ref{pushforward of LCFT} the integral thus gives
$\pi\qd_{1,1}(\gamma,\gamma)$, proving \eqref{eq:ordinary-marked-field}.

\par\medskip\noindent\textbf{A disk with both ends and an area mark.}
\phantomsection\label{area-in-strip}
For $w>\kappa/2$, put $u=\beta_w$. Add an area mark to
$\mathcal M^{\disk}_{0,2}(w)$. Send the ordered ends to
$+\infty,-\infty$ in the strip and translate the mark to $i\theta$.
The joint measure of field and height is
\[
 \frac{\gamma}{2(Q-u)^2}
 \LF_{\mathcal S}^{(u,\pm\infty),(\gamma,i\theta)}(d\phi)
 \,\mathbf1_{\{0<\theta<\pi\}}\,d\theta
\]
by \cite[Lemma 3.13]{FZZ}. Exchanging the ends sends $\theta$ to
$\pi-\theta$. We use $w=W+2$ for the chord and $w=2$ to check
\eqref{eq:ordinary-marked-field}. Both weights exceed $\kappa/2$.

\chpt{SLE, WELDING AND ROOTED BUBBLES}\label{chpt:SLE}
The previous chapter describes the surfaces on either side of a
welding. To describe their interface we need a law on curves.
We begin with a chord between distinct boundary points and explain
how a force point records the weight of an adjacent disk.
We then compare two ways of closing the chord. Gluing entire
boundaries gives a loop on a sphere. Bringing the two endpoints
together on a disk gives a bubble with a distinguished boundary
root. The latter limit requires a rescaling of the curve measure.

\section{Schramm--Loewner evolution}\label{sec:prelim on SLE}
\subsection{From the domain Markov property to a driving function}\label{subsec:SLE overview}
Schramm's study of loop-erased random walk and uniform spanning
trees \cite{Sch00} led to a way of describing a random planar
curve by a real process. The key is to remove an initial segment
and map the remaining domain back to the original one. Two
properties make this useful. Conformal invariance transports
the law between simply connected domains with a specified start
and target. The domain Markov property says that, conditional on
the past at a stopping time, the rest has the law of a fresh
curve from the tip to the target in the remaining component
containing the target. We regard the tip and target as prime ends.

Work first in $\mathbb H$ with start $0$ and target $\infty$.
An $\mathbb H$-hull is a bounded relatively closed set
$K\subset\mathbb H$ for which $\mathbb H\setminus K$ is simply
connected. The conformal map from $\mathbb H\setminus K$ to
$\mathbb H$ normalized at infinity
has the expansion
\[
 g_K(z)=z+\frac{\operatorname{hcap}(K)}{z}+O(|z|^{-2}).
\]
The coefficient $\operatorname{hcap}(K)$ is the half-plane capacity.
The hull of a growing trace includes the components it has cut off
from infinity. Parametrize it by $\operatorname{hcap}(K_t)=2t$.

Given a continuous real driving function $W_t$, the chordal Loewner
equation is
\begin{equation}\label{eq:review-loewner}
 \partial_t g_t(z)=\frac{2}{g_t(z)-W_t},\qquad g_0(z)=z .
\end{equation}
For each $z\in\mathbb H$ solve up to its maximal lifetime $\tau_z$.
Then $K_t=\{z\in\mathbb H:\tau_z\le t\}$ and $g_t=g_{K_t}$.
The time $\tau_z$ is the swallowing time. A point can be separated
from infinity without being visited by the trace, as in
Figure~\ref{fig:chordal SLE}.

\begin{figure}[htbp]
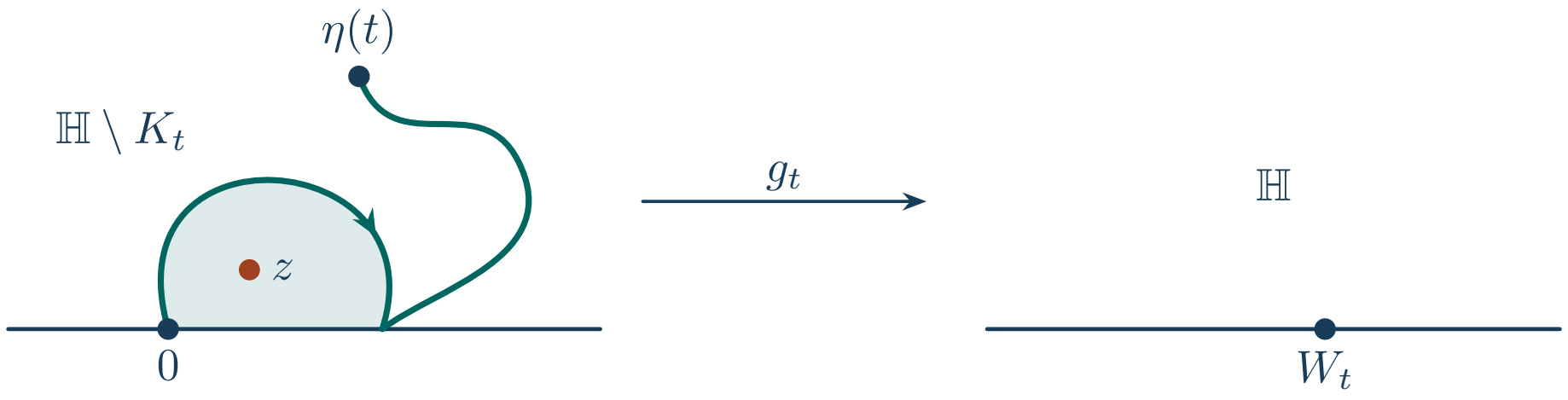

\centering\hullfigure
\caption[The Loewner hull and the driving point]{A deterministic
trace that returns to the real line swallows the shaded region.
The point $z$ is in $K_t$ although the trace misses it. The map
$g_t$ acts on the component containing infinity and sends the tip
prime end to $W_t$.}
\label{fig:chordal SLE}
\end{figure}

For a curve generated by a continuous driver, the map $g_t-W_t$
returns the tip to zero. The two properties above then make the
future driving increments independent of the past and stationary.
A continuous real process with these increments, starting at zero,
is a Brownian motion with possible drift. Invariance under dilation
requires $a^{-1}W_{a^2t}$ to have the law of $W_t$ for every $a>0$,
forcing the drift to vanish. This leads to
\[
 W_t=\sqrt\kappa\,B_t,\qquad \kappa\ge0,
\]
where $B$ is standard Brownian motion. We reserve $W_t$ for the
driver and $W$ without a time index for a disk weight.

The resulting chordal $\sle_\kappa$ is generated by a continuous
trace. It is simple for $0\le\kappa\le4$, has self-contacts for
$4<\kappa<8$, and fills the domain for $\kappa\ge8$
\cite{RoSc2001,LSWust}. The endpoint $\kappa=8$ is treated via
the uniform spanning tree in \cite{LSWust}. In this thesis
$0<\kappa=\gamma^2<4$. Even in this range, adding a force point
can create boundary contacts.

\subsection{Boundary force points}\label{sec:review-force}
A force point is a marked boundary prime end whose position in
the Loewner chart enters the drift of the driver
\cite{LSW03,SLEcoor,MSinteract}. For a start $\omega\in\mathbb R$,
let $v_1,\ldots,v_m$ be finite force points with weights
$\underline\rho=(\rho_1,\ldots,\rho_m)$. Merge coincident points
on each side by adding their weights. The symbols $\omega^-$
and $\omega^+$ distinguish the two sides of the starting point.
Assume that the weights starting at either side sum to more than
$-2$ on that side.

The vertical slit in Figure~\ref{fig:chordal SLE_rho} gives a
deterministic example of the two images of a single starting
point. For the constant driver zero, integrating
\eqref{eq:review-loewner} gives $g_t(z)=\sqrt{z^2+4t}$, with
the branch chosen so that $g_t(z)/z\to1$ at infinity.

\begin{figure}[htbp]
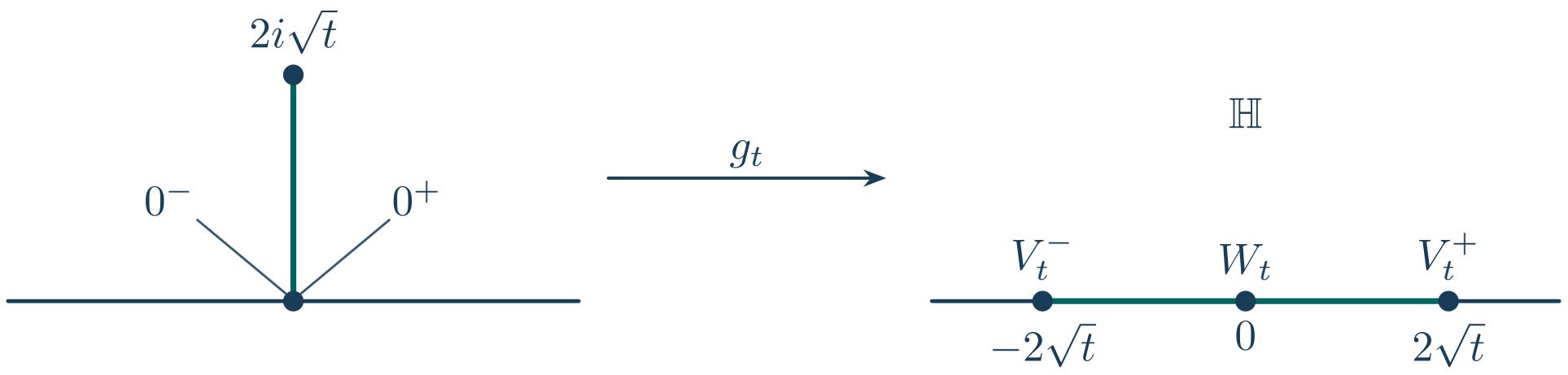

\centering\forcefigure
\caption[The two prime ends at the base of a slit]{The tip of
the slit maps to $W_t=0$. Approaching its base along the negative
or positive real axis gives $V_t^-=-2\sqrt t$ or
$V_t^+=2\sqrt t$, respectively. The two sides of the slit map to
the two halves of the highlighted interval.}
\label{fig:chordal SLE_rho}
\end{figure}

With $W_0=\omega$ and $V_0^j=v_j$, use the system
\begin{equation}\label{SLE_kappa(rho) SDE}
 \begin{aligned}
 dW_t &=\sqrt\kappa\,dB_t+
  \sum_{j=1}^m\mathbf 1_{\{W_t\ne V_t^j\}}
                   \frac{\rho_j}{W_t-V_t^j}\,dt,\\
 dV_t^j&=\mathbf 1_{\{W_t\ne V_t^j\}}
                   \frac{2}{V_t^j-W_t}\,dt,\qquad 1\le j\le m .
 \end{aligned}
\end{equation}
The indicators mean that the integrands are set to zero at equality.
A point at infinity contributes zero drift. Use the solution
which keeps each force point on its prescribed side and spends zero
Lebesgue time at collisions. On each side order finite force points
from the start outward. Stop the first time the driver meets the
$j$th force point on a side for which the sum of the first $j$
weights on that side is at most $-2$. This is the continuation
threshold. Up to it the solution is unique in law and generates a
continuous trace, denoted by $\sle_\kappa(\underline\rho)$
\cite[Definition 2.1 and Theorems 2.2 and 1.3]{MSinteract}.
When every such partial sum exceeds $-2$ the threshold is infinite.
This holds in particular for one force point with $\rho=W-2$ and
$W>0$, and for the two immediate sides of the chordal cutting theorem.

For a single point on the right, subtract the two equations and
put $X_t=(V_t-W_t)/\sqrt\kappa$. Away from collisions,
\[
 dX_t=-dB_t+\frac{\rho+2}{\kappa X_t}\,dt .
\]
This is a Bessel process of dimension $1+2(\rho+2)/\kappa$.
It can return to zero from the interior exactly when this dimension
is below two. With $\rho=W-2$ the collision threshold becomes
$W=\kappa/2$, precisely the transition between a single exterior
disk and a chain of beads. The geometric assertions about the
trace are justified in Lemma~\ref{root-geometry}.

We write $\sle^D_{\kappa,(a;c)\to b}(\rho)$ for the single-force
law in a simply connected domain $D$ from $a$ to $b$ with force
point $c$, using a conformal chart that sends $b$ to infinity.
When the two forces are at $a^-,a^+$ we list the left weight first
and write $\sle_\kappa(\rho_-;\rho_+)$.

\section{Conformal welding of quantum disks}\label{sec:review-welding}
\subsection{A chord in a disk}
Orient a two-ended disk from its first mark to its second. Its
left boundary is the clockwise arc from the first mark to the
second and its right boundary is the other arc. With this
convention the right side of a left disk meets the left side
of a right disk. Write $\mathcal M^{\disk}_{0,2}(W;\ell,\ell')$
for the kernel with left and right boundary lengths $\ell,\ell'$.
The disintegration used in \cite[(2.2)]{Weldisk} is
\begin{equation}\label{eqn:disintegration}
 \mathcal M^{\disk}_{0,2}(W)=
 \int_0^\infty\!\!\int_0^\infty
 \mathcal M^{\disk}_{0,2}(W;\ell,\ell')\,d\ell\,d\ell'.
\end{equation}
A dot in place of a length means integration over that coordinate.
Disintegration alone determines the kernels only up to a Lebesgue-null
set of length pairs. We use a scaling prescription in \eqref{scale-disk}
when we specify the free length to be one.

Given a decorated disk, $\operatorname{Cut}$ records the two
surfaces in left-to-right order. Conversely, welding matches the
two sides by quantum length in opposite boundary orientations.
The product of the two input measures is a law on pairs. A welding
kernel assigns a law on decorated surfaces to such a pair.
\begin{Th}[Chordal cutting, {\cite[Theorems 2.2 and 2.3]{Weldisk}}]\label{Disk welding theorem}
Write $M_w=\mathcal M_{0,2}^{\disk}(w)$.
For $w_1,w_2>0$ put $w=w_1+w_2$. With an independent chordal
$\sle_\kappa(w_1-2;w_2-2)$ drawn between the marked ends, the cut law is
\[
 \operatorname{Cut}_*\big(M_w\otimes\sle_\kappa(w_1-2;w_2-2)\big)
 =C\int_0^\infty M_{w_1}(\cdot,l)\times M_{w_2}(l,\cdot)\,dl .
\]
This is the cut marginal of \cite[(2.3)]{Weldisk}, integrated over
the two free lengths. We also use the decorated identity before
projection. At fixed free lengths the interface is obtained by
identifying equal cumulative quantum lengths from the same end
\cite[paragraph preceding Theorem 2.2]{Weldisk}. On a beaded input
the chords run independently in the beads, and the side lengths
are concatenated in bead order. The constant is finite and positive. For several consecutive disks the same
statement uses the joint interface law of \cite[Definition 2.25]{Weldisk},
integrates each internal length once and sums the weights.
We use the two-disk identity at each cut.
\end{Th}

For the application take $w_1=2$ and $w_2=W$. The left force is
zero and the right force is $W-2$. If the left free arc has
length $b$, the right free arc length $A$, and the seam length
$p$, then the input perimeter is $A+b$ and the two cut perimeters
are $b+p$ and $A+p$. Sending $b$ to zero leaves the entire left
perimeter available for welding. This is the source of the rooted
bubble geometry in Chapter~\ref{chpt:proof of main results}.

\subsection{A loop on a sphere}
The sphere construction of \cite[Sections 2.4 and 2.5]{SLEloopviawelding}
provides a useful comparison. There are no marked ends to line up,
so gluing two whole boundaries of the same length requires a relative
rotation. We describe the loop measure first.

For distinct $p,q\in\mathbb C$, draw a whole-plane $\sle_\kappa(2)$
from $p$ to $q$ and, conditionally on that path, draw a chordal
$\sle_\kappa$ from $q$ back to $p$ in its complement on the sphere.
Denote the concatenated oriented loop law by
$\sle_\kappa^{p\rightleftharpoons q}$. For $d=1+\kappa/8$, write
$\cont_d(\eta)$ for the total $d$-dimensional Minkowski content
of the trace. This is its natural length, obtained by rescaling the
area of its $\epsilon$-neighborhood by $\epsilon^{d-2}$ and passing
to the limit \cite{LR15,SLEloop}. In the convention of
\cite[Equation (2.2)]{SLEloopviawelding}, Zhan's unrooted loop
measure \cite[Theorem 4.2, (4.5)]{SLEloop} is
\begin{equation}\label{def:SLE loop}
 \sle^{\lo}_\kappa(d\eta)=\frac{1}{\cont_d(\eta)^2}
 \iint_{\mathbb C^2}|p-q|^{-2(2-d)}
   \sle_\kappa^{p\rightleftharpoons q}(d\eta)\,d^2p\,d^2q .
\end{equation}
Integrating out two typical content marks contributes the
\emph{square} of the total content. The inverse square in
\eqref{def:SLE loop} cancels this weighting. For the ordinary
unmarked disk use the perimeter disintegration
\begin{equation*}
	\qd = \int_0^\infty \qd(\ell)d\ell. 
\end{equation*}
For fixed $\ell$, apply the sphere welding kernel to
$\qd(\ell)\times\qd(\ell)$. Given the two disks, independently
select a point on each boundary by normalized length, identify the
selected points, and match equal lengths in opposite orientations.
Keep the seam and forget the chosen points. Denote this decorated
output law by $\weld(\qd(\ell),\qd(\ell))$. Set
\begin{equation*}
	\weld(\qd,\qd):= \int_0^\infty \ell\cdot \weld(\qd(\ell),\qd(\ell))d\ell.
\end{equation*}
The factor $\ell$ accounts for integrating the relative shift
in length units over a circle of circumference $\ell$. The two
normalized point choices alone give its uniform probability law.
\begin{Th}[Sphere welding, {\cite[Theorem 1.1]{SLEloopviawelding}}]
\label{Th:Spherewelding}
For $\gamma\in(0,2)$ and $\kappa=\gamma^2$ there exists a finite
positive constant $C$ such that
\[
 \qs\otimes\sle_\kappa^{\lo}=C\,\weld(\qd,\qd).
\]
\end{Th}
Here the loop is drawn independently in an embedding of the sphere
and we retain the resulting decorated surface. In the disk problem
the root fixes the relative shift. We will instead have to normalize
the mass of curves whose endpoints have approached each other.

\section{Rooted bubble measures}\label{Sec: SLE bubble}
We describe two results of Zhan \cite{SLEbubble} that serve
different purposes. The Markov characterization specifies how a
partly drawn bubble continues. The chordal limit fixes the
normalization of the infinite measure. References to numbered
results in \cite{SLEbubble} follow the second arXiv version.
We derive the time change
connecting the Loewner equations to the diffusion in Zhan's
construction so that both descriptions use the same force convention.

\subsection{Curves modulo time change}
The endpoints and the order of traversal matter here, while speed
does not. For a path $f:[0,T_f)\to\mathbb C$ with $0<T_f\le\infty$
and a finite terminal limit, adjoin the endpoint and reparametrize
on $[0,1]$. For curves without constant intervals write $[f]$ for
the class under increasing homeomorphic changes of time. Use the
metric completion $\widetilde\Sigma^{\mathbb C}$ with distance
\begin{equation}\label{metric on curve}
 d([f],[g])=\inf_\theta\sup_{0\le t\le1}|f(t)-g(\theta(t))|,
\end{equation}
where $\theta$ runs over increasing homeomorphisms of $[0,1]$.
For curves through infinity first use the spherical metric.
A rooted loop starts and ends at the same specified point.
For $\omega\in\mathbb C$ write
$\rad_\omega(\eta)=\sup_{z\in\eta}|z-\omega|$ for the Euclidean
radius of the trace about $\omega$. This radius controls the size
of the whole trace. The conformal radius in \eqref{def:cr} measures
the geometry seen from one interior point.

\subsection{The driving point between two force points}
Start with $v^-<W_0<v^+$ and weights $\rho_-,\rho_+>-2$.
The three real coordinates in \eqref{SLE_kappa(rho) SDE} contain
a location, a scale and a relative position. Let
$D_t=V_t^+-V_t^-$ and set
\begin{equation}\label{eqn: Z ratio}
 Z_t=\frac{2W_t-V_t^+-V_t^-}{D_t}.
\end{equation}
The two gaps are $D_t(1+Z_t)/2$ on the left and
$D_t(1-Z_t)/2$ on the right. Substitution into the force-point
equations gives
\[
 dD_t=\frac{8}{D_t(1-Z_t^2)}\,dt .
\]
We use the logarithm of the separation as a new clock,
\begin{equation}\label{eqn:time change of W}
 s=p(t)=\frac\kappa2\log\frac{D_t}{D_0},
 \qquad dp(t)=\frac{4\kappa}{D_t^2(1-Z_t^2)}\,dt .
\end{equation}
Indeed, $D$ has finite variation, so the quotient rule gives
\[
 dZ_t=\frac{2\sqrt\kappa}{D_t}\,dB_t
 +\frac4{D_t^2}\left(\frac{\rho_-+2}{1+Z_t}
                     -\frac{\rho_++2}{1-Z_t}\right)dt .
\]
The identities hold off collisions, and the integral equations
extend through the instantaneous collisions as in
\cite[Lemma 3.3]{SLEbubble}. In particular the quadratic variation
of $Z$ is $(1-Z_t^2)\,dp(t)$ in differential form. Thus
$\widehat Z_s=Z_{p^{-1}(s)}$ satisfies, for a Brownian motion
$\widehat B$,
\begin{equation}\label{eqn:radial bessel}
 d\widehat Z_s=\sqrt{1-\widehat Z_s^2}\,d\widehat B_s
 +\left[\frac{\delta_-}4(1-\widehat Z_s)
       -\frac{\delta_+}4(1+\widehat Z_s)\right]ds,
 \qquad \delta_\pm=\frac4\kappa(\rho_\pm+2).
\end{equation}
This is the \emph{radial Bessel process}, also called a Jacobi
diffusion. The indices $\delta_+$ and $\delta_-$ describe the
behavior at $+1$ and $-1$, respectively.

\subsection{Stationary and killed diffusions}
In this subsection we write $Z$ for the process in the new clock.
When both dimensions are positive, \eqref{eqn:radial bessel} has
a unique strong solution in $[-1,1]$ for all positive times. Write
$\nu_x^{\delta_+,\delta_-}$ for its law from $x$.

\subsubsection{The stationary law}
Set $a_\pm=\delta_\pm/2-1$ and $w(x)=(1-x)^{a_+}(1+x)^{a_-}$.
The generator in the interior has divergence form
\[
 \mathcal L f(x)=\frac{1}{2w(x)}
 \frac{d}{dx}\bigl((1-x^2)w(x)f'(x)\bigr).
\]
The flux vanishes at both endpoints for smooth $f$, since
$a_\pm>-1$. This suggests the stationary density proportional
to $w$. The transition formula makes the claim precise.

\begin{Prop}[{\cite[Propositions 2.19 and 2.20]{SLEbubble}}]
Write $P_n=P_n^{(a_+,a_-)}$ for the Jacobi polynomials orthogonal
for $w(x)\,dx$ on $(-1,1)$ \cite[Table 18.3.1]{orthpoly}, and let
$\lambda_n=n(n+1+a_++a_-)/2$. For $s>0$ the transition density
with respect to $dy$ is
\[
 p_s(x,y)=w(y)\sum_{n=0}^\infty
 \frac{P_n(x)P_n(y)}{\int_{-1}^1P_n(u)^2w(u)\,du}\,e^{-\lambda_ns}.
\]
The term $n=0$ is the invariant density
$p_\infty(y)=w(y)/\int_{-1}^1w(u)\,du$. For some $C,s_0>0$,
all $s>s_0$ and $x,y\in(-1,1)$,
\[
 |p_s(x,y)-p_\infty(y)|\le C p_\infty(y)e^{-(\delta_++\delta_-)s/4}.
\]
\end{Prop}
Integrating the expansion against $p_\infty(x)\,dx$ removes every
nonconstant polynomial by orthogonality. Invariance lets us start
at any real time with density $p_\infty$ and use the same transition
kernels thereafter. The resulting consistent laws give the stationary
process on the whole time axis, denoted by
$\nu_{\mathbb R}^{\delta_+,\delta_-}$. We need the whole axis
because the clock $\frac\kappa2\log D_t$ tends to $-\infty$
when the force points coalesce at the start.

\subsubsection{Killing at the left endpoint}
For separated force points, the change of coordinates in
\cite[Theorem 3]{SLEcoor} represents a finite target by a force
point, with total weight $\kappa-6$. For a force at the starting
prime end we use the stopped representation in
\cite[proof of Theorem 3.10]{SLEbubble}. With the target on the left, take
\[
 \rho_+=\rho,\qquad \rho_-=\kappa-6-\rho .
\]
Since $W=\rho+2>0$ and $0<\kappa<4$, the left dimension satisfies
\[
 \delta_-=\frac{4(\kappa-2-W)}{\kappa}<2 .
\]
It is positive for $0<W<\kappa-2$, zero at $W=\kappa-2$ and
negative for $W>\kappa-2$. The first two cases occur only for
$\kappa>2$. Start the target strictly to the left of the driver
and stop at their first collision, when the target is swallowed.
This is the continuation threshold only for $\delta_-\le0$.
In both regimes the time change holds until swallowing
\cite[Lemma 3.4]{SLEbubble}.

Keep $\delta_+>0$ and allow any $\delta_-<2$, including nonpositive
values. From $x\in(-1,1]$ solve \eqref{eqn:radial bessel} up to
the first hit of $-1$ and kill the process there. This law
$\mu_x^{\delta_+,\delta_-}$ is defined up to its lifetime $\zeta$.
It reaches $-1$ in finite time almost surely
\cite[Section 2, before Lemma 2.21]{SLEbubble}. The comparison
process has $\delta_-^*=4-\delta_->2$, so its stationary law
is available and it avoids $-1$.

\begin{Lemma}[{\cite[Lemmas 2.21 and 2.22]{SLEbubble}}]
Put $a=\delta_-/2-1<0$, $b=\delta_+(2-\delta_-)/8$ and
$M_s=e^{-bs}((1+Z_s)/2)^a$. Let $\mathcal F_s$ be the filtration
of the coordinate process. On histories still alive at a finite
stopping time $\tau$, the Radon--Nikodym derivative for a start
at $x\in(-1,1)$ at time zero is
\begin{equation}\label{eqn:RN mu and nu}
 \left.\frac{d\mu_x^{\delta_+,\delta_-}}
 {d\nu_x^{\delta_+,\delta_-^*}}\right|_{\mathcal F_\tau\cap\{\tau<\zeta\}}
 =\frac{M_\tau}{M_0}.
\end{equation}
There is also a $\sigma$-finite measure
$\mu_{\mathbb R}^{\delta_+,\delta_-}$ on paths defined on
$(-\infty,\zeta)$, finite on $\{s<\zeta\}$ for every fixed real
$s$, with
\begin{equation}\label{eqn:RN on stationary process}
 \left.\frac{d\mu_{\mathbb R}^{\delta_+,\delta_-}}
 {d\nu_{\mathbb R}^{\delta_+,\delta_-^*}}\right|_{\mathcal F_\tau\cap\{\tau<\zeta\}}
 =M_\tau .
\end{equation}
\end{Lemma}
To check the powers, let $H(x)=((1+x)/2)^a$ and denote the
comparison generator by $\mathcal L^*$. Differentiation gives
$\mathcal L^*H=bH$. Under the exponential tilt the drift changes
by $(1-x^2)H'(x)/H(x)=a(1-x)$, replacing $\delta_-^*/4$ by
$\delta_-/4$. Stopping first away from $-1$ justifies this use of
Girsanov's theorem. Removing the stopping levels gives the density
on surviving histories in \eqref{eqn:RN mu and nu}. The second
identity is an entrance law from the remote past. Its density
contains no initial factor $M_0^{-1}$.

\subsection{Recovering the curve and completing the loop}
We return to $\rho_+=\rho$ and $\rho_-=\kappa-6-\rho$.
The comparison diffusion corresponds to an admissible pair of
force weights at the starting point.
Put $\rho_-^*=\kappa-4-\rho_-=\rho+2$. Then
$\delta_-^*=4(\rho_-^*+2)/\kappa=4-\delta_->2$.
For the process with weights $\rho_+,\rho_-^*$ at $0^+,0^-$,
let $D_t=V_t^+-V_t^-$. Here $D_0=0$, so the clock with a nonzero
initial separation cannot be used directly. Instead put
$s=(\kappa/2)\log D_t$ and denote its inverse by $t=q(s)$.
The process $\widehat Z_s=Z_{q(s)}$ has the stationary radial Bessel
law $\nu_{\mathbb R}^{\delta_+,\delta_-^*}$
\cite[Lemma 3.5]{SLEbubble}.

To recover the driver, use
$V_t^+-W_t=D_t(1-Z_t)/2$ and $W_t-V_t^-=D_t(1+Z_t)/2$.
The two force-point equations give
\[
 \frac{dD_t}{dt}=\frac{8}{D_t(1-Z_t^2)},\qquad
 \frac{ds}{dt}=\frac{4\kappa}{D_t^2(1-Z_t^2)}.
\]
These derivative identities hold almost everywhere away from collisions.
The integral version through collisions follows from the force-point
integral equations, with the collision times of zero Lebesgue measure.
Since $D_{q(s)}=e^{2s/\kappa}$, substitution and integration from
$s=-\infty$ give
\begin{align*}
 \widehat V_s^\pm&=\pm\int_{-\infty}^s
       (1\pm\widehat Z_r)e^{2r/\kappa}\,\frac{dr}{\kappa},\\
 \widehat W_s&=\frac{1+\widehat Z_s}{2}\widehat V_s^+
             +\frac{1-\widehat Z_s}{2}\widehat V_s^-,\\
 q(s)&=\int_{-\infty}^s(1-\widehat Z_r^2)e^{4r/\kappa}\,
           \frac{dr}{4\kappa},\qquad W_t=\widehat W_{q^{-1}(t)} .
\end{align*}
The integrals at the lower endpoint are finite since $|\widehat Z|\le1$.
Subtracting the two force-point formulas recovers $e^{2s/\kappa}$.
To see that the stationary construction gives an inverse clock on
all of $(0,\infty)$, note that the stationary marginal has no atom
at either endpoint. By Tonelli $|\widehat Z_r|<1$ for almost every
$r$ almost surely. Hence $q$ is strictly increasing. By stationarity,
$e^{-4s/\kappa}q(s)$ has the law of $q(0)>0$. Thus $q(s)$ tends
to infinity in probability and, by monotonicity, almost surely.
The same reconstruction up to the lifetime under
$\mu_{\mathbb R}^{\delta_+,\delta_-}$ gives the driver measure in
\cite[Lemma 3.6]{SLEbubble}. Denote its associated measure on
capacity-parametrized paths by $\mu_0$.

The capacity clock records the portion of the curve growing in
the component visible from infinity. Let $\mathcal P$ denote the
map that keeps this initial portion and parametrizes it by half-plane
capacity, as in \cite[before (2.11)]{SLEbubble}. More precisely,
stop at the first time the continuing tip no longer grows in the
component with $\infty$ on its boundary, or at completion if this never
happens. The remaining curve, if any, is drawn in a bounded component.
Thus the measure $\mu_0$ on capacity-parametrized paths alone need
not describe a complete rooted loop.

\begin{Th}[Rooted bubbles, {\cite[Theorem 3.7]{SLEbubble}}]
Let\label{Th:existence of bubble via radial bessel} $0<\kappa<4$ and $\rho>-2$. There is a nonzero $\sigma$-finite
measure $m_0=\sle_{\kappa,0}^{\bub}(\rho)$ on counterclockwise
Loewner bubbles rooted at zero in $\mathbb H$ with the following
properties.
\begin{enumerate}
 \item At a strictly positive stopping time determined by the ordered
 curve independently of its speed, on the event that the loop is
 unfinished, the continuation is chordal $\sle_\kappa(\rho)$ in
 the component into which the tip grows. It runs from the tip toward
 the left root prime end. The force prime end is the furthest
 boundary point visited in counterclockwise order from the root,
 viewed from the unvisited arc, as in
 \cite[(3.2)--(3.4) and Remark 3.2]{SLEbubble}.
 \item The image $\mathcal P_*m_0$ equals $\mu_0$.
 \item For every $S>0$, $m_0\{\rad_0(\eta)>S\}<\infty$.
\end{enumerate}
The first and third properties determine the measure up to scale.
For each $f\in\conf(\mathbb H)$ fixing zero it satisfies
\begin{equation}\label{eq:review-bubble-covariance}
 f_*m_0=|f'(0)|^\lambda m_0,\qquad
 \lambda=\frac{(\rho+2)(2\rho+8-\kappa)}{2\kappa}
         =\frac{W(W+2)}{\kappa}-\frac W2 .
\end{equation}
If $\rho\ge\kappa/2-2$ the only real contact is the root.
For $-2<\rho<\kappa/2-2$ the real contacts form a compact subset
of $\mathbb R$ with zero as an accumulation point.
\end{Th}

The Markov property integrates a probability kernel for the
future against the measure on stopped paths. For example, stop
at the first hit of a circle about zero. The third property gives
finite mass to paths reaching that circle. Before the trace hits
the negative ray, the target is $0^-$ and the force point is the
rightmost real point visited, approached from the untouched side.
In the boundary-hitting regime the capacity description ends at
that hit. Zhan appends chordal continuations consistently across
stopping radii \cite[(3.13)--(3.14)]{SLEbubble}.
Lemma~\ref{root-geometry} gives the boundary properties needed
for cutting.

\subsection{The chordal limit and enclosure}\label{subsec: bubble as limit}
We fix the scale by the endpoint separation in
Figure~\ref{fig:SLEbubble_convergence}. For $S>0$ put
$E_S=\{\rad_0(\eta)>S\}$. By \eqref{eq:review-bubble-covariance},
$m_0(E_S)=S^{-\lambda}m_0(E_1)$, so the radius has no positive
atoms. We test weak convergence of finite measures against all
bounded continuous functions on the curve space.\par
\begin{figure}[htbp]
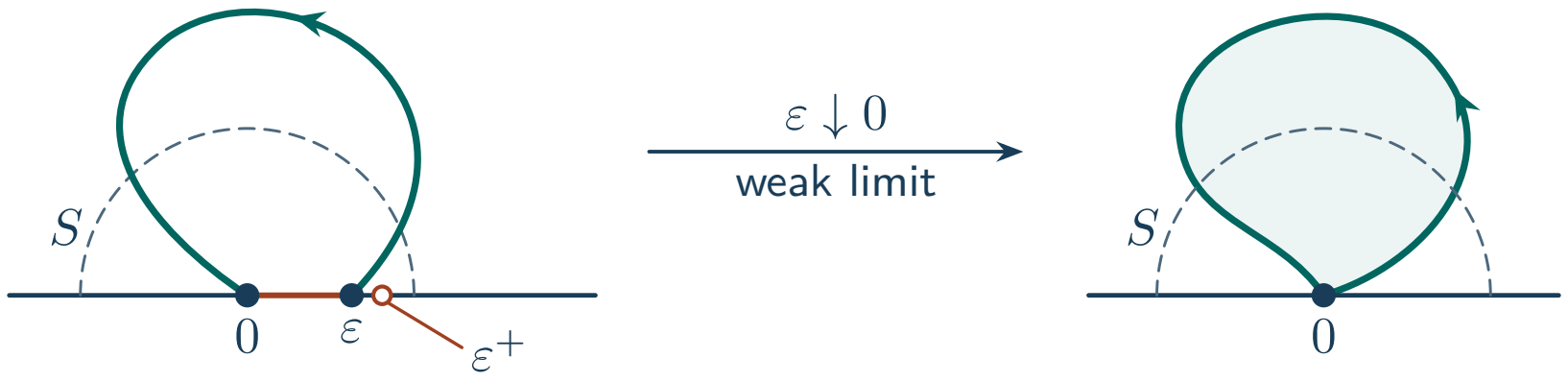

\centering\limitfigure
\caption[Coalescence of the chord endpoints]{The chord runs from
$\varepsilon$ to $0$. The hollow mark denotes the force point
at $\varepsilon^+$, immediately to the right of the start. Keep traces that reach beyond the
dashed semicircle of radius $S$ and multiply the chordal law by
$\varepsilon^{-\lambda}$ before taking the limit.}
\label{fig:SLEbubble_convergence}
\end{figure}

\Needspace{5\baselineskip}
\begin{Th}[{\cite[Theorem 3.10(ii)]{SLEbubble}}]\label{Thm on weak limit}
For $0<\kappa<4$ and $\rho>-2$ put
$\lambda=(\rho+2)(2\rho+8-\kappa)/(2\kappa)$. There is a nonzero
$\sigma$-finite measure $\sle_{\kappa,0}^{\bub}(\rho)$ on
$\bubble_{\mathbb H}(0)$ such that, for $S>0$ and
$E_S=\{\rad_0(\eta)>S\}$, in the metric \eqref{metric on curve},
\begin{equation}\label{equiv: weak limit}
 \varepsilon^{-\lambda}\mathbf1_{E_S}
 \sle^{\mathbb H}_{\kappa,(\varepsilon;\varepsilon^+)\to0}(\rho)
 \xrightarrow{w}\mathbf1_{E_S}\sle_{\kappa,0}^{\bub}(\rho)
 \qquad(\varepsilon\downarrow0).
\end{equation}
\end{Th}

\Needspace{4\baselineskip}
\begin{rem}[Endpoint normalization]
Zhan uses the symmetric endpoints $r,-r$ and the factor $(2r)^{-\lambda}$.
Translation by $r$ gives $\varepsilon=2r$ and also moves the radius
cutoff. To justify this step first restrict the symmetric limit at
$S/2$. Translation changes the distance and the radius by at most
$r$, so for $r<S/2$ the restriction contains every curve needed
in \eqref{equiv: weak limit}. The absence of an atom at $S$ gives
the translated limit by the continuity-set theorem. At a compact
trace avoiding infinity, uniform spherical convergence implies
uniform Euclidean convergence.
\end{rem}

\begin{Def}[Rooted measures]\label{Def of rooted SLE bubble}
Use \eqref{equiv: weak limit} to normalize $m_0$. For $p\in\mathbb R$,
write $m_p=\sle_{\kappa,p}^{\bub}(\rho)$ for the image of $m_0$
under translation by $p$. We omit the force weight when $\rho=0$.
\end{Def}
The welding theorem selects bubbles by the event that they surround
$i$. To pass from a radius cutoff to this event, we first rule out
traces through the marked point and establish the boundary properties
used when cutting along the loop.
\AddToHookNext{env/Cor/before}{\Needspace{7\baselineskip}}
\begin{Lemma}[Geometry at the root]\label{root-geometry}
For $0<\kappa<4$ and $\rho>-2$, almost every counterclockwise bubble
is a Jordan loop with trace of zero planar area and boundary contacts
of zero real length. At $\rho\ge\kappa/2-2$ the only contact is the
root. No fixed interior point or fixed boundary point other than the
root belongs to the trace with positive measure.
\end{Lemma}
\begin{proof}
For chordal SLE from zero to infinity with a force point at $0^+$
we use simplicity, the boundary-hitting threshold and trace
dimension $1+\kappa/8$ \cite[Table 1]{MSlightcone}. In the hitting
regime $-2<\rho<\kappa/2-2$ the intersection with the force side has
dimension $1-(\rho+2)(\rho+4-\kappa/2)/\kappa<1$
\cite[Theorem 1.6]{MWdouble}. At and above the threshold the
trace avoids both open sides.

For clarity, in the hitting regime the unforced side is also
avoided. For a fixed $x<0$ set $L_t=W_t-g_t(x)$ until swallowing,
where $W_t$ is the driver and $V_t$ the right force point. The
equation is
\[
 dL_t=\sqrt\kappa\,dB_t+
       \left(\frac{2}{L_t}-\frac{\rho}{V_t-W_t}\right)dt .
\]
The second drift term is nonnegative and locally integrable since
$\rho<0$ and the force gap divided by $\sqrt\kappa$ is Bessel
of dimension $1+2(\rho+2)/\kappa>1$. Drive the equation with
the second term deleted by the same Brownian motion, starting at
$-x$. Its solution $L^0$ is $\sqrt\kappa$ times a Bessel process
of dimension $1+4/\kappa>2$. Subtracting the equations gives
$L_t\ge L_t^0$ by the integrating factor for $2/(L_tL_t^0)$
before swallowing. Thus no negative rational point is swallowed.
Any landing on the negative ray would swallow such a point.

We detail the extension needed when the right force point $v>0$ is
separated from the starting point zero, with target infinity.
Up to the first collision of $V_t=g_t(v)$ and the driver $W_t$, the
trace is locally absolutely continuous with respect to ordinary SLE,
by stopping on bounded times with $X_t=V_t-W_t$ bounded away from
zero and using Girsanov. In particular the trace stays off the real
line before collision. If there is a collision, the first landing is
strictly beyond $v$, almost surely. To see strictness put
$Y_t=g_t(v+\epsilon)-W_t$, $U_t=(Y_t-X_t)/X_t$. Up to collision
\[
 dX_t=(2+\rho)X_t^{-1}dt-\sqrt\kappa\,dB_t,\qquad
 d\log(Y_t-X_t)=-2(X_tY_t)^{-1}dt .
\]
In the clock $ds=dt/X_t^2$ this yields
\[
 d\log U=\sqrt\kappa\,d\widetilde B_s+
 \left(\frac\kappa2-\rho-2-\frac{2}{1+U}\right)ds .
\]
For $U\le u_0$ with $u_0$ sufficiently small the drift is at most
$-a<0$ since $\kappa/2-\rho-4<0$. In particular the clock need not be independent of the Brownian
motion. Up to the first hit of $u_0$, compare $\log U$ pathwise with
$\log(\epsilon/v)+\sqrt\kappa\,\widetilde B_s-as$, extending the
Brownian motion past the stopping clock if needed. Its all-time
maximum gives a probability at most
$(\epsilon/(vu_0))^{2a/\kappa}$ of reaching $u_0$ from $\epsilon/v$
before collision. Thus at a finite collision, for some $\epsilon>0$
the point $v+\epsilon$ is swallowed too, since $Y_t\le(1+u_0)X_t$
on the complementary event. A first contact swallowing a real interval
must land at its far endpoint or beyond it. Indeed before contact the
trace is interior, and a real point to the right of every contact can
still be joined to infinity in a boundary collar. The continuation now
has force at the right of its tip by the strong Markov property. The
old exposed slit lies on the unforced side. This proves simplicity,
the area and length assertions for the chord, and avoidance of the
closed segment up to the separated force point, apart from its start.
In transferring the null sets, interior charts are locally Lipschitz
and extend across compact untouched boundary subarcs by reflection.

Apply the domain Markov rule in \cite[Theorem 3.7(i), (3.4) and
Remark 3.2]{SLEbubble} at first exit from disks about the root with
radii decreasing to zero. For sufficiently small stops the future
domain is the component containing infinity in the half-plane chart,
with target the left root prime end. The force prime end is the
rightmost visited real point, viewed from the untouched side. Indeed,
in the hitting regime \cite[(3.13)--(3.14)]{SLEbubble} takes the
prefix before killing on $(-\infty,0)$ and appends the untruncated
chordal tail. The same description without killing applies in
the non-hitting regime. We use a countable sequence of exit radii
and restrict at each radius to the event of exit.
The open boundary interval from that force end to the target on
the force side is untouched original boundary, through infinity.
All exposed parts of the old trace are on the unforced side or
between the tip and the force point. The preceding chordal description
therefore gives a simple tail that meets the old trace only at its
start and terminal root. In particular the conformal map back is
one-to-one at all intermediate tail contacts, which lie on open
untouched arcs. As the stopping times decrease to the start, this
proves simplicity away from the closing identification and the two
null-set statements. For the non-hitting regime one can also apply
the support assertion of \cite[Theorem 3.7]{SLEbubble} directly.

Tonelli now gives zero hitting mass at almost every interior point
and at almost every real point. Dilation covariance gives zero mass
at each prescribed nonzero real point on either ray. Thus a fixed
automorphism fixing zero almost surely has no pole on the trace.
Using covariance and transitivity on the interior gives the assertion
there as well.
\end{proof}

\begin{Cor}[Conditioning on enclosure]\label{conditional convergence lemma}
Put $W=\rho+2$ and $\lambda=W(W+2)/\kappa-W/2$. Let $P_r$ denote chordal
$\sle_\kappa(\rho)$ from $r>0$ to $0$ with force point $r^+$, and let $E_r$
mean that the arc together with $[0,r]$ encloses $i$. Write $m_p$ for the
counterclockwise rooted bubble measure and $E(q)=\{q\in D_\eta(p)\}$. Then
\[
 r^{-\lambda}P_r(\cdot\,;E_r)\ \longrightarrow\ m_0(\cdot\,;E(i)),
 \qquad 0<m_0(E(i))<\infty .
\]
In particular the corresponding conditional probabilities converge weakly.
\end{Cor}
\begin{proof}
For small $r$, enclosure forces radius greater than $1/2$. Apply
Theorem~\ref{Thm on weak limit} there. The winding number of the closed
path about $i$ is locally constant under uniform convergence modulo time
change away from paths hitting $i$. The closing interval shrinks to the
root and the exceptional set is null by Lemma~\ref{root-geometry}.
Finiteness follows from the radius restriction. The area inside each
Jordan loop is positive, so Tonelli gives positive enclosure mass for
some point. Covariance gives positivity at $i$, since a fixed pole
avoids the trace and hence also avoids the closed interior almost surely.
\end{proof}

\subsubsection{From enclosure to welding}
Taking the test function $F\equiv1$ in
Corollary~\ref{conditional convergence lemma} gives the asymptotic
\[
 P_r(E_r)\sim m_0(E(i))\,r^\lambda\qquad(r\downarrow0).
\]
At $\kappa=8/3$ and $W=2$ this probability decays quadratically
in $r$. Conditioning divides out $P_r(E_r)$. In the next chapter
we use the \emph{restricted} law $P_r(\,\cdot\,;E_r)$, so the
factor $r^\lambda$ remains in the integral against the density
of the two boundary insertions. Even at fixed $r>0$ the length
$\nu_\phi([0,r])$ is random, so the field must also be taken
into account.

\chpt{ROOTED BUBBLES VIA CONFORMAL WELDING OF QUANTUM SURFACES}\label{chpt:proof of main results}
We now bring the two limits together. The chordal cutting theorem
identifies the surfaces for separated endpoints. The bubble limit
controls the curve as the endpoints merge. To identify the field at
the same time, we integrate over endpoint positions and localize in
the quantum length of the arc between them.
\section{An averaged endpoint limit}\label{sec: curve law}
The chordal cut has a Euclidean parameter $r$, the position of
the initial point, and a quantum parameter $b$, the length of the
unwelded arc on the interior disk. The first determines the law of
the curve. The second depends on the field. Our starting point is a
measure on which both parameters are visible. We restrict $b$ to
$(e^{-T},1)$ and multiply by $1/(Tb)$, so each logarithmic scale
receives equal weight on the disk side. On the embedded side we
will compute the corresponding change of field law.

\medskip\noindent\textbf{Length conventions.}
Write $A$ for the free exterior length and $p$ for the seam length.
The two perimeters are $A+p$ and $b+p$. Before cutting, the perimeter
is $A+b$. Thus the limit $b\downarrow0$ fixes neither $A$ nor $p$.
Here $p$ is a length, whereas in the notation $m_p$ the subscript
is a spatial root.
Figure~\ref{fig:three-lengths} tracks the two ends before the
short arc disappears.

\begin{figure}[htbp]
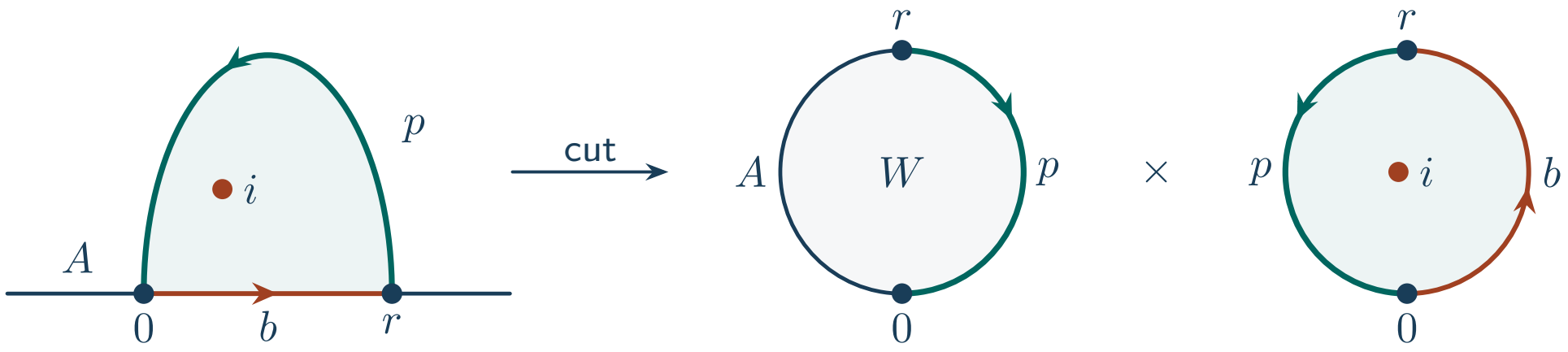

\centering\arcfigure
\caption[The three lengths in the chordal cut]{The cut in
Lemma~\ref{LCFTthree} for $r>0$ and a connected exterior.
The chord runs from $r$ to $0$ and gives both disks a seam of
length $p$. On the interior disk, following the free arc of
length $b$ from $0$ recovers $r$. The two rays on the left
panel form one arc through infinity of total length $A$.}
\label{fig:three-lengths}
\end{figure}

\subsection{The chordal identity}
Let $\kappa=\gamma^2\in(0,4)$ and $W>0$. Put
\[
 u=\beta_{W+2}=\gamma-W/\gamma,\qquad
 v=2u-\gamma=\beta_{2W+2},\qquad \lambda=1-\Delta_v .
\]
Use a chart with area mark $i$, terminal point $0$ and initial point
$r\in\mathbb R\setminus\{0\}$. The unforced arc $J_r$ runs from $0$ to $r$
in increasing order through infinity if necessary.
For either sign of $r$, let $P_r$ be the law of the chord from
$r$ to $0$ with force weight $W-2$ at $r^+$, and restrict to the
event $E_r$ that $i$
belongs to the component adjacent to $J_r$. Put $b=\nu_\phi(J_r)$ and
$A=\nu_\phi(\partial\mathbb H\setminus J_r)$. Consider
\begin{equation}\label{chord-start}
 dN=|r|^{2\Delta_u-2}\,dr\,
 \LF_{\mathbb H}^{(\gamma,i),(u,0),(u,r)}(d\phi)\,
 P_r(d\eta\,; E_r).
\end{equation}
Here $E_r$ is an event of the trace alone, once $r$ is fixed.
We restrict the chordal probability to $E_r$ without renormalizing
it. Its mass $P_r(E_r)$ forms part of the endpoint density.
Throughout this limit the seam length is measured from a cut
surface. The ambient boundary measure $\nu_\phi$ is used only on
the original boundary.

\begin{Lemma}[The area-marked chord]\label{LCFTthree}
Cutting \eqref{chord-start} along the trace gives, up to a positive finite
constant independent of lengths,
\begin{equation}\label{welding equation}
 \mathcal M^{\disk}_{0,2}(W)(dD)\,db\, \qd_{1,1}(p+b)(dU),
 \qquad p=\text{seam length of }D .
\end{equation}
Here $D$ is the exterior disk, $A$ its other length and $U$ the interior
disk. Its second boundary mark is determined by the prescribed length $b$
from the first in the direction of $J_r$. We forget this second mark when
comparing different $b$. In this coupling the free side of $D$
carries the ambient length restricted to the exterior arc, and its
seam agrees with the seam of $U$ in cumulative length from zero.
For a beaded $D$ these identifications include the two endpoints
of each bead interval in the respective traversals.
\end{Lemma}
\begin{proof}
Use Theorem~\ref{Disk welding theorem} of Ang, Holden and Sun
with weights $2,W$ in left-to-right order along the oriented chord
from $r$ to zero. Its left side is adjacent to $J_r$. For the
exterior we list ends in reverse order, starting at zero. This exchanges
the two side labels, so the seam is the second length in
$\mathcal M^{\disk}_{0,2}(W;\cdot,p)$. The disk measure is invariant
under swapping its ends by the strip half-turn and exchangeability of
the two radial halves, and for thin disks also by reversal of Poisson
time. The induced exchange of the length kernels holds up to a null
set of lengths. Indeed for $\sigma$-finite surface laws one may
multiply by a strictly positive integrable density on the surfaces,
use uniqueness for the resulting finite disintegrations and remove
the density. The same argument applies below. For the disk laws,
$\sigma$-finiteness follows directly from the construction. In a
thick disk the zero mode is the supremum of the vertical mean,
which is recoverable modulo translation. Pair the field with a
smooth horizontal approximate identity centered at rational
positions and constant in the vertical direction. The full-height
pairings follow by cutoff as in Section~\ref{sec:matching}.
Shrinking the averaging intervals recovers the continuous vertical
mean at a dense set of locations. In the
thin case one can use the Laplace bound in
Corollary~\ref{side-sums}, which uses only the bead construction.

Mark the weight-two side by its unnormalized area. By locality this
is the same as marking the whole disk and retaining the event that
the point is on that side. More explicitly, before restriction the
measure is obtained by integrating
\[
 M_{W+2}(dS)\,\mu_S(dq)\,P_S(d\eta),
\]
where $P_S$ is the probability law of the chord in the chosen
representative of $S$. The chart pinning $q$ and the two ends
depends on the marked disk alone. For each such disk conformal
invariance transports $P_S$ to the chordal law in the new chart.
Thus the restriction multiplies this kernel by the enclosure
indicator, with no factor depending on the field or on a
conditional probability. In the strip with ends $\pm\infty$ the
unrestricted marked field law is proportional to
$\LF_{\mathcal S}^{(u,\pm\infty),(\gamma,i\theta)}\,d\theta$,
$0<\theta<\pi$, by the \hyperref[area-in-strip]{area-marked strip
formula} with $w=W+2$.

\smallskip\noindent\emph{From height to the initial point.}
Exponentiate, then send $z$ to $z/\sin\theta-\cot\theta$.
The boundary derivatives at zero and infinity cancel in the covariance
rule and the bulk factor is $\sin^{-2}\theta$ since $\Delta_\gamma=1$.
In particular,
\[
 x=-\cot\theta,\qquad dx=(\sin\theta)^{-2}\,d\theta,\qquad
 r=-1/x,\qquad dx=|r|^{-2}\,dr .
\]
In the first half-plane chart the reference measure is therefore
$dx$ with insertions at $x,\infty,i$. Here the initial strip end is $-\infty$, obtained by interchanging
the two equal-weight ends before sampling the chord (equivalently use the strip
isometry $z\mapsto i\pi-z$, replacing $\theta$ by $\pi-\theta$). Thus $x$ is the
initial boundary point, and the force is on its increasing side.
Inverting by $z\mapsto-1/z$ gives $r=-1/x=\tan\theta$ and
$|r|^{2\Delta_u}|r|^{-2}dr$, including both signs and omitting the
single null angle $\pi/2$. In the chart from $x$ to infinity the
unforced side is the ray $(-\infty,x)$. Its image is exactly
$J_r$ for either sign of $r$.

As a check, perform just this change of chart on a weight-two
disk with an area mark. Now $u=\gamma$ and $2\Delta_u-2=0$.
The strip formula gives $\gamma/[2(Q-\gamma)^2]$ times the
three-insertion law integrated against $dr$. Starting instead
with \eqref{eq:ordinary-marked-field} and adding an ordered
length mark at $r$ gives the same law with coefficient
$c_{\rm disk}$. The insertion calculation applies first on
compact arcs off zero, where the old boundary potential is bounded.
The coefficients can be compared on $1<r<2$ with a fixed smooth
field average of integral one in $[0,1]$. This test has finite
positive mass by Gaussian exponential moments.

\smallskip\noindent\emph{From the extra mark to the short length.}
By Definition~\ref{qd with arbitrary marked points} the two ends
of the weight-two disk are ordered length marks. Keep the terminal mark and the bulk
point. Integrating the initial mark by length from the terminal mark
gives $db$ on $(0,L)$ at perimeter $L$, since the normalized marking
density $db/L$ is multiplied by $L$. The seam length is $p=L-b$.
For any nonnegative test $F$ of the disk $V$ with retained marks,
the seam length and the ordered mark distance, the substitution gives
\begin{align*}
 &\int_0^\infty dL\int \qd_{1,1}(L)(dV)
                 \int_0^L F(V,L-b,b)\,db\\
 &\hspace{12mm}=\int_0^\infty dp\int_0^\infty db
                 \int\qd_{1,1}(p+b)(dV)\,F(V,p,b).
\end{align*}
There is no permutation factor, since the two ends were labeled
before the change of variables. The omitted point is recovered by
the boundary quantile. This
identifies the marked weight-two seam kernel for Lebesgue-a.e.\
$p$, by the finite-density argument above. The marked law is
$\sigma$-finite by its length representation and the pinned
formula used in Lemma~\ref{quantum length converges}, whose
zero-mode calculation does not use the chordal identity. The
other factor in the chordal theorem has the same reference $dp$.
Integrating $M_W(dD;\cdot,p)$ over $dp$ then evaluates this
kernel at $p=p(D)$. The exceptional null set contributes zero
regardless of the total masses of the length kernels.

For the pointwise assertion return to the decorated identity in
Theorem~\ref{Disk welding theorem}. Reversing both traversals
replaces a seam coordinate $t$ by $p-t$ on both sides. Marking by
area, restricting to the indicated side and changing charts preserve
this identification. On each untouched free arc the cut and ambient
boundary measures agree by reflection and simultaneous covariance
(Section~\ref{sec:matching}). The chordal identity at fixed free
lengths gives total free length $A$ on the exterior beads. Their
countably many open free arcs already carry this sum, by diffuseness
at their ends. Since the ambient exterior arc also has length $A$,
its residual contacts have zero length. Thus cumulative lengths
agree up to both endpoints of every arc, including after any
accumulation of beads. All interval equalities can first be taken
on countable dense sets and then extended by continuity.
\end{proof}

\subsection{A finite restriction}
For every $W>0$ write
\[
 s=\frac{2W+4}{\kappa}-2,\qquad d=1+\kappa/4-\gamma u,
 \qquad D_*=d+\kappa/2=1-\kappa/4+W .
\]
Then $s+1=2(Q-u)/\gamma>0$ and $D_*>0$.
For $I=[a_0,a_1]\subset(0,\infty)$ of positive length put
\[
 dN_T=\frac{1}{Tb}\,\mathbf1_{\{e^{-T}<b<1,\ A\in I\}}\,dN .
\]
Keep the boundary length measure on the compactified real line.
The unrestricted moment used in the next proposition is available
when $s<4/\kappa$, equivalently $W<\kappa$.
\begin{Prop}[Limit below the moment threshold]\label{Curve Law Prop}
For $0<W<\kappa$ the image of $N_T$ in field, boundary measure,
curve and initial point
converges weakly as a finite measure to
\begin{equation}\label{fusion-limit}
 C\,\mathbf1_{\{\nu_\phi(\mathbb R)\in I\}}
 \LF_{\mathbb H}^{(\gamma,i),(v,0)}(d\phi)\,
 m_0(d\eta\,;E(i))\,\delta_0(dr),
\end{equation}
where the boundary coordinate is $\nu_\phi$ and $0<C<\infty$ is independent
of $I$. One may include the length measure restricted to the free
exterior side, also with limit $\nu_\phi$. Use $H^{-2}_{\rm loc}$ for the fields, boundary measures
weakly and traces uniformly modulo time change.
\end{Prop}
We prove this together with Proposition~\ref{large-field} below.
The distinction between the two limits comes from the power
$A_0^s$ in \eqref{zero-mode-a} below. For $W\ge\kappa$ its order
reaches the boundary chaos moment threshold. Restricting the free
length $A$ to $I$ does not bound $A_0$, since the additive constant
can compensate for an arbitrarily large centered length.

\subsection{A finite comparison for large weights}\label{sec:large-field}
For $W\ge\kappa$ one has $u\le0$ and $s\ge4/\kappa$. We keep the
definition of $N_T$ without assuming that it is finite. Put
$g(z)=(z-i)/(z+i)$, and write $\xi$ for the image under $g$ of the
quantum length on the free exterior arc divided by $A$. In the limit
use the whole boundary divided by its length. Choose an integer $k>s$
and a continuous nondecreasing function $\zeta$ equal to zero on $[0,1]$
and one on $[2,\infty)$, with values in $[0,1]$. For $n=1,2,\ldots$ set
\begin{equation}\label{spread-cutoff}
 H_n(\xi)=\int \prod_{j<l}\zeta(n|x_j-x_l|)
                   \prod_{j=1}^k \xi(dx_j).
\end{equation}
In probabilistic terms we draw $k$ points independently from the
normalized free length. The integrand vanishes if any two points
are within $1/n$ of each other, and equals one if all pairs are
at distance at least $2/n$. Thus $H_n$ is continuous for weak
convergence, and $H_n\uparrow1$ on diffuse measures. At fixed $n$
the covariance between distinct sampled locations is bounded.
This will allow a first-moment estimate to replace the missing
moment of order $s$.

\begin{Prop}[Limit with separated samples]
For\label{large-field} $W\ge\kappa$ and fixed $n$, $H_n(\xi)N_T$ converges as in
Proposition~\ref{Curve Law Prop} with the same cutoff on the right of
\eqref{fusion-limit}. Include $\xi$ as a coordinate. The limiting
constant $C$ is independent of $n$ and $I$.
\end{Prop}

\begin{proof}[Proof of Propositions~\ref{Curve Law Prop} and~\ref{large-field}]
Write $H=1$ if $W<\kappa$, and $H=H_n$ at a fixed $n$ otherwise.
All estimates in this proof may depend on $n$ in the second case.
They will be uniform in $T$ as $T\to\infty$. We first integrate
the zero mode, then analyze separately the two signs of $r$.
For $r>0$ the shrinking Euclidean arc is the interior free arc.
The reciprocal length tilts the Gaussian field and the limiting
law factors into a field measure and a curve measure. For $r<0$
the shrinking Euclidean arc belongs to the exterior. We show
that this second contribution vanishes.

\paragraph{Length moments and separated samples.}
Write $h$ for the free boundary GFF with mean zero on the unit semicircle,
$c$ for the zero mode and $A_0,b_0$ for the lengths at $c=0$.
For $a=A=e^{\gamma c/2}A_0$ the exact substitution is
\begin{equation}\label{zero-mode-a}
 e^{(\gamma+u-Q)c}\frac{dc}{b}
 =\frac{2}{\gamma}a^{-s-1}\,da\,\frac{A_0^s}{b_0},
 \qquad b=a b_0/A_0 .
\end{equation}
Indeed $dc=2\,da/(\gamma a)$ and
$2(\gamma+u-Q)/\gamma=1-s$. The division by $b$ thus contributes
one more factor of $A_0/a$.

On an ordinary
compact interval of positive length the boundary mass has all negative
moments and all positive moments of orders below $4/\kappa$.
Indeed the boundary parameter for unit logarithmic covariance is
$\gamma/\sqrt2$. To apply \cite[Theorems 2.1, 2.11 and 2.12]{RVmom}
one may use the one-dimensional Gaussian comparison field with
covariance at resolution $\epsilon$
\[
 K_\epsilon(x,y)=
 \int_0^{\log(1/\epsilon)}\max(1-e^t|x-y|,0)\,dt.
\]
The tent function is positive definite by convolution of two
interval indicators. Independent increments in the scale variable
give a Gaussian martingale approximation. Its normalized chaos on
the interval is the conditional expectation of the limiting chaos
given these scales, by subcritical uniform integrability. Hence the
quoted moments bound the moments of the approximations by Jensen
for convex powers, including negative powers.

The covariance of the regularized boundary field divided by
$\sqrt2$ differs from $K_\epsilon$ by a bounded amount.
Indeed on a compact boundary chart both are
$\log^+(1/(|x-y|\vee\epsilon))+O(1)$. For $|x-y|\le 4\epsilon$
rescale the direct and reflected logarithms and use boundedness
of their averaged logarithmic singularities. At larger distances
use comparability of distances. This also holds for the lateral
strip field by subtracting the bounded covariance of the vertical
mean on compact intervals. Wick normalization differs from the
length normalization by bounded factors bounded away from zero.
Add an independent common Gaussian of sufficiently large fixed
variance to the comparison field to dominate the covariance
pointwise. Kahane's inequality, then Fatou along an almost surely
convergent subsequence, gives the upper bounds. For negative
powers apply the inequality first to $(x+a)^q$, $a>0$, then send
$a\downarrow0$. For orders in $(0,1)$ on ordinary intervals use
the first moment.

For later use, scaling a boundary interval of size $R$ contributes
$R^{1+\kappa/4}$ and a semicircle average of variance
$2\log(1/R)$ in the unit half-disk centered at zero. This gives
an ordinary $q$th moment of order at most
$C R^{q(1+\kappa/4)-\kappa q^2/4}$. On compact ordinary patches
the same bound for $q>1$ follows by the preceding comparison with
a translated copy of the unit patch, with the same covariance
constant for all subintervals. Near an insertion of strength $u$
we may work in the centered unit patch. On a dyadic annulus of
radius $R$ the additional factor is comparable to $R^{-\gamma u/2}$.
Separating the semicircle average at the outer radius gives the
bound $C R^{q(1+\kappa/4-\gamma u/2)-\kappa q^2/4}$.
The centered patch estimate for $q<1$ here uses the exact scale
decomposition before Jensen. On a different patch one may equally
compare in the reverse covariance direction for concave powers,
adding the independent Gaussian to the field being estimated.
Sum by subadditivity for $q\le1$ and Minkowski otherwise. Thus all
positive orders below $\min(4/\kappa,2(Q-u)/\gamma)$ are available.
Use an ordinary subinterval for inverse moments. A finite cover by
charts makes the bounds uniform for compact families of separated
marks.

For $W\ge\kappa$ an additional estimate compensates for the
unavailable moment of order $s$.
Write $\sigma$ for the unnormalized free
exterior measure at zero mode zero, pushed to the circle, and $M$ for
its mass. This notation applies also after the Gaussian shift of the
short-arc calculation. For $0<a\le k$ one has
\[
 M^a H_n(\sigma/M)
 \le \left(\int_{\min_{j<l}|x_j-x_l|>1/n}\prod_{j=1}^k\sigma(dx_j)
      \right)^{a/k}.
\]
Indeed $H_n\le H_n^{a/k}$ and the integrand in \eqref{spread-cutoff}
is bounded by the separation indicator.

The separated integral on the right has bounded first moment, uniformly
in the endpoint in the charts used below. In the chart $|r|\le1$
all boundary insertion factors are bounded above uniformly since
$u\le0$. More explicitly, the deterministic factor due to a charge $u$
at $r$ on the line is $(|x-r|/|x|_+)^{-\gamma u/2}$, and the additional
short-arc shift is nonpositive. The bulk charge is bounded on the
boundary in the compactified chart. For $|r|\ge1$ invert the chart
first, using the pinned LF law with endpoints $\infty,-1/r$.
The charge at infinity has the same upper bound in a local chart there.
The background, semicircle normalization and change to the circle
give bounded reference densities there as well. In fact the uncharged
boundary first moment on the line is proportional to
$|x|_+^{\kappa/2-\gamma Q}dx=|x|_+^{-2}dx$. For distinct points at
distance at least $1/n$ the cross covariances of the centered field are
bounded uniformly in the circle chart. The Gaussian exponential formula
at regularization scale smaller than the separation, followed by Fatou
on the open separated set, proves the first-moment bound. Equivalently
one can cover the separated set by finitely many products of disjoint
compact arcs in local charts and use the same calculation on each product.

The same argument applies in the inverted chart since
$g(-1/z)=-g(z)$, which leaves all separations unchanged.

Choose a moment order $q$ and a H\"older exponent $P>1$ as follows.
If $W<\kappa$, take
\[
 \max(0,s)<q<\min(4/\kappa,s+1,4D_*/\kappa),\qquad
 P\max(s,0)<q .
\]
The interval is nonempty since $4D_*/\kappa-s=1+2W/\kappa$.
If $W\ge\kappa$, take any
$0<q<\min(4/\kappa,s+1,4D_*/\kappa)$ and $1<P<k/s$.
Put $P'=P/(P-1)$ and $J=2P'$, so that $1/P+2/J=1$.

Choose $t_0>\log 4$ large enough that the masses of
$r^{-\lambda}P_r(\cdot\,;E_r)$ for $0<r<e^{-t_0}$ are bounded,
by Corollary~\ref{conditional convergence lemma}. For
$e^{-t_0}\le |r|\le1$, both arcs contain ordinary intervals of
uniformly positive size away from the marks. Thus $b_0^{-1}$ is
bounded in $L^{P'}$, and $A_0^s H$ in $L^P$, by the preceding
estimates. For $|r|\ge1$ use the chart $x=-1/r$. By
Lemma~\ref{LCFTthree} its scalar is $dx$ with separated insertions
at $x,\infty$, $|x|\le1$. The same estimates hold in that chart.
All remaining deterministic prefactors are bounded on these
compact parameter ranges. Using \eqref{zero-mode-a} and bounding
the curve probability by one gives an $O(T^{-1})$ contribution
away from $|r|<e^{-t_0}$.

\paragraph{The short unforced arc.}
Let $r=e^{-t}$ with $t>t_0$. The semicircle average $X_t$ of $h$ at radius $r$ has
variance $2t$ and
$\operatorname{Cov}(h(z),X_t)=2\min(t,\log^+(1/|z|))$.
Inside the unit half disk $h(r\,\cdot)-X_t$ has the unit-scale
law independent of $X_t$, by subtracting this covariance.
Denote the rescaled field by $\widetilde h_t$. Writing $Z_t$ for the
boundary chaos integral on $[0,1]$ in this field with deterministic weight
$|y(1-y)|^{-\gamma u/2}$ gives
\[
 b_0=r^d e^{\gamma X_t/2}Z_t(1+O(r^2)).
\]
Here scaling the boundary regularization contributes $r^{1+\kappa/4}$,
and the two boundary insertions contribute $r^{-\gamma u}$. The
remaining multiplier under the integral is
$(1+r^2y^2)^{-\kappa/2}$. Thus the relative error is uniform since $G_{\mathbb H}(ry,i)=-\log(1+r^2y^2)$ there.
The $Z_t$ have a common law $Z$ with the moments above.
The field prefactor at $i,0,r$ is
$2^{-\kappa/2}r^{-u^2/2}(1+r^2)^{-\gamma u/2}$. Extracting the finite
curve measure $r^{-\lambda}P_r(\cdot\,;E_r)$ leaves the power
\[
 2\Delta_u-1-u^2/2+\lambda=d+\kappa/4 .
\]
After division by $b_0$, apart from $Z_t^{-1}$ and factors tending uniformly
to positive constants, the density is $\exp(-\gamma X_t/2-\kappa t/4)$.
Since $\operatorname{Var}X_t=2t$, this exponential has mean one.
Gaussian translation replaces $h(z)$ by
$h(z)-\gamma\min(t,\log^+(1/|z|))$ and leaves the independent
rescaled field, hence $Z_t$, unchanged. To read off the limiting
charge, use $G_{\mathbb H}(z,0)=2\log^+(1/|z|)$. Away from zero,
\[
 \frac u2\big(G_{\mathbb H}(z,0)+G_{\mathbb H}(z,r)\big)
 -\gamma\min(t,\log^+(1/|z|))
 \longrightarrow \frac{2u-\gamma}{2}G_{\mathbb H}(z,0).
\]
This is the origin of the charge $v$. We still have to control
the length near zero and the reciprocal of the small-scale factor
$Z_t$ in the joint limit.

Write $A_t',b_t'$ for the lengths at zero mode zero after the
shift, and $\xi_t$ for the normalized exterior measure. Then
\[
 b_t'=e^{-D_*t+\gamma X_t/2}Z_t(1+O(e^{-2t})) .
\]
All assertions below use the original centered Gaussian probability
with the shift now in the deterministic potentials. Let $L$ be the
total boundary length at $c=0$ for the fused field with charges
$(\gamma,i),(v,0)$, and $\xi_\infty$ its normalized boundary
measure on the circle.

\paragraph{A uniform integrability estimate.}
We claim $A_t'\to L$ in probability, jointly with
$\xi_t\to\xi_\infty$. On an annulus $R<|x|\le2R$ with
$2r\le R<1/4$, the shifted deterministic boundary multiplier
is bounded by a constant times $R^{-\gamma v/2}$.
Scaling out a semicircle of radius $2R$ gives the moment bound
\[
 C R^{q(1+\kappa/4-\gamma v/2)-\kappa q^2/4}
    = C R^{qD_*-\kappa q^2/4}.
\]
For $|x|\le 2r$ use radius $2r$ instead. In the rescaled
coordinates the charges are separated at $0,1/2$ and the shift
differs from $-\gamma t$ by at most $\gamma\log 2$. The bound at
$R=r$ follows since $q<s+1$ and $q<4/\kappa$. The same annular
estimate holds for the fused field all the way to zero.
Writing $\varepsilon_q=qD_*-\kappa q^2/4>0$ and summing geometrically,
we get a bound $C\delta^{\varepsilon_q}$ for the $q$th moment of
the mass inside $|x|<\delta$ for $2r<\delta<1/4$, for both measures.
For $q>1$ sum the $q$th roots before taking the power.
Off this interval the multipliers converge uniformly against a
common chaos, using inversion near infinity. This proves the claim
by truncation, since $0<L<\infty$ almost surely. All inverse moments
of $A_t'$ are bounded uniformly by using a fixed ordinary interval
on the long arc.

For some $0<\theta_0<1$ we obtain the uniform bounds
\begin{equation}\label{fusion-ui}
 \sup_{t>t_0,\ 0\le \theta\le \theta_0}
 \left\|(A_t')^{s-\theta}H(\xi_t)\right\|_P<\infty,\qquad
 \sup_{t>t_0,\ 0\le \theta\le \theta_0}\left\|Z_t^{\theta-1}\right\|_J<\infty .
\end{equation}
Indeed for $W<\kappa$ split at $A_t'=1$ and use $P\max(s,0)<q$
and the inverse moments. For $W\ge\kappa$ take $\theta_0<s$ and use
the separated integral above to power $P(s-\theta)/k<1$. The second
bound follows from the common law of $Z_t$ and its inverse moments.
In particular, with
\[
 F_t=(A_t')^s H(\xi_t),\qquad F=L^s H(\xi_\infty),
\]
the products $F_t Z_t^{-1}$ are bounded in $L^{2P/(P+1)}$.
Also $F_t\to F$ in $L^{P_*}$ for every $1\le P_*<P$ by convergence in
probability and the uniform $L^P$ bound.

\paragraph{Separation of the two Gaussian scales.}
For every bounded measurable functional $G$ of $h$,
\begin{equation}\label{fusion-mixing}
 \lim_{t\to\infty}\mathbb E[F_t Z_t^{-1}G(h)]
   =\mathbb E[Z^{-1}]\,\mathbb E[F G(h)] .
\end{equation}
In fact for $|z|<1$ and $w$ in any fixed compact subset of
$\mathbb H$, eventually
\[
 \operatorname{Cov}(\widetilde h_t(z),h(w))
 =-\log|1-rz/w|-\log|1-rz/\bar w| .
\]
This identity of kernels follows by subtracting the semicircle
average. Its absolute value is at most $C r/|w|$ uniformly in $z$.
Consequently any two finite families of smooth test pairings of
$\widetilde h_t$ and $h$ converge jointly to independent Gaussian
families with their original marginal laws. This gives factorization
for products of bounded continuous cylinder functions. These
functions are dense in $L^2$ of either fixed marginal by conditioning
on increasing finite sets of generating tests and then approximating
in the finite-dimensional laws. Cauchy--Schwarz controls the
approximation error uniformly in $t$, so factorization holds for
two fixed square-integrable functionals as well.

The functional giving $Z_t$ from $\widetilde h_t$ is fixed.
On compact subintervals of $(0,1)$ use the same regularization
sequence in rescaled coordinates for the common field law. The
resulting masses are measurable from the open half-disk by the
reconstruction in Section~\ref{sec:matching}. Exhaust
$(0,1)$ and use the endpoint estimates above. Apply factorization
with $Z_t^{-1}$ and $(F\wedge M)G(h)$. Removing $M$ costs at most
$\|Z^{-1}\|_{P'}\|G\|_\infty\|F-F\wedge M\|_P$ uniformly in $t$.
Replacing $F$ by $F_t$ costs at most
$\|G\|_\infty\|Z^{-1}\|_{P_*/(P_*-1)}\|F_t-F\|_{P_*}$ for any $1<P_*<P$.
This proves \eqref{fusion-mixing}. No independence between $A_t'$
and $Z_t$ at a finite scale was used.

\paragraph{The logarithmic window and the joint law.}
For $a\in I$ set $b(t,a)=a b_t'/A_t'$. Here we use
$z=t/T=-T^{-1}\log r$, a rescaled Euclidean separation.
At fixed $z>0$ put $t=Tz$.
Then $T^{-1}\log b(t,a)\to -D_*z$ in probability. Indeed
$X_t/T\to0$ in $L^2$, the $\log Z_t$ have a common finite law
and $\log A_t'\to\log L$ in probability. Thus the window indicator
converges in probability to $\mathbf1_{\{z<1/D_*\}}$ except at the
single value $z=1/D_*$.

For precision let $Y_{t,a}$ denote the field after adding
$2\log(a/A_t')/\gamma$, both boundary measures (whole and exterior)
with the same length rescaling, and $r$. Write $Y_{\infty,a}$ for
the fused field with additive constant $2\log(a/L)/\gamma$, its
boundary measure in both slots and endpoint zero. Then
$Y_{t,a}\to Y_{\infty,a}$ in probability. On compact interior sets
the deterministic potentials converge locally uniformly after
subtracting the common bulk singularity, which gives the asserted
field convergence. The measures converge by the preceding bounds
and $b(t,a)\to0$.

Let $\Phi$ be a bounded Lipschitz test of these data and the curve,
and put $\pi_t=r^{-\lambda}P_r(\cdot\,;E_r)$,
$\pi_\infty=m_0(\cdot\,;E(i))$. After substitution the positive
small-endpoint integral is
\begin{equation}\label{fusion-test}
 \frac{2}{\gamma}2^{-\kappa/2}
 \int_I a^{-s-1}\,da\int_{t_0/T}^\infty
 \mathbb E\!\left[
  R_t F_t Z_t^{-1}\mathbf1_{\{e^{-T}<b(t,a)<1\}}
  \Phi_t(Y_{t,a})\right]\,dz ,
\end{equation}
with $\Phi_t(y)=\int\Phi(y,\eta)\,\pi_t(d\eta)$,
$t=Tz$ and $R_t=1+O(e^{-2t})$ uniformly, by the two
prefactors computed above. Here $R_t$ is the product of
$(1+r^2)^{-\gamma u/2}$ and the reciprocal of the short-length
correction $b_0/(r^d e^{\gamma X_t/2}Z_t)$, unchanged by the
shift. The masses of $\pi_t$ are bounded.
Replacing $Y_{t,a}$ and the indicator by their limits inside
the expectation costs $o(1)$ at fixed $a,z$ away from the exceptional
value, by \eqref{fusion-ui} and boundedness.
Indeed the test difference is bounded and tends to zero in
probability, hence goes to zero in every $L^p$ with $1\le p<\infty$,
in particular in the dual exponent $J$ of $2P/(P+1)$. For each fixed
$Y_{\infty,a}$, weak convergence of $\pi_t$ gives convergence of
the curve integral. Bounded convergence in probability and the
same moment bound justify its replacement. We may now apply
\eqref{fusion-mixing} to the resulting fixed function of $h$.

To integrate in $z$, for $0<\theta\le \theta_0$ use
$\mathbf1_{\{b(t,a)>e^{-T}\}}\le \exp(\theta T) b(t,a)^\theta$.
H\"older with exponents $P,J,J$ bounds the absolute expectation
in \eqref{fusion-test} by
\begin{align*}
 &C\exp\{\theta T-\theta D_*t\}
 \|(A_t')^{s-\theta}H(\xi_t)\|_P\|Z_t^{\theta-1}\|_J
 \|\exp(\theta\gamma X_t/2)\|_J\\
 &\qquad\le C'\exp\{\theta T-(\theta D_*-\kappa J\theta^2/4)t\}.
\end{align*}
Choose $\theta$ so that $\kappa J\theta/4\le D_*/4$. For $z\ge4/D_*$ and
$T\ge1$ this gives the integrable bound $C'\exp(-\theta D_*z/2)$.
On bounded $z$-intervals use \eqref{fusion-ui} without the window.
These estimates are uniform in $a\in I$. Integration gives
$\mathbb E[Z^{-1}]/D_*$ times the fused integral, since
$\gamma+v/2-Q=-s\gamma/2$ and undoing the length substitution
produces exactly $(2/\gamma)a^{-s-1}L^s\,da$ on the fused side.
Thus the constant in \eqref{fusion-limit} is
$C=\mathbb E[Z^{-1}]/D_*$ in this normalization.

\paragraph{The opposite orientation.}
For $r=-e^{-t}$ the exterior arc shrinks to zero angular diameter.
If $W\ge\kappa$, $H_n$ therefore vanishes for all sufficiently large
$t$ at fixed $n$, since $k>s\ge4/\kappa>1$. The remaining endpoints
are separated and contribute $O_n(T^{-1})$ as before.

For $W<\kappa$ bound the curve probability by one. Now the
short length is $A_0$, with the reflected version of the short-arc
formula. The power in $dt$ cancels because
\[
 2\Delta_u-1-u^2/2+ds-\kappa s^2/4=0 .
\]
The remaining Gaussian tilt
$\exp(s\gamma X_t/2-s^2\kappa t/4)$ shifts the field by
$s\gamma\min(t,\log^+(1/|\cdot|))$. It preserves the reflected
$Z_t$, whose $s$th power is bounded in $L^P$. On the long arc use
two lower bounds for the shifted $b_0$. A fixed interval in
$[1/2,1]$ gives a mass $B_t$ with uniformly bounded inverse
moments. The subarc $[|r|/4,|r|/2]$ gives at least
\[
 c\,e^{-(d-s\kappa/2)t+\gamma X_t/2}Y_t,\qquad
 d-s\kappa/2=\kappa/4-1<0 ,
\]
where $Y_t$ has uniformly bounded inverse moments by rescaling
to a compact interval away from both charges. For $0<\theta<1$ the
reciprocal of the long length is bounded by the product of the
two bounds to powers $-(1-\theta)$ and $-\theta$. Use $P,J,J$ on $Z_t^s$,
$B_t^{\theta-1}Y_t^{-\theta}$ and $\exp(-\theta\gamma X_t/2)$, respectively,
with Cauchy--Schwarz for the middle norm. Dropping the window,
the remaining $t$-integrand is bounded by
\[
 C\exp\{[-\theta (1-\kappa/4)+\kappa J\theta^2/4]t\}.
\]
This is integrable for small fixed $\theta >0$, leaving $O(1/T)$.
This proves both propositions, including convergence of total mass.
\end{proof}

\section{Identification of the cut surfaces}\label{sec:field law}
Convergence of the field and curve alone does not identify the
quantum lengths on the new boundary. We therefore keep two records
of each chordal sample. The embedded record consists of the field,
trace and original boundary measures. The disk record consists of
the marked interior and the ordered exterior components, each with
its two side measures. We first compute the limiting disk marginal.
The central geometric step, Lemma~\ref{closed-cuts}, shows that
in any joint limit the two records still describe the same cut.
This lets us work without a continuity theorem for conformal welding.

The two weight thresholds play different roles. At $W=\kappa/2$
the exterior changes from a chain to a single disk. At $W=\kappa$
the field calculation first needs separated samples. Thus the
estimates in Sections~\ref{sec:energy}--\ref{sec:large-cut} for removing
the restriction are only needed in the single-disk case. The two
ranges meet in the proof of Theorem~\ref{Conditional Welding} at
the end of this section.

Fix a compact interval $I\subset(0,\infty)$ of positive length, and
denote the right side of \eqref{fusion-limit}, including $C$, by
$\mathcal L_I$ for every $W>0$. Include in the embedded coordinates
the free exterior boundary measure of mass $A$. In the limit this
is the whole boundary measure. Denote the disk marginal of $N_T$ by
$\mathcal B_T$ in the coordinates below. Write
\[
 M_W=\mathcal M^{\disk}_{0,2}(W),\qquad
 \tau=1-4/\kappa<0,\qquad z=-T^{-1}\log b\in(0,1).
\]
The variable $z$ here records the logarithmic scale of the quantum
length $b$. The Euclidean variable $t/T$ used in \eqref{fusion-test}
has already been integrated out. There is no identification of the
two scale parameters.

\begin{Lemma}[The law on pairs of disks]\label{quantum length converges}
Let $D$ be the exterior, with free length $A$ and seam length $p$.
Let $U$ be the interior rescaled to perimeter one with the terminal
boundary mark and bulk point retained. There is a probability $\Pi$
on such shapes and a constant $c_{\rm in}>0$ with
$\qd_{1,1}(l)=c_{\rm in}l^\tau(S_l)_*\Pi$, where $S_l$ adds
$(2/\gamma)\log l$. Write $c_{\rm ch}$ for the factor multiplying
\eqref{welding equation} to give the cut law of \eqref{chord-start}.
For all $W>0$,
\begin{align}
 d\mathcal B &= c_{\rm ch}c_{\rm in}\,\mathbf1_{\{A\in I\}}
          p^\tau M_W(dD)\,\Pi(dU)\,dz,\qquad 0<z<1,\label{disk-base}\\
 d\mathcal B_T&=\left(1+\frac{e^{-Tz}}p\right)^\tau d\mathcal B .
 \label{disk-density}
\end{align}
The densities increase to one. For $0<W<\kappa$, $\mathcal B$ is
finite and nonzero and the convergence is in total variation.
\end{Lemma}
\begin{proof}
The pinned law of $\qd_{1,1}$ is proportional to
$\LF_{\mathbb H}^{(\gamma,i),(\gamma,0)}$ by
\eqref{eq:ordinary-marked-field}. Write $\phi_0$ for its field before
the additive constant and $L_0$ for its perimeter. Substituting
$l=e^{\gamma c/2}L_0$ gives
\[
 e^{(3\gamma/2-Q)c}\,dc
   =\frac2\gamma l^{1-4/\kappa} L_0^{4/\kappa-2}\,dl.
\]
Thus $\Pi$ is the law of $S_{1/L_0}\phi_0$ after weighting the
centered probability by $L_0^{4/\kappa-2}$ and normalizing.
Including the bulk prefactor, we obtain
$c_{\rm in}=c_{\rm disk}\,2^{1-\kappa/2}
\mathbb E[L_0^{4/\kappa-2}]/\gamma$.
This is positive and finite by Section~\ref{sec: curve law}.
The moment threshold at the insertion is $4/\kappa-1$ and
negative orders are unrestricted.
This calculation holds for the marked disk independently of any
cutting argument. Now apply Lemma~\ref{LCFTthree}
and substitute $b=e^{-Tz}$. The mark contributes $db$, so the window
$|db|/(Tb)$ becomes $dz$ and the interior contributes $(p+b)^\tau$.
This proves both identities by Tonelli, even for infinite total mass.
For $W<\kappa$ the mass of $\mathcal B_T$ is that of $N_T$, which
converges to a finite positive value by Proposition~\ref{Curve Law Prop}.
Monotone convergence identifies that value with $\mathcal B(1)$.
The variation norm of the difference is the difference of masses
since the density is at most one.
\end{proof}

\subsection{Coordinates and convergence of cut charts}\label{sec:matching}
Two orderings enter the disk record. The geometric order says how
beads occur along the boundary, even when their endpoints
accumulate. An enumeration by size lets us prove convergence one
bead at a time.
A marked interior is represented on the disk by sending its bulk point
to zero and its retained boundary mark to one. Represent each exterior
bead on the strip by its two ends and translate to put the free-side
length median at horizontal coordinate zero. Always order beads from
the terminal end. Record both side measures on the compactified sides,
the two lengths and the cumulative length preceding the bead on each
side. These cumulative lengths are sums over \emph{all} earlier beads
in the geometric order, which need not have a first element.
Enumerate by decreasing free length, with ties broken
by the cumulative free length. Store the order along the boundary
as a separate coordinate. Each positive length has only finitely many
predecessors in the enumeration, since the lengths sum to $A<\infty$.
Use a cemetery symbol to pad finite lists. The strip has a fixed
conformal identification with a disk taking the ends to two fixed
boundary points.

\paragraph{The measurable data.}
Use local $H^{-2}$ coordinates for fields, finite measures with the
weak topology on compactified sides, and real and discrete coordinates
for lengths, order, presence and marks. Retain the unit interior,
its boundary measure, and the variable $z$ of \eqref{disk-base}. The
ambient product is Polish. We use standard Borel subsets for the
actual samples. The sums over predecessors are increasing limits of
finite sums. The rank of a bead can be counted by comparisons with
all other beads, and a quantile is an infimum tested on a countable
dense set. Thus the record and all its consistency conditions for
order, length, diffuseness and full support are Borel. No closedness
of the set of valid records is assumed.

For curves use the completion in the uniform metric modulo time
change, in a bounded chart. It is separable by polygonal approximation.
Oriented simple arcs and rooted Jordan loops form a Borel subspace
and admit measurable parametrizations. Indeed choose a countable
family of continuous tents $f_j$ with values in $[0,1]$ on the
closed disk, supported on balls with rational centers and radii
and positive inside them. Parametrize by the increasing clock
\[
 c_\eta(t)=\sum_{j\ge1} 2^{-j}\max_{s\le t} f_j(\eta(s)),
\]
subtracting its initial value and dividing by its total increment.
It is continuous and strictly increasing on a simple arc or loop,
since each nonempty time interval visits a point outside the
preceding compact trace. This clock is intrinsic to the oriented
prefixes. Simplicity is Borel by testing minimum separations on
compact sets of pairs of times away from the diagonal and, for a
loop, the identified ends. The paths whose normalized clock equals
$t$ are therefore a Borel set of continuous paths. Projection to
the completion is continuous and injective on this set. Indeed
uniform convergence after alignment makes the clocks uniformly
close too, by truncating the sum. For two normalized paths at
distance zero the aligning homeomorphisms thus tend to the identity.
The Borel injection theorem gives the assertion.

\paragraph{Recovering embedded charts.}
The open free arcs are enumerated by a dense countable set of angles,
discarding repeats and cutting at the marked ends. Endpoints follow
from the closed contact set, using distances on compact subarcs.
Choose a rational interior base point in each adjacent component
by moving into a ball about an untouched point disjoint from the
trace. For the interior use the bulk point. These choices can be
made by first successes in countable lists.

Here is a direct measurability argument for the Riemann maps.
Write $K$ for the union of the trace and ambient circle. Among
continuous maps $F$ on the closed disk into the closed ambient
disk require holomorphicity and injectivity in the open disk,
$F(0)$ equal to the chosen base point, $F'(0)>0$ real,
$F(\mathbb D)\cap K=\varnothing$ and $F(\partial\mathbb D)\subset K$.
These are Borel conditions by Morera's criterion on rational
triangles, separation on compact subsets and uniform distance tests.
The image of the open disk is the entire component, since it is
open and relatively closed there by the boundary condition.
The map is unique. Projection of this Borel graph to the input
coordinates is injective, so its domain and inverse are Borel.
Existence holds in the Jordan cases by boundary extension and
in the one-contact exterior by local connectedness of the union
of the two Jordan boundaries. For the limit with many contacts
the required maps will also be exhibited in Lemma~\ref{closed-cuts}.

An open free arc has a unique local inverse on the boundary by
reflection. Its two one-sided limits give the end prime ends,
using the order of the arc, even when they land at the same point.
These operations are Borel by unique preimages on the open arc
and sequential limits there. Use the \emph{ambient} length median
on this arc as the third prime end. The three-point map to the
strip and the bulk-root normalization of the interior are then
measurable. In particular the exterior strip can be tested before
any assertion about the quantum length of the limiting seam.
Transport of fields is Borel by pairing with transported smooth
tests on compact exhaustions. Failed constructions are assigned
a cemetery value.

\paragraph{Measures in the charts.}
We use Borel versions of quantum length and area. On compact
patches use smooth regularizations and the measurable limits of
the chaos approximations, with a cemetery value on failure of
convergence. Weak limits are tested on a countable determining
family. One can use the simultaneous versions of
\cite[Theorems 1.4 and 4.3]{SWfield} described below.
With the deterministic mollifier correction, smooth approximations
give the circle and semicircle measures
\cite[Theorems 1.2, 4.2 and proof of Theorem 4.3]{SWfield}.

For precision, the even extension used in the smooth boundary
approximation is recoverable from tests in the open half-disk.
On each ordinary flat patch the reflected free or mixed field is
locally in $H^{-s}$ for $0<s<1/2$, say $s=1/4$. Indeed the absolute
covariance on a smaller patch is bounded by a constant plus the
absolute logarithms of $|z-w|$ and $|z-\bar w|$. Integrating either
against the planar heat kernel at time $t$, with a compact cutoff,
costs at most $C(1+|\log t|)$ for $t\le1$, uniformly in the location
of the logarithmic pole. Split at distance $\sqrt t$ from the pole
and use the bound $C/t$ inside. The heat representation of
$(1+|\xi|^2)^{-s}$ thus bounds the expected squared localized norm by
$C_s\int_0^\infty t^{s-1}e^{-t}(1+|\log t|)\,dt<\infty$.
This computation can first be done with heat smoothing and then
by monotone convergence in Fourier space. Continuous additions
preserve the regularity, as do smooth local coordinate changes by
the fractional difference norm and duality.

Given a smooth compact test in the doubled patch, remove its part
in a strip of width $\epsilon$ about the diameter by a smooth cutoff.
The removed part has $L^2$ norm $O(\epsilon^{1/2})$ and $H^1$ norm
$O(\epsilon^{-1/2})$, hence $H^s$ norm $O(\epsilon^{1/2-s})$ by
interpolation. Pairings with the even extension are therefore limits
of interior pairings, after folding the truncated test. This also
gives uniqueness of that extension in this regularity class. We can
use dyadic approximations in these operations. Exhaust the ordinary
patches and give finite-length marked points zero mass. The measures are
retained as coordinates in taking weak limits. Agreement with
the Borel reconstruction is tested under the prescribed marginal
laws, without using continuity of chaos in the field topology.

For a chart selected using the field, covariance for each deterministic
map separately would be insufficient. On the original boundary we
use simultaneous covariance on compact untouched subarcs, where
reflection gives analytic extensions with nonvanishing derivative.
Work in straight coordinates on the strip or half-plane, using fixed
charts for circles. Exhaust the ordinary parts by countably many
bounded half-disks with smaller concentric half-disks. By the
domain Markov decomposition, the field there is a mixed GFF
(free on the diameter) plus a function continuous on the smaller
patch, by reflection of the harmonic part. For a lateral strip field
subtract the continuous vertical mean of a free strip field, and
then add the continuous radial term. Continuous shifts act by
multiplication of the chaos, even when dependent. Thus the local
simultaneous assertion follows from \cite[Theorem 4.3]{SWfield},
by taking patches small enough that their inverse images are bounded
and the inverse map extends across the straight side. Orient straight
sides consistently. For area use the corresponding interior argument
\cite[Theorem 1.4]{SWfield}. Exhaust away from marked singularities
and use absence of atoms at finite-length marks. This argument does
not assign a length to the seam from the ambient boundary. There
we use the chordal welding and the convergence of the two side
measures recorded in the disk coordinates.

\subsection{Recovery of the beads from their two sides}\label{sec:beads}
Work in the bounded ambient chart $g(z)=(z-i)/(z+i)$, transporting
fields by \eqref{eqn:equiv trans rule}. Write $o=g(0)$. Orient both
the exterior free side and the seam from the terminal point $o$
towards the initial point. On the interior this means following the
seam first, leaving the short arc last. The two sides of an exterior
bead are traversed from the same end, hence in opposite directions
around its boundary.

\paragraph{The order for one chord.}
A simple chord, closed by its untouched short arc, encounters the
contacts on the other arc in their boundary order from terminal to
initial end when traversed backwards. Otherwise there would be two
disjoint compact subpaths joining alternating boundary points
(the terminal end to the later point in boundary order, the earlier
one to the initial end). This is impossible by crosscut separation.
One may first approximate each of the two paths in disjoint
neighborhoods by a polygonal path with its interior in the disk and
erase loops. Thus the two closed contact sets, on the free arc
and along the reversed chord, correspond by an order-preserving
homeomorphism. This follows also by restricting the two injective
compact parametrizations to their common image of contacts.

Each complementary free arc is consequently paired with a single
open crosscut. Together they bound a Jordan component on the free
side. No other part of the chord can enter it, by separation and
the order just proved. These components exhaust the exterior.
Indeed from any exterior point take a path to infinity outside
the closed filled Jordan curve. Its first exit from the ambient
disk gives an untouched open free arc with an inner collar in that
component. This last path argument applies to a limiting Jordan
loop as well.

\begin{Lemma}[Identification of a joint limit]\label{closed-cuts}
Consider chordal samples satisfying the length identifications of
Lemma~\ref{LCFTthree}, including the ordered endpoints on both
sides. Assume each trace is simple and avoids the open unforced arc.
Suppose their embedded and disk coordinates
converge as in Section~\ref{sec:matching}, with the following properties.
\begin{enumerate}
\item $r_n>0$ tends to zero, the trace tends uniformly up to time
change to a Jordan loop enclosing the origin of the disk chart, and
the limiting trace contains no interval of the ambient circle.
\item The free measures converge to a diffuse full-support measure
on that circle. The fields converge locally in $H^{-2}$.
\item The limiting disk record is valid, with diffuse full-support
side measures, finite positive total lengths $A,p$, and
$b_n\to0$. For each chord and in the limiting record the bead
lengths on each side sum to that side's total.
\end{enumerate}
Then the embedded cut has exactly the recorded components in the
recorded order, with interior $S_p U$ and exterior $D$. The seam
agrees pointwise in length coordinates. In the bounded chart
components with indices tending to infinity have vanishing diameter,
and the two normalized contact sets converge in Hausdorff distance.
\end{Lemma}
\begin{proof}
We first recover two paths parametrized by fractions of length.
Together these paths determine the entire boundary map of every
bead. Next we bound the diameters of the beads of large rank,
which rules out a missing component. Finally we recover the contact
pairing and pass to the fields on compact subsets.

\smallskip\noindent\emph{Two paths in the ambient disk.}
Parametrize the exterior free arc by fractions of its length and
write $X_n:[0,1]\to\partial\mathbb D$ for the resulting path. Then
$X_n\to X$ uniformly, with $X$ traversing the whole circle once from
$o$. Indeed, cut the circle at $o$ in the chosen direction and stretch
the free angular interval linearly to the full interval. Its angular
length tends to $2\pi$, and the limiting measure has no atom at $o$.
The resulting distribution functions converge uniformly, by
subdivision at finitely many continuity points. Their inverses
converge uniformly by strict increase and continuity of the limit.
Throughout, quantiles at zero and one mean the endpoints.

Close the chord by its short unforced boundary arc. These are Jordan
curves, since the trace avoids the open unforced side. Parametrize
the closing arc in a final time interval tending to zero. The
parametrizations converge uniformly to a Jordan parametrization
of the limiting loop. The Riemann maps from the disk to these interiors,
normalized at zero with positive derivative, converge locally uniformly
by kernel convergence (see \cite{PommerenkeBoundary}). We spell out
the boundary step since the limiting curve touches the ambient boundary.

The Jordan parametrizations and their injective limit imply that for
any two sufficiently close boundary points at least one joining subarc
has uniformly small diameter. Otherwise a subsequence would give two
different parameters with the same limiting image on the parameter
circle. For a boundary point $\zeta$ of the source disk, let $L_n(t)$
be the image length of the circular crosscut of radius $t$ about
$\zeta$. Cauchy--Schwarz and the area bound give
\[
 \int_s^{\sqrt{s}} L_n(t)^2\,\frac{dt}{t}
 \le 2\pi\int_{\mathbb D}|G_n'(z)|^2\,d^2z\le 2\pi^2 ,
\]
where for now $G_n$ denotes the positively normalized map. Choose a
crosscut with length tending to zero uniformly as $s\downarrow0$.
Its image together with the small boundary subarc encloses a set of
small diameter. This set cannot contain zero, which stays a fixed
distance from the boundaries by kernel convergence. It is therefore
the image of the cap, by the Jordan boundary correspondence.
This proves equicontinuity at the circle and hence uniform convergence
on the closed disk. The preimage of $o$ converges by
injectivity of the limiting boundary map. After a rotation we thus
have uniform convergence $G_n\to G$ for the maps fixing the bulk
point and taking the retained mark $1$ to $o$.

Let $Q_n$ traverse the unit circle by fractions of the recorded
interior perimeter starting at $1$ in the seam direction. Weak
convergence of these measures implies $Q_n\to Q$ uniformly by the
same quantile argument. For the seam parametrized by fractions of
$p_n$ we therefore have
\[
 S_n(t)=G_n\!\left(Q_n\!\left(\frac{p_n}{p_n+b_n}t\right)\right)
       \longrightarrow S(t)=G(Q(t))
 \qquad\text{uniformly on }[0,1].
\]
Both $X$ and $S$ are injective except for the common identification
of their two ends.

\emph{A whole boundary for each bead.}
Fix a present limiting bead $j$. It is eventually present. In its
fixed compactified strip chart let $u_{nj}$ on the closed free side
be the preceding free length plus the length in this bead up to
the argument, all divided by $A_n$. Define $v_{nj}$ on the closed
seam side using $p_n$. Denote the closed ranges by
$I_{nj},J_{nj}\subset[0,1]$, and their limits by $I_j,J_j$. By convergence of the cumulative coordinates
and weak convergence to diffuse measures, $u_{nj}\to u_j$ and
$v_{nj}\to v_j$ uniformly, including at the ends. Both limiting
functions are strictly increasing in their respective traversals.

The map $F_{nj}$ from the bead disk to the embedded component is
conformal with a continuous extension to its boundary. For a chordal
sample each component has a Jordan boundary made of its free arc and
the trace between its endpoints. On the entire boundary we know
\begin{equation}\label{both-sides}
 F_{nj}(\zeta)=
 \begin{cases}
 X_n(u_{nj}(\zeta)), &\zeta\text{ on the free side},\\
 S_n(v_{nj}(\zeta)), &\zeta\text{ on the seam side}.
 \end{cases}
\end{equation}
The first equality uses ambient free length, the second the chordal
welding. In particular, if $I_{nj}=[a,a']$ and $J_{nj}=[d,d']$,
the two endpoints satisfy
\[
 X_n(a)=S_n(d),\qquad X_n(a')=S_n(d').
\]
As Figure~\ref{fig:bead-intervals} shows, the equalities concern
the same bead in both orderings. Matching only the two total
lengths would give neither equality.

\begin{figure}[htbp]
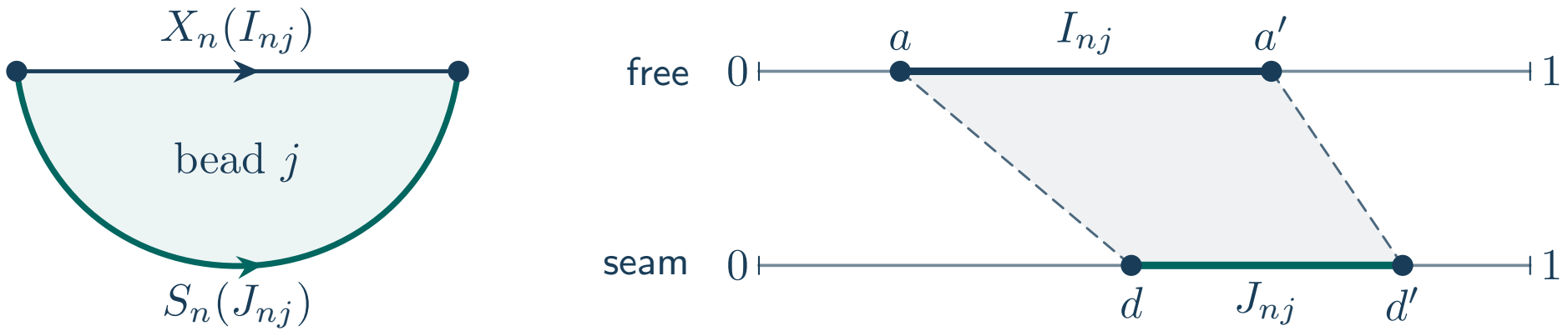

\centering\beadfigure
\caption[One bead in two length coordinates]{Both sides of bead
$j$ are read from the same end. On the right, the free and seam
coordinates are normalized separately by $A_n$ and $p_n$.
The dashed lines pair the endpoints in \eqref{both-sides}.
The two intervals need not have the same length or position.}
\label{fig:bead-intervals}
\end{figure}

Uniform convergence on both closed sides makes the boundary
values uniformly Cauchy. The maximum principle applied to
$F_{nj}-F_{mj}$ gives uniform convergence on the \emph{closed}
bead disk to $F_j$ with the limiting values in \eqref{both-sides}.

\emph{Control of components with varying index.}
Let $a_{nj}=|I_{nj}|$, $d_{nj}=|J_{nj}|$ and similarly $a_j,d_j$
in the limit, setting absent masses equal to zero. Each of the
four sequences sums to one. Thus
\begin{equation}\label{bead-tails}
 \sum_j\big(|a_{nj}-a_j|+|d_{nj}-d_j|\big)\longrightarrow0 .
\end{equation}
For example $\sum_j\min(a_{nj},a_j)\to1$ by domination by $a_j$.
This uses the limiting side sums, which follow from the disk marginal,
independently of the embedded cut. In particular the two tails
beyond a fixed rank $m$ become uniformly small as $m$ increases.

Let $\omega_f(\delta)$ denote the modulus of continuity of a path
on $[0,1]$. Both sides of the bead start at the same point. By
\eqref{both-sides} and the maximum principle applied after subtracting
that point,
\[
 \operatorname{diam} F_{nj}(\overline{\mathbb D})
 \le 2\max\{\omega_{X_n}(a_{nj}),\omega_{S_n}(d_{nj})\}.
\]
The convergent path families are equicontinuous. By
\eqref{bead-tails} the limsup in $n$ of the supremum of these
diameters over $j>m$ tends to zero as $m\to\infty$, taking an
empty supremum to be zero. This estimate treats both sides at
once even though the enumeration sorts by the free side alone.

\emph{No splitting or merging.}
The free interval has positive length, so $F_j$ is nonconstant.
Hurwitz's theorem gives univalence on the open disk. Its open image
avoids the limiting trace. Indeed, for any point $w$ of that trace,
choose $w_n$ on the approximating traces tending to $w$ and apply
Hurwitz to $F_{nj}-w_n$. Nor can $F_j(z)$ for $z\in\mathbb D$ lie in the
loop interior. A closed ball around such a point in the interior
would eventually lie inside the closed chords by winding number,
although it would contain the exterior point $F_{nj}(z)$.
The boundary of the image is contained in the ambient circle
and the trace by \eqref{both-sides} and compactness. Hence the image
is open and relatively closed in the exterior and is a full
component. Different beads have disjoint images by applying Hurwitz
to $F_{nj}-F_{nk}(z)$ for fixed $z\in\mathbb D$ and $k\ne j$.

For surjectivity fix any point $x$ in the limiting open exterior.
It has positive distance from the trace and the ambient circle.
By winding number it lies in an exterior chordal component for
all large $n$. The diameter of that component is at least the
distance from $x$ to the ambient circle. Thus its index stays
bounded by the tail estimate. Along a subsequence it is one
fixed $j$, present also in the limit by the presence coordinates.
Take a convergent subsequence of the preimages in the closed bead
disk. Its limit maps to $x$ by uniform convergence, so lies in the
open disk by \eqref{both-sides}. This proves surjectivity.

Every point of $X(\operatorname{int} I_j)$ has an inner collar in
this component. Indeed $F_j$ maps the open free side homeomorphically
onto this arc and extends across it by Schwarz reflection.
Its derivative there cannot vanish. In straight boundary coordinates
a first nonconstant term of order at least two would send points
of an inner half-disk to both sides of the target line. The local
inverse thus covers a one-sided neighborhood. A trace contact on
this open arc is impossible, since interior trace points would then
approach that contact by the no-interval hypothesis. The endpoints
are contacts by \eqref{both-sides}.

\emph{Accumulating contacts and their order.}
Write $C_n$ for $[0,1]$ minus the union of the open free intervals
and $C$ for the corresponding limit construction with the $I_j$.
Write $C_n',C'$ for the corresponding seam sets. Fix a rank $m$.
For large $n$ the presence indicators agree through rank $m$.
Let $e_{n,m}$ be the largest displacement of an endpoint of a
present interval through this rank on either side, or zero if
there are none. Then
\[
 \max\{d_{\rm H}(C_n,C),d_{\rm H}(C_n',C')\}
 \le e_{n,m}+\sum_{j>m}(a_{nj}+a_j+d_{nj}+d_j).
\]
Indeed a point of $C_n$ in the interior of $I_j$ with $j\le m$
must be within $e_{n,m}$ of an endpoint, since it avoids the
interior of $I_{nj}$. For $j>m$ use the whole interval length.
Exchange the two records and repeat on the seam side. First let
$n$ and then $m$ tend to infinity, using \eqref{bead-tails}.

There is also convergence of the \emph{pairing} on these sets.
Interpolate linearly across each gap by setting
\[
 h_n(t)=\int_0^t\sum_{j:\,a_{nj}>0}
           \frac{d_{nj}}{a_{nj}}\mathbf1_{\operatorname{int} I_{nj}}(s)\,ds
\]
and define $h$ by the limiting intervals. These are increasing
homeomorphisms because each integrand is positive almost everywhere
and integrates to one. The shared order and the cumulative sums
on both sides imply that $h_n$ maps the endpoints of each $I_{nj}$
to those of $J_{nj}$, and likewise for $h$. For each fixed present
$j$ the corresponding summands converge in $L^1$ by endpoint
convergence and $a_j>0$. The $L^1$ norms in the tail are precisely
the sums of the $d_{nj}$, controlled by \eqref{bead-tails}.
Consequently $h_n\to h$ uniformly, as do their inverses by
continuity of $h^{-1}$.

On $C_n$ we have $X_n=S_n\circ h_n$ by endpoint agreement and
continuity. Indeed every neighborhood of a residual point meets
a complementary interval, since the intervals have total length
one. An endpoint of such an interval can be chosen in the same
neighborhood. Passing to the limit along $t_n\in C_n$ approaching
any $t\in C$ gives $X(t)=S(h(t))$. Conversely if $S(s)=X(t)$
the collar argument gives $t\in C$, hence $s=h(t)$ up to the
common endpoint identification. Thus the interiors of $I_j$ and $J_j$ are exactly the parameter
intervals of the untouched free arcs and the components of
$S^{-1}(\mathbb D)$ in their respective parameters. This covers
also the one-bead case with two ends over $o$. Inside an interval
the welding is given by $F_j=S\circ v_j$ on the seam side.
The linear interpolation serves only to extend the contact pairing.

\emph{Fields and marks.}
The two ends and the median on the free side of $F_j$ have the
required locations by \eqref{both-sides}. The median is the ambient
length median of that arc. In the single-contact case the two
approaches along the arc specify distinct prime ends. Thus the maps
are exactly the normalized cut charts. On compact subsets the maps
and inverses converge with all derivatives. Indeed small circles in
the bead disk around preimages give a common inverse neighborhood
by Rouch\'e's theorem. A finite cover and Cauchy's formula give
the assertion on each compact set. In particular for a
smooth compactly supported test, its transport with the inverse
Jacobian converges in the smooth test topology on a common compact
set. Pairing against the converging ambient fields and adding the
logarithmic coordinate corrections identifies each recorded field
with the cut field. The same argument applies to $G_n$, where the
interior additive constant tends to $(2/\gamma)\log p$. All
identifications hold for every bead in the countable record. We
used validity of the limiting disk record for its side measures,
without assuming that chaos depends continuously on the field.
\end{proof}

\subsection{Preventing loss in the boundary restriction}\label{sec:energy}
In this subsection $W\ge\kappa$, so the exterior is a single thick
disk. Although $H_n\uparrow1$ pointwise, this alone does not justify
interchanging the cutoff and the welding limit. We prove a bound for
each fixed pair of input shapes, uniform over the chordal weldings.
The idea is to test concentration on a small boundary arc by a
function of small Dirichlet energy. Its average on the middle
third of the seam can be computed on either disk. The marked
interior gives an upper bound for that average. The exterior
then transfers the bound to its free side.

For a circle probability $\sigma$ put
\[
 I(\sigma)=\iint\log\frac{2}{|z-w|}\,\sigma(dz)\sigma(dw),\qquad
 E(f)=\int_{\mathbb D}|\nabla f|^2\,d^2z .
\]
If $f$ is continuous on the closed disk and has finite Dirichlet
energy, and $\bar f$ is its normalized uniform boundary average, then
\begin{equation}\label{energy-bound}
 \left|\int f\,d\sigma-\bar f\right|
 \le C\sqrt{1+I(\sigma)}\sqrt{E(f)}.
\end{equation}
Indeed the harmonic extension of the boundary values minimizes energy,
so
\[
 2\pi\sum_{m\ne0}|m||\widehat f(m)|^2\le E(f).
\]
For finite energy the logarithmic series gives
$\sum_{m\ge1}|\widehat\sigma(m)|^2/m=I(\sigma)-\log 2$.
First insert a factor $r^m$ and use
$|1-re^{it}|^2=(1-r)^2+r|1-e^{it}|^2$ for domination as $r\uparrow1$.
Cauchy--Schwarz on the Fourier sums proves \eqref{energy-bound}, using
Poisson smoothing of the continuous boundary function. If $f=0$ on
$|z|\le1/2$, integration on the radii and Cauchy--Schwarz with weight
$r\,dr$ also give $|\bar f|\le C\sqrt{E(f)}$.

The normalized restriction of a disk side measure to any nontrivial
compact subarc away from its marked ends has finite logarithmic energy
almost surely. Here and below use a fixed disk chart for each strip.
For clarity, on compact ordinary intervals a boundary chaos increment
on an interval of size $h$ has $q$th moment at most
$C h^{q(1+\kappa/4)-\kappa q^2/4}$ for $1<q<4/\kappa$, by circle
average scaling and bounded covariance comparison. The exponent is
strictly larger than one. A union bound on dyadic intervals and
Borel--Cantelli give a random bound $C' h^\epsilon$ for the mass of
all small intervals, for some $\epsilon>0$. Integration over scales
gives finite logarithmic energy. This argument applies to the lateral
strip field, whose covariance on a compact side interval is
$-2\log|x-y|+O(1)$, followed by multiplication by a locally bounded
radial factor. On the interior side use the pinned field of
Lemma~\ref{quantum length converges} and absolute continuity of the
shape law after zero-mode substitution. A countable compact exhaustion
allows random subarcs. Only local finiteness of energy is required.

\begin{Lemma}[Uniform control of boundary concentration]\label{no-concentration}
Fix an exterior disk $D$ with seam length $p$ and an interior shape $U$
of perimeter one, outside a null set for
$\mathcal M^{\disk}_{0,2}(W)\times\Pi$. Give $U$ perimeter $p+b$
and weld a seam of length $p$ from the root, as in
Lemma~\ref{LCFTthree}. There exist measurable functions
$0\le h_n(D,U)\le1$ increasing to one such that
$H_n(\xi)\ge h_n(D,U)$ in every such chordal welding with
Jordan sides for $0<b\le1$. The ambient disk chart sends the bulk point to zero.
\end{Lemma}
\begin{proof}
Write $F_{\rm in},F_{\rm out}$ for the two conformal maps from the
input disks to the welded disk, with $F_{\rm in}(0)=0$.
Use the probability given by length on the middle third of the seam,
viewed in each input chart. The exterior probability is fixed. On the
interior the corresponding interval of the unit perimeter has endpoints
$p/(3(p+b))$ and $2p/(3(p+b))$, measuring from the root along the seam.
Put $\ell_*=p/(3(p+1))>0$. For every $0<b\le1$ this interval lies
in $[\ell_*,2/3]$ and has mass at least $\ell_*$ under
the boundary measure of the unit-perimeter shape. Its normalized
energy is bounded by $\ell_*^{-2}$ times the nonnegative energy
integral of the unnormalized restriction to this fixed compact subarc.
The bound may grow as $p\downarrow0$. We will only integrate the
resulting error truncated at one. The two probabilities have the same image
in the welded chart, by the chordal length matching.

Let $x$ be any point of the ambient circle and $0<r<1/4$. Take $f$ equal
to one on $B(x,r)$ and zero outside $B(x,1/2)$, interpolating linearly
in $\log|z-x|$ on the intervening annulus. Then
$E(f)\le2\pi/\log(1/(2r))$. Both pullbacks have energy at most $E(f)$
by conformal invariance. By Schwarz's lemma $f\circ F_{\rm in}$ vanishes
on the central half disk. The bound \eqref{energy-bound} therefore
controls its seam average by a constant depending only on $D,U$ times $\sqrt{E(f)}$.
That average equals the exterior seam average. Apply
\eqref{energy-bound} in the exterior chart twice, first to the seam
and then to the normalized middle $[1/j,1-1/j]$ of its free side in
length fractions, for $j\ge3$. Including the omitted mass gives
\[
 \sup_{x\in\partial\mathbb D}\xi(B(x,r))
 \le 2/j+C_j(D,U)/\sqrt{\log(1/(2r))}.
\]
The constants can be taken to be a universal constant times one plus
the sum of the square roots of the three energy bounds above.
The exterior chart here uses the actual free-side measure of
$D$ carried to the ambient circle and divided by $A$. In particular
it is the $\xi$ of \eqref{spread-cutoff} also when the short
quantum arc passes through infinity in the original chart.
The needed finite energies hold on a single countable exhaustion
of the two sides by compact subarcs. The bound on $[\ell_*,2/3]$
then works for every $b$ on that same event. No uniform estimate
over the input shapes is asserted.
For $n>8$ take $h_n$ to be the positive part of one minus
$\binom{k}{2}$ times the infimum of this bound over integers $j\ge3$
at $r=2/n$ and set $h_n=0$ for smaller $n$. This is a lower bound by
the union bound on pairs at distance strictly less than $2/n$ in
\eqref{spread-cutoff}. These functions are measurable since quantiles
and the integrals of the truncated energy kernels are measurable,
and the infimum runs over a countable set. Let $n$ tend
to infinity first for fixed $j$, then let $j$ grow. This proves the
claimed uniform exhaustion.
\end{proof}

\subsection{Finite restrictions in the exterior strip}\label{sec:strip-control}
We record two estimates used to localize a thick disk of weight
$w>\kappa/2$. In its defining strip embedding put $m=Q-\beta_w>0$.
Write $\phi_0=h^1+h^2$ for the field before adding its zero mode,
$X_t=-h^1(t)$ for $t\ge0$, and $p_0$ for either side length of $\phi_0$.
Use an independent copy of $X$ on the other half of the strip.

\begin{Lemma}[Control of strip lengths and averages]\label{strip-tails}
The variable $p_0$ has all negative moments and positive moments of
orders less than $4/\kappa$. For a smooth nonnegative probability
density $f$ compactly supported inside the strip, put
$f_x(z)=f(z-x)$. Then
$S=\sup_{x\in\mathbb R}(\phi_0,f_x)$ has finite positive exponential
moments of every order.
\end{Lemma}
\begin{proof}
On paths up to time $t$, the law of $X$ relative to a variance-two
three-dimensional Bessel process started from zero has density
\[
 e^{-m^2t/4}\frac{\sinh(mX_t/2)}{mX_t/2}.
\]
Indeed start at $a>0$, change the drift of the killed Brownian motion
by $m$ and take the ratio of the Doob factors. With
$h_m(x)=1-e^{-mx}$ this ratio is
$[h_m(X_t)/X_t]/[h_m(a)/a]$. The resulting density is the
displayed expression divided by $\sinh(ma/2)/(ma/2)$, so one can pass
to the entrance law using the Gaussian tail of the Bessel maximum on
compact time intervals, uniform for $0<a\le1$ by the representation
as the norm of a three-dimensional Brownian motion with initial
distance $a$ and variance parameter two. This proves all exponential moment bounds for
the maximum on a fixed compact interval. On a unit interval the lateral
boundary length has all inverse moments by bounded covariance comparison.
Restricting $p_0$ to that interval and bounding its radial factor from
below proves the negative moments.

For any fixed $B>0$ and $a>0$ we have, for integers $j>B+1$,
\[
 \mathbb E\exp\{-a\inf_{[j-B,j+B]} X\}\le C_a e^{-c_a j}.
\]
In fact the density at time $t=j-B$ is bounded by a constant times
$x^2t^{-3/2}\exp(-(x-mt)^2/(4t))$ for $x>0$. Thus the probability of
$X_t<mt/2$ is exponentially small in $t$. Above this level the drift
$m\coth(mX/2)$ is positive, so falling below $mt/4$ within $2B$ has a
Brownian maximum bound. On the remaining event use $X\ge mt/4$.
Independence of the radial and stationary lateral fields, and the
ordinary chaos moment bound on a unit interval, now give exponential
decay of the $L^q$ norms of unit-interval lengths for $1<q<4/\kappa$.
Indeed the $q$th moment of each length is bounded by the fixed
lateral moment times the infimum estimate with $a=q\gamma/2$.
Sum by Minkowski, using both ends of the strip. Smaller positive
orders follow by Jensen.

For the smooth averages, on $[j,j+1]$ the supremum of
$|(h^2,f_x)|$ is bounded by its value in absolute value at $j$ plus
$\int_j^{j+1}|(h^2,\partial_x f_x)|\,dx$. Stationarity, Gaussian
exponential moments and Jensen give uniform exponential moments of
this bound. Use independence and the preceding infimum estimate with
$B$ large enough to cover the support of all translates in this block.
For $a>0$ this gives a bound $C_a e^{-c_a|j|}$ on
$\mathbb E[\exp(a\sup_{x\in[j,j+1]}(\phi_0,f_x))]$ for large
$|j|$, since $f_x$ has integral one and the radial part is
nonpositive. The finitely many central blocks have finite bounds
as well. The supremum of the exponentials is bounded by their sum,
which proves the claim.
\end{proof}

\begin{Cor}[Total lengths and bead order]\label{side-sums}
For every $W>0$ both exterior sides have finite strictly positive
length almost everywhere under $M_W$. For $W<\kappa/2$ the intervals
of the beads exhaust both length coordinates in the same order.
\end{Cor}
\begin{proof}
For $W>\kappa/2$ use Lemma~\ref{strip-tails}. At $W=\kappa/2$
the negative radial process on each half is a variance-two
three-dimensional Bessel process. For $t\ge1$ its density is at
most $C x^2 t^{-3/2}$ on $x>0$, giving
$\mathbb E[e^{-\gamma X_t/2}]\le C_\gamma t^{-3/2}$.
The independent lateral chaos has a finite translation-invariant
first moment per unit length. Integration gives finiteness before
adding the zero mode. On every compact ordinary interval the chaos
is diffuse and charges every open subinterval by the local moment
bounds, including negative moments, used in
Section~\ref{sec: curve law}. This also gives strict positivity.

For $W<\kappa/2$ put $\delta=1-2W/\kappa\in(0,1)$. Each bead has
weight $\kappa-W>\kappa/2$. Its one-side intensity, by changing $c$
to $x=e^{\gamma c/2}p_0$, is
$\mathbb E[p_0^\delta]x^{-1-\delta}\,dx$ with a finite nonzero
coefficient by Lemma~\ref{strip-tails}. There are infinitely many
positive jumps on every positive time interval. The integral of
$1\wedge x$ against this intensity is finite, so the sum over a
finite time interval is finite almost surely. Apply this on both
sides of the same Poisson process. The construction adds no continuous
length between jumps, and the order on both sides is the time order.
Thus the partial sums used as endpoints in Lemma~\ref{closed-cuts}
have the asserted properties. In addition, for the free length $A$
at Poisson time $T$ the Laplace functional gives
\[
 \mathbb E[e^{-A}\mid T]=e^{-cT},\qquad
 c=\mathbb E[p_0^\delta]\int_0^\infty (1-e^{-x})x^{-1-\delta}\,dx
   \in(0,\infty).
\]
Its integral against $\delta^{-2}\,dT$ is finite. This strictly
positive weight proves $\sigma$-finiteness on the surface records
without recovering the time parameter.
\end{proof}

For $W\ge\kappa$ let $Y(D)$ be the average against the fixed test
$f$ of Lemma~\ref{strip-tails} in the strip translated to place the
free-side median at horizontal coordinate zero. Define
\begin{equation}\label{positive-weight}
 d_0=(W+2-\kappa)/\gamma>0,\quad
 w(y)=\exp\{2d_0\min(y,0)\},\quad \omega_D=w(Y(D)).
\end{equation}
\begin{Cor}[An integrable restriction]
We\label{strip-finite} have $0<\omega_D\le1$ and
$\int\omega_D p^\tau\,M_W(dD)<\infty$.
In particular the sets $Y(D)>-J$ have finite $p^\tau M_W$ mass.
\end{Cor}
\begin{proof}
With zero mode $c$ we have $p=e^{\gamma c/2}p_0$ and
$Y(D)\le c+S$ regardless of the median translation.
The exponent on $c$ after weighting by $p^\tau$ is
$\beta_W-Q+\gamma\tau/2=-d_0$. As $w$ is increasing,
\[
 \int_{\mathbb R} e^{-d_0c} w(c+S)\,dc
 =e^{d_0 S}\left(\int_{-\infty}^0 e^{d_0y}\,dy
           +\int_0^\infty e^{-d_0y}\,dy\right)
 =\frac{2}{d_0}e^{d_0 S}.
\]
Lemma~\ref{strip-tails} and Cauchy--Schwarz give
$\mathbb E[p_0^\tau e^{d_0S}]<\infty$. The last assertion follows
from $w(y)\ge e^{-2d_0J}$ for $y>-J$ and $J>0$.
\end{proof}

\subsection{A finite comparison for all large weights}\label{sec:large-cut}
Suppose $W\ge\kappa$. We use two weights for different purposes.
The cutoff $H_n$ makes the field limit accessible at fixed $n$,
but can vanish. The strip weight \eqref{positive-weight} makes
the disk measure finite and is strictly positive. We remove $H_n$
by a uniform error estimate and divide out the strip weight only
after identifying a joint limit.

To implement the second weight on embedded samples, we need a
function of the ambient data alone. The exterior is a single
component. Define $\widehat Y$ by mapping its two ends and the
\emph{ambient} free-length median to the prescribed strip positions
and testing the transported field against $f$. For the limit use
the two approaches to the root along the ambient boundary. Put
$\omega_E=w(\widehat Y)$. In the chordal law $\omega_E=\omega_D$
by Lemma~\ref{LCFTthree}. The definition of $\omega_E$ requires
no prior identification of the limiting cut.

\begin{Lemma}[Continuity of the exterior test]\label{exterior-test}
Along converging embedded samples as in the first two conditions of
Lemma~\ref{closed-cuts}, with no additional boundary contacts in the
chords or the limiting loop, $\widehat Y_n\to\widehat Y$.
\end{Lemma}
\begin{proof}
Use the ambient unit disk. Normalize maps from the exterior components
$\Omega_n$ onto the disk at a fixed point $a$ of the limiting exterior
$\Omega$, with positive derivative there. Here $\Omega$ is the region
between the circle and the Jordan loop meeting it at the single
contact $o$. It is simply connected, since it is connected and its
complement in the sphere is connected. For connectedness, every
exterior point can be joined to an untouched boundary collar as in
Lemma~\ref{closed-cuts}, and all such collars communicate along the
circle minus $o$. Here and below ignore
finitely many indices until $a\in\Omega_n$, which follows from
winding number for the closed chords. The domains converge in
kernel sense from $a$.
Compact paths in $\Omega$ eventually avoid the chords, and no
neighborhood of an interior frontier point can belong to the kernel
since the chords approach that point. Thus the normalized maps $P_n$
and their inverses converge locally uniformly to $P$ and its inverse
by the kernel theorem \cite{PommerenkeBoundary}.

On compact subarcs of the circle off $o$, convergence extends across
the boundary by reflection. Indeed there is a common collar free
of the traces. In a smaller collar $|P_n|$ is bounded below uniformly,
since the inverses send a sufficiently small closed disk about zero
into a neighborhood of $a$ away from the collar. Reflection gives a
locally bounded family across the subarc, so convergence follows by
normal families. The boundary values used here exist on the open
analytic arcs by local reflection, or by the prime end correspondence.

There cannot be a residual angular interval at either end. For any
subarc $L$ of the ambient free side,
\[
 \frac{|P_n(L)|_{\rm ang}}{2\pi}
 =\operatorname{hm}_{\Omega_n}(a,L)
 \le\operatorname{hm}_{\mathbb D}(a,L)
 \le\frac{1+|a|}{1-|a|}\frac{|L|_{\rm ang}}{2\pi}.
\]
Here $|\cdot|_{\rm ang}$ is angular length. A Brownian exit through
$L$ is also the first exit from the ambient disk. The last inequality
is the Poisson kernel bound. The same comparison holds in $\Omega$.
Omitting arcs of angular size $\epsilon$ at the root therefore
changes the angular positions of the two ends by at most
$O_a(\epsilon)$, uniformly for all large $n$. First take $n\to\infty$
on the retained compact arc, then $\epsilon\to0$. The two limiting
positions are distinct. In fact $P$ sends the whole open free
arc to one injectively parametrized circular arc by reflection
and the prime end correspondence. Its angular length is positive.
It is strictly less than $2\pi$, since Brownian motion from $a$
has positive probability to reach a ball inside the loop before
leaving the ambient disk and must first cross the loop. The single
point $o$ has zero hitting probability. Thus the one-sided limits
are distinct even though both ends land at $o$.

The free-side median converges to an interior point of that arc by
the quantile argument of Lemma~\ref{closed-cuts}. Its image lies
strictly between the two ends. The three-point normalizing
automorphisms consequently converge. Smooth compact tests in the
strip now converge by transport on compact subsets, as at the end of
Lemma~\ref{closed-cuts}.
\end{proof}

\begin{Prop}[Removal of the separation condition]\label{finite-large}
For $W\ge\kappa$ the embedded images of $\omega_E N_T$ converge
weakly as finite measures to $\omega_E\mathcal L_I$. Their disk
marginals are $\omega_D\mathcal B_T$ and converge in total variation
to $\omega_D\mathcal B$.
\end{Prop}
\begin{proof}
\emph{A common finite measure before taking limits.}
Let $\mathcal J_T$ be the image of $N_T$ under the joint recording
of the embedded sample $E$ and the disk variables $(D,U,z)$.
Use $\operatorname{pr}_E$ and $\operatorname{pr}_D$ for the two
projections, the latter retaining $U,z$ as well.
By the chordal identity the two weighted joint measures
$\omega_E\mathcal J_T$ and $\omega_D\mathcal J_T$ coincide.
Call them $\widehat{\mathcal J}_T$, write $\mu_T$ for the first
marginal, and set $\mu=\omega_E\mathcal L_I$ on embedded data.
At this stage we do not know the cut law of $\mu$ or its mass.
On the disk side put $\nu=\omega_D\mathcal B$. This is a finite
measure by Corollary~\ref{strip-finite}. By \eqref{disk-density},
\begin{equation}\label{tilted-masses}
 (\operatorname{pr}_D)_*\widehat{\mathcal J}_T=f_T\nu,\quad
 f_T=(1+e^{-Tz}/p)^\tau\uparrow1,\quad
 M_T:=\mu_T(1)=\int f_T\,d\nu\uparrow \nu(1)=:M .
\end{equation}
In particular the total variation norm of the disk error is
$M-M_T$, without any normalization at exact lengths.

\emph{What the field limit determines.}
For each fixed $n$, Proposition~\ref{large-field} gives convergence
of finite measures with weight $H_n$ alone. The mass on $r<0$
tends to zero by the opposite-orientation estimate, so deleting
that part does not change the weak limit. When the limiting mass
is positive, normalize these restricted measures and use a
Skorokhod representation on embedded coordinates. The limiting
trace and each approximating chord have no extra contacts almost
surely, since $W\ge\kappa$. Lemma~\ref{exterior-test} applies
pathwise to these samples, using only the ambient length median.
Bounded convergence with $0<\omega_E\le1$, followed by restoring
the masses, gives
\begin{equation}\label{fixed-separation}
 H_n\mu_T\ \Longrightarrow\ H_n\mu .
\end{equation}
For zero limiting mass this follows by domination alone. The
deleted term is still negligible after the extra weight.

\emph{A bound before and after the limit.}
For every $T>0$, Lemma~\ref{no-concentration} and \eqref{tilted-masses}
give the following estimate on the original joint law.
\begin{align}
 0\le M_T-\mu_T(H_n)
 &=\int(1-H_n(\xi))\,d\widehat{\mathcal J}_T \notag\\
 &\le \int (1-h_n(D,U))f_T\,d\nu \notag\\
 &\le \int (1-h_n(D,U))\,d\nu=:\epsilon_n\downarrow0 .
 \label{uniform-cut-error}
\end{align}
Indeed \eqref{disk-base} gives
$\nu\ll M_W\otimes\Pi\otimes dz$. Outside a single exceptional
set of shapes the lower bound holds for \emph{all}
$0<b=e^{-Tz}<1$ and either endpoint orientation. Thus
$\epsilon_n\to0$ by dominated convergence on the fixed finite
measure $\nu$, even when $p$ is arbitrarily small. The bound is
uniform in $T$ because $f_T\le1$. It controls the discarded part
against every joint test of absolute value at most one, without
a formula for the disk law after imposing $H_n$.

Take $T\to\infty$ at fixed $n$, using the constant test in
\eqref{fixed-separation}. Then $0\le M-\mu(H_n)\le\epsilon_n$.
Since $H_n\uparrow1$ on diffuse measures, monotone convergence
now gives $\mu(1)=M$ and $\mu(1-H_n)\le\epsilon_n$. In particular
the full limiting field measure with the tilt is finite. For any
continuous $\Phi$ with $|\Phi|\le1$ we obtain
\begin{equation}\label{two-sided-error}
 |\mu_T(\Phi)-\mu(\Phi)|
 \le 2\epsilon_n+
     |\mu_T(H_n\Phi)-\mu(H_n\Phi)|.
\end{equation}
First let $T\to\infty$ at fixed $n$, then $n\to\infty$.
Likewise $\mu_T\{r<0\}\le\epsilon_n+
\int_{\{r<0\}}H_n\,dN_T$ tends to zero in the same order.
\end{proof}

\subsection{The cut law and matching along the seam}
\begin{proof}[Proof of Theorem~\ref{Conditional Welding}]
For $W<\kappa$ set $\omega_E=\omega_D=1$. For $W\ge\kappa$ use
\eqref{positive-weight} and its embedded version in
Section~\ref{sec:large-cut}. The two projections of the \emph{same}
weighted chordal measure now have finite limits
\[
 \omega_E\mathcal L_I\quad\hbox{and}\quad\omega_D\mathcal B .
\]
For smaller weights this is Proposition~\ref{Curve Law Prop} and
Lemma~\ref{quantum length converges}, and for larger weights,
including equality, it is Proposition~\ref{finite-large}.
Their masses agree and are positive since the embedded limit
has a strictly positive weight, the length interval has positive
width and $m_0(E(i))>0$.

\smallskip\noindent\emph{A common coupling.}
Take any sequence $T\to\infty$. On the joint law of the chordal
records use the common weight of \eqref{tilted-masses} for large
weights and weight one otherwise. Normalize each joint measure by
its own mass, which converges to the common positive limiting mass.
Tightness follows since
a product of compact sets capturing all but $\epsilon$ in each
marginal misses at most $2\epsilon$. Take a subsequential joint
limit in the ambient Polish spaces and a Skorokhod representation.
Both limiting marginals are prescribed. For each approximant the
chordal equalities hold simultaneously in this representation.
Indeed the normalized charts are measurable, and equality of the
two continuous boundary paths on each recorded side can be tested
on countable dense sets. Intersect the resulting probability-one
events over the sequence. The limiting disk record is valid by its
own marginal, with the side sums of Corollary~\ref{side-sums}
and the prescribed order, though the set of valid records need
not be closed.
The limiting $z$ lies in $(0,1)$, so $e^{-Tz_T}\to0$ almost surely
in the representation. Passing to a further subsequence with
summable probabilities of negative endpoints gives $r_T>0$
eventually. The embedded marginal has the Jordan and no-interval
properties by Lemma~\ref{root-geometry} and the boundary measure
is diffuse with full support. These are precisely the hypotheses
of Lemma~\ref{closed-cuts}.

\smallskip\noindent\emph{Removal of the common weight.}
Write $B(D,U,z)=(D,S_p U)$. Restoring the common mass gives a
coupling supported on $\operatorname{Cut}(E)=B(D,U,z)$, where $E$
denotes the embedded sample. Indeed the disk marginal is carried
by records with the prescribed boundary measures computed from
their fields. Once the charts and fields have been identified,
these same measures therefore belong to the cut, simultaneously
on the countably many sides. No continuity of the field-to-measure
map is required. In particular $\omega_E=\omega_D$ on this coupling. For the nonconstant weights this follows from
the identified exterior strip chart and field. Multiply the joint
measure, denoted by $\widehat{\mathcal J}$, by the reciprocal
of this common strictly positive weight. More explicitly for any
nonnegative measurable test $F$ on pairs,
\begin{align*}
 \int F(\operatorname{Cut}(E))\,d\mathcal L_I
 &=\int \frac{F(\operatorname{Cut}(E))}{\omega_E(E)}
                  \,d\widehat{\mathcal J}\\
 &=\int \frac{F(B(D,U,z))}{\omega_D(D)}\,d\widehat{\mathcal J}
 =\int F(B(D,U,z))\,d\mathcal B .
\end{align*}
These are identities of nonnegative integrals, valid by truncation
even for unbounded reciprocals. Thus the argument never takes a
weak limit against the reciprocal. Consequently
\[
 \operatorname{Cut}_*\mathcal L_I=B_*\mathcal B
 =c_{\rm ch}\mathbf1_{\{A\in I\}}M_W(dD)\,\qd_{1,1}(p)(dV),
\]
where $V$ denotes the interior after restoring its perimeter.
The identity follows from \eqref{disk-base} and integration over
$0<z<1$. In both projections $A$ is the same free length.
Sum over dyadic intervals with disjoint interiors. Their endpoints
are null by the continuous zero-mode substitution on the field
side, hence also on the identified pair side. The asserted
constant is $K_W=C\,m_0(E(i))/c_{\rm ch}$, independent of $I$.
\end{proof}

\begin{Prop}[Length matching on the limiting seam]\label{seam-match}
In the joint law of Theorem~\ref{Conditional Welding} the seam
identifies equal lengths in opposite boundary orientations, including
the contacts at accumulation points of beads.
\end{Prop}
\begin{proof}
In each finite coupling this is \eqref{both-sides} in the limit,
with the endpoint extension in Lemma~\ref{closed-cuts}. The relation
is measurable by testing the continuous boundary paths on countably
many dense points in each recorded side. Removing a strictly positive
weight preserves it. The pair and seam parametrizations are determined
by the embedded sample, so the assertion holds for the cut coupling
itself, independently of the subsequence. Countable exhaustion in
$A$ proves the result.
\end{proof}

\begin{Rem}
This identifies a particular coupling. It does not assert that all
conformal solutions for the same input pair are equivalent.
\end{Rem}

\section{Forgetting the bulk mark}\label{sec:proof of main based on conditional welding}
Two area factors appear when we remove the bulk point. The
Euclidean area $|D_\eta(p)|$ arises when integrating the event
that the loop encloses a point. The quantum area
$A_{\rm in}=\mu_\phi(D_\eta(p))$ arises when marking the interior
disk. We keep both factors explicit, first on loop space and then
on decorated quantum surfaces.

\subsection{A decomposition of the loop measure}
Let $m_p$ be as in Corollary~\ref{conditional convergence lemma}. For
$q=x+iy$ write $k_p(q)=y/|q-p|^2$ and $c_*=m_0(E(i))$.
\begin{Lemma}[Enclosure and disintegration]\label{rela bet SLE and SLE tilt}
For every $p\in\mathbb R$ and $q\in\mathbb H$,
$m_p(E(q))=c_*k_p(q)^\lambda$. Moreover
\begin{equation}\label{eqn:decomp of bubble in the main}
 m_p(d\eta)=\frac{c_*}{|D_\eta(p)|}\int_{\mathbb H}
 k_p(q)^\lambda\,m_p(d\eta\mid E(q))\,d^2q .
\end{equation}
\end{Lemma}
\begin{proof}
There is a unique $g\in\conf(\mathbb H)$ taking $(0,i)$ to $(p,q)$.
Writing $g(w)=p+aw/(1+bw)$ gives $b=(x-p)/y$, $a=1/k_p(q)$
and $|g'(i)|=y$. Zhan's covariance \cite[Theorem 3.7]{SLEbubble}
gives $g_*m_0=a^\lambda m_p$. Applying it to enclosure gives the
mass formula. Substitute the restriction divided by this mass into
\eqref{eqn:decomp of bubble in the main} and use Tonelli on nonnegative
tests. For each loop the integral of the indicator is its Euclidean area,
finite and strictly positive. This cancels the denominator only after
integration. No almost-everywhere choice of conditional kernel is needed.
\end{proof}

\subsection{A welding by disintegration}\label{sec:prob-kernel}
Write $\mathcal P_j$ for the exterior--interior pair measure of
\eqref{qs:conditionalwelding} with $\qd_{j,1}$ in the second slot.
A welding kernel is a probability kernel from pairs to decorated
outputs whose cuts are the given pair and whose seam identifies
equal lengths in opposite boundary orientations, for almost every
input pair. We construct kernels for both values of $j$.

\paragraph{Spaces on which we condition.}
Keep the normalized fields, marks and side measures of
Section~\ref{sec:matching}, dropping the auxiliary $z$ and restoring
the true perimeter. For a single-root disk add the length trisection
points in order from the root and send this triple to $0,1,-1$.
For a bulk point and a root use $i,0$. For an ordered bead use
the two ends and the free median. All these normalizations are
Borel on their domains. For example the trisection points are
distinct by diffuseness and full support, and the map taking
three cyclically ordered points to the prescribed triple depends
continuously on that triple. With these choices two representatives
of the same measured surface have identical records, since the
normalization removes every automorphism. Conversely the records
specify representatives. On the laws in question the measures are
recovered from the fields as in Section~\ref{sec:matching}.
Thus one can work on Borel subsets of the countable products there,
or on the full products with a cemetery value for failed tests.
A surface-valued map is obtained by sending a normalized record
to its class. No conditional law on an unspecified quotient is used.

\paragraph{The marked kernel.}
Use the marked chart pinned at $0,i$ for the output of
Theorem~\ref{Conditional Welding}. Denote its joint measure with
its cuts by $\mathcal J_1$. The first marginal, on input pairs,
is $\mathcal P_1$. This marginal is $\sigma$-finite. For $W<\kappa$
use bounded free-length intervals separated from zero by
Lemma~\ref{quantum length converges}. For $W\ge\kappa$ further
restrict to $\omega_D\ge 1/n$ by Corollary~\ref{strip-finite}.
Each such restriction has finite mass without conditioning on
two exact lengths. More explicitly let $F_n$ require
$1/n\le A\le n$ and $\omega_D\ge1/n$, with $\omega_D=1$ for
$W<\kappa$. These increasing sets depend only on the exterior.
On each $F_n\setminus F_{n-1}$, $F_0=\varnothing$, of positive
mass, divide the restricted joint law by that mass and apply the
regular conditional probability theorem on standard Borel spaces.
Multiplying back affects only the input marginal. Pasting these
probability kernels and choosing an arbitrary value on null pieces
gives
\[
 \mathcal J_1(dD,dV^q,dE)
 =\mathcal P_1(dD,dV^q)\,\mathsf K_1(D,V^q;dE),
\]
where $V^q$ is the interior disk with bulk mark $q$.
The relation between a pair and its welded output is measurable.
Equality of cut records is a Borel diagonal test, and pointwise
matching is checked on a countable dense set in each closed side
and then by continuity at the residual contacts, as in
Proposition~\ref{seam-match}. The integral of the conditional
probability of failure is zero on every finite piece. Hence
$\mathsf K_1$ gives probability one to weldings of its input for
$\mathcal P_1$-almost every pair.

\paragraph{The unmarked kernel.}
Take a disk $V$ with a single boundary mark in its trisection chart.
Write $\mu_V$ for area in this chart and $A(V)$ for total area.
Then $0<A(V)<\infty$ almost everywhere for the ordinary disk.
The definition of typical marking gives, after marking in this chart,
\begin{equation}\label{pair-mark}
 \mathcal P_1(dD,dV^q)
   =\mathcal P_0(dD,dV)\,\mu_V(dq).
\end{equation}
This is a pushforward under $(V,q)\mapsto V^q$. Indeed the
factor $A(V)$ in the law of the marked disk cancels the denominator
in the normalized mark law. For the length version, the unrestricted marked and unmarked
ordinary disks are $\sigma$-finite. For the first use the perimeter
power in Lemma~\ref{quantum length converges}, and for the second
also restrict area from below, since the projection of the first
is the second weighted by area. Marking preserves perimeter, so
uniqueness of disintegration gives the same identity for Lebesgue-a.e.\
perimeter. One can first multiply both marked measures by the same
strictly positive integrable function of the marked disk, compare
the resulting finite kernels on a countable generating algebra
and then divide out that function. The common exceptional set
contributes zero to the integral against $d\ell$ in
\eqref{qs:conditionalwelding}, even if the exterior kernels have
infinite mass. This proves \eqref{pair-mark} by Tonelli. In particular
\[
 \mathcal P_0(F_n\cap\{A(V)\ge 1/n\})
 \le n\mathcal P_1(F_n)<\infty .
\]
These sets exhaust the unmarked inputs up to a null set.

Let $\mathfrak e$ erase the bulk point, retaining the old chart as
an auxiliary representative. With $V^q$ re-embedded in the marked
chart, define the unmarked kernel by
\begin{equation}\label{unmarked-kernel}
 \mathsf K_0(D,V;\cdot)=\int_V
       (\mathfrak e_*\mathsf K_1(D,V^q;\cdot))\,\frac{\mu_V(dq)}{A(V)} .
\end{equation}
The chart changes are measurable, and \eqref{pair-mark} and Tonelli
show that the exceptional marked pairs are avoided for
$\mu_V$-almost every $q$ for $\mathcal P_0$-almost every pair.
Erasure preserves the cuts and the length identification. This proves
that $\mathsf K_0$ is a welding kernel. Multiplying \eqref{unmarked-kernel}
by $\mathcal P_0$ shows exactly that its joint law is the image of
$A(V)^{-1}\mathcal J_1$ by erasure on input and output. Denote the
decorated output marginals by $\mathcal W_0,\mathcal W_1$. Right
invariance makes their uniform embeddings independent of the
auxiliary representative. This construction uses only typical
marking on the ordinary interior disk.

\subsection{Uniform embeddings}
For one marked boundary point use \emph{right} Haar measure on its
stabilizer, since changing representative composes the random map on
the right. In the coordinates above for $p=0$, right composition by
$(A,B)$ takes $(a,b)$ to $(aA,B+bA)$. Thus $da\,db/a^2$ is right
invariant and in $q$ coordinates it equals $d^2q/(y|q|^2)$.
For the full group use
$dp\,d^2q/(y|q-p|^2)$. This follows either from the invariant hyperbolic
area at $q$ and harmonic measure at $p$, or by the M\"obius change of
variables. The full group is unimodular.

\begin{Prop}[Uniform law after erasure]
Weighting\label{inter Lemma on SLE tilt} $\mathcal W_1$ by inverse interior area and forgetting the
bulk mark gives both uniform identities of Theorem~\ref{Main welding theorem}.
\end{Prop}
\begin{proof}
Retain the point $q$ during the entire change of variables. Write
$v=\beta_{2W+2}$. Pushing the pinned field forward by
$g$ multiplies the new field law by $y^2a^{\Delta_v}$, by
Proposition~\ref{pushforward of LCFT}. The conditional curve probability
is transported to $m_p(\cdot\mid E(q))$. The scalar multiplying this
probability after applying Haar measure is
\[
 \frac{y^2a^{\Delta_v}}{y|q-p|^2}
 =k_p(q)^{1-\Delta_v}=k_p(q)^\lambda .
\]
By Lemma~\ref{rela bet SLE and SLE tilt}, for each fixed $q$,
\[
 k_p(q)^\lambda m_p(d\eta\mid E(q))
 =c_*^{-1}\mathbf1_{\{q\in D_\eta(p)\}}m_p(d\eta).
\]
We use this pointwise identity before integrating over $q$.
In particular there is no division by $|D_\eta(p)|$ at this step.
The resulting measure, up to a finite positive constant, is
\[
 \mathbf1_{\{q\in D_\eta(p)\}}
 \LF_{\mathbb H}^{(v,p),(\gamma,q)}(d\phi)\,d^2q\,
 m_p(d\eta)\,dp .
\]
For the stabilizer take $p=0$ and omit $dp$ throughout. The area insertion
identity replaces the field and point factors by
$\LF_{\mathbb H}^{(v,p)}(d\phi)\mu_\phi(d^2q)$.
To justify this identity, restrict $c$ to a bounded interval and $q$ to a compact
subset of $\mathbb H$. Test against continuous compactly supported
functions of $q$ and bounded continuous field cylinders. On the chaos
side, regularized masses on this compact set are uniformly integrable
by a moment of order $1<t<4/\kappa$ \cite[Theorem 2.11]{RVmom},
using the same covariance comparison as in Section~\ref{sec: curve law}
in dimension two. On the other side, Gaussian translation by the
regularized potential gives the prefactor of
Definition~\ref{Def one bulk one boundary}. It converges uniformly on
the compact set, and each test pairing of the shift converges by local
integrability of the logarithm. The translation acts on the centered
field and leaves the integration coordinate $c$ unchanged. Passage to
the limit therefore gives the claimed identity on this determining
class. Extend to nonnegative tests by monotone class and exhaust the
two restrictions. We may now restrict the point to the curve interior.

Now multiply by $1/A_{\rm in}$ on both sides, then project away $q$.
On the left this is the definition of $\mathcal W_0$ followed by uniform
embedding, since quantum area is conformally invariant. On the right
the integral of the restricted area measure is exactly $A_{\rm in}$.
To check finiteness here, the insertion $v< Q$ permits locally finite
area even near the root, and the loop has bounded range. Equivalently,
apply the marked identity on the event $A_{\rm in}=\infty$. This event
has zero mass on the marked disk side, so Tonelli forces it to have zero
mass under the unmarked product on the right. The area is positive
since chaos charges every open set. This proves the two identities
without dividing by a Haar mass.
\end{proof}

\subsubsection{Which area is removed?}
Two integrations over the same interior point occur in this argument.
It is useful to compare them with the loop held fixed. Write
$D=D_\eta(p)$ and let $|D|$ denote Euclidean area. In the decomposition
of the curve measure in \eqref{eqn:decomp of bubble in the main},
the point is integrated against planar Lebesgue measure. In the
uniform embedding of the marked surface in
Proposition~\ref{inter Lemma on SLE tilt}, the insertion first turns
the point measure into quantum area. The corresponding cancellations
are
\[
 \frac{1}{|D|}\int_D d^2q=1,
 \qquad
 \frac{1}{A_{\rm in}}\int_D\mu_\phi(d^2q)=1,
 \qquad A_{\rm in}=\mu_\phi(D).
\]
The first denominator depends only on the embedded curve. The second
depends also on the field and is intrinsic to the cut surface.
For example, shifting the field by $c$ leaves $|D|$ unchanged and
multiplies $A_{\rm in}$ by $e^{\gamma c}$. This is why removing
a typical area mark from a quantum disk requires the second
normalization. When the charge differs from $\gamma$, the insertion
no longer represents ordinary area marking, and the effect of
forgetting the point must be examined again.

\chpt{QUANTUM BUBBLE ZIPPERS WITH GENERIC INSERTIONS AND APPLICATIONS}\label{chpt:generalization and applications}
The ordinary area mark plays two roles. It fixes an embedding
together with the root, and it weights a surface by the area of
its interior. We first change the insertion at this point, following
the use of bulk charges in \cite[Section 4.2]{FZZ}. We then examine
which independence properties survive when the point is forgotten.
The last section compares an SLE computation of a conformal radius
with identities obtained by integrating the cut law.
\section{Quantum bubble zippers with generic bulk insertions}\label{sec:bulk insertion of general weight}
\subsection{Quantum disks with generic bulk insertions}
\begin{Def}[Generic disk]\label{def:general qd}   
For $\alpha\in\mathbb R$ and $\beta<Q$, let $\qd_{1,1}(\alpha,\beta)$
be the image of $\LF_{\mathbb H}^{(\alpha,i),(\beta,0)}$ under
$\phi\mapsto(\mathbb H,\phi,i,0)/{\sim_\gamma}$, with the equivalence
relation of \eqref{quantum equivalence relation}.
\end{Def}
It will be convenient to move the root between zero and infinity.
The next formula records the two Jacobian factors separately.

\begin{Lemma}[Moving a boundary insertion]\label{transformation rule}
For $q\in\mathbb H$ let $f$ take $(\infty,i)$ to $(0,q)$. Then
\[
 f_*\LF_{\mathbb H}^{(\beta,\infty),(\alpha,i)}
 =|q|^{2\Delta_\beta}(\Im q)^{2\Delta_\alpha-\Delta_\beta}
 \LF_{\mathbb H}^{(\beta,0),(\alpha,q)} .
\]
\end{Lemma}
\begin{proof}
First invert by $z\mapsto-1/z$, then use the map of
Lemma~\ref{rela bet SLE and SLE tilt} with $p=0$ and apply
Proposition~\ref{pushforward of LCFT}.
\end{proof}

\subsection{Changing the charge inside a cut disk}
\begin{proof}[Proof of Theorem~\ref{welding of generalized weight}]
At $W=\kappa/2$ and $\alpha>\gamma/2$ the fixed-length formula
is \cite[Theorem 4.6]{FZZ}, with the tilt in their (4.3).
For general $W$ and $\alpha$, we first change the unrestricted
law using a circle and its conformal image. We then recover the
field at the insertion and separate the common length scale.

\smallskip\noindent\emph{The local change of charge.}
Let $t=\alpha-\gamma$ and $d=(\alpha^2-\gamma^2)/2$.
Write $X$ for the field in the interior chart $\mathbb H$ pinned at $i,0$.
Multiply the pair identity by
\[
 \epsilon^d \exp\{t X_\epsilon(i)\},
\]
where the subscript means a circle average. Use tests of the exterior
surface and of the interior field outside a fixed disk about $i$, with
$\epsilon$ smaller than that disk. The averaging circle lies entirely
within the interior chart.

In a chart with the
charged point at $i$, let $F$ be univalent on a neighborhood of
$\overline{B(i,\epsilon)}$, fixing $i$, with image of the closed disk
in $\mathbb H$. Put $D=|F'(i)|$ and let $\sigma$ be the image of the
uniform circle probability. Under an insertion $\gamma$ at $i$, weighting
by $\epsilon^d\exp\{t(\phi,\sigma)\}$ changes the insertion to $\alpha$
on observables outside the image disk, with scalar $D^{-d}$.
Here $G=G_{\mathbb H}$. To see the source of the scalar, observe
first that the Gaussian shift changes the potential there by
$tG(\cdot,i)$ up to a spatially constant term, by harmonic averaging. For the singular part
$-\log|z-w|$ the interaction of $\sigma$ with $i$ and its self-interaction
are both $-\log(\epsilon D)$, by the mean-value formula applied to
$(F(z)-F(w))/(z-w)$ and the unit-circle logarithmic energy.
Their coefficients sum to $\gamma t+t^2/2=d$. All regular terms give
exactly the new insertion prefactor by the same mean-value property.
To see this with the unit-semicircle normalization, write
$G(z,w)=-\log|z-w|-\log|z-\bar w|+a_0(z)+a_0(w)$ with
$a_0(z)=2\log|z|_+$. The extra constant
$t(\sigma(a_0)-a_0(i))$ in the shifted field is absorbed in the zero mode.
Its density contributes
$-t(\alpha+\beta/2-Q)(\sigma(a_0)-a_0(i))$ to the log weight for boundary
charge $\beta$ at zero. The self-interaction, background and old charges
contribute $(t^2+t(\gamma+\beta/2-Q))(\sigma(a_0)-a_0(i))$, cancelling this
term. For the length observables, first take regularizations on compact
boundary arcs in collars disjoint from the image disk. The identity
on the restricted fields passes to measurable limits on these collars.
Exhaust each side by such arcs. Marked ends have zero length,
and summing over the countably many sides gives the full lengths.

In the interior chart $F$ is the identity, so this operation changes
$\qd_{1,1}(\gamma,\gamma)$ to $\qd_{1,1}(\alpha,\gamma)$ leaving the
matching perimeter unchanged. The proportionality between the ordinary
marked disk and $\qd_{1,1}(\gamma,\gamma)$ is incorporated once in the
constant. In the ambient chart condition on the independent loop and take
$F=\psi_\eta$. The coordinate correction has circle average $Q\log D$.
Hence the scalar is
$D^{Qt-d}=D^{2\Delta_\alpha-2}$, precisely the tilt in
\eqref{twisted SLE bubble: RN derivative}. The exterior and the tested
interior field are outside the image disk. All these equalities hold on
nonnegative tests, by the Gaussian shift formula and Tonelli.

\paragraph{Determination of the measure.}
Write $M_W=\mathcal M^{\disk}_{0,2}(W)$ for every $W>0$. Retain
the full exterior record, the free exterior length and a countable
family of smooth tests in the punctured interior chart. For the cut of
the tilted embedded sample, all exterior fields, free lengths and
boundary identifications are well defined. Indeed on the complement
of any fixed neighborhood of $i$ the insertion calculation gives local
absolute continuity in both directions. One can use a countable
sequence of radii in the pinned interior chart, conditional on the loop.
In particular the exterior record, including the seam lengths,
is measurable off that neighborhood. Conditional on the loop the
two field laws restricted there have the same null sets. Integrating
in the loop preserves this property since the curve tilt is finite
and strictly positive. Thus the exterior exhaustion used below
works on both sides. Each
cylinder identity above is exact once the averaging circle is smaller
than the distance from the finitely many test supports to $i$.
For fixed $\epsilon$ the circle functional can be defined by a common
smooth regularization on the two equal input laws. In the embedded
calculation its pushforward to the image curve has the same limit
in Gaussian mean square, conditionally on the loop, by integrability
of the logarithmic kernel.

For a finite determining class restrict $D$ to a set of finite $M_W$
measure with seam length $p\in[1/n,n]$. Such sets exhaust the exterior
law by the finite restrictions for $p^{1-4/\kappa}M_W$ above. Also
restrict one smooth interior average of integral one supported away
from $i$ to $[-n,n]$. In the centered construction of the interior
kernel put $L=\nu_{h_0}(\mathbb R)$, $j=2(\alpha+\gamma/2-Q)/\gamma$
and write $G$ for that test of $h_0$. The restriction implies
\[
 |\log L|\le \log n + (\gamma/2)(n+|G|).
\]
Thus $p^{j-1}L^{-j}$ on this set has bounded integral uniformly in
$p\in[1/n,n]$, by Gaussian exponential moments. The cylinder equality
itself gives the same finite bound on the other side. Monotone class
and exhaustion give equality on punctured fields. Both full fields
are locally $H^{-1}$, since the GFF has this property and the inserted
logarithms are locally square integrable. Restriction off a point is
injective on this space. A distribution supported at one point is a
finite combination of derivatives of a point mass, none of the nonzero
combinations being in $H^{-1}$ in dimension two by the Fourier norm.
Restriction is Borel with Borel inverse on its image by the Borel
injection theorem. This proves the unrestricted identity on full
fields. To check the constant, the pinned theorem starts with
$K_W$ times the field and conditional loop law. The ordinary interior
contributes $c_{\rm disk}$ on conversion to the field convention.
Dividing by $K_W$ gives $C_W=c_{\rm disk}/K_W$ at every charge.

\paragraph{Specifying the kernel at one.}
Equality of two disintegrations alone determines their kernels
only for almost every length. We now choose representatives by
scaling, so that a statement at the particular length one makes
sense. Let $S_a$ add $(2/\gamma)\log a$ to a field, multiplying lengths by
$a$, and put $\delta=1-2W/\kappa=v/\gamma$. The exterior law in
coordinates $(a,D_1)=(A,S_{1/A}D)$ has the form
\begin{equation}\label{scale-disk}
 a^{\delta-1}da\,\mathcal H_W(dD_1).
\end{equation}
For thick disks this follows by substituting $a=e^{\gamma c/2}A_0$
in the zero mode, as $2(\beta_W-Q)/\gamma=\delta$. For a thin disk,
pushing its thick bead intensity forward by $S_b$ multiplies that
intensity by $b^\delta$. The time interval of the Poisson construction
is then multiplied by $b^\delta$, so its Lebesgue mixing measure
gives $(S_b)_*M_W=b^{-\delta}M_W$.

Here is the product argument without any local finiteness assumption
on the length marginal. In coordinates $(t,U)=(\log a,D_1)$ let $N$
be the image of $a^{-\delta}M_W$. Translation of $t$ preserves $N$.
Put $\mathcal H_W(B)=N([0,1]\times B)$. For nonnegative $F$, Tonelli
and translation by $u$ give
\begin{align*}
 \int F(t,U)\,dN
 &=\int_{\mathbb R}du\int\mathbf1_{[0,1]}(t+u)F(t,U)\,N(dt,dU)\\
 &=\int_{\{0\le t\le1\}}
           \left(\int_{\mathbb R}F(t-u,U)\,du\right)N(dt,dU)\\
 &=\int\mathcal H_W(dU)\int_{\mathbb R}F(s,U)\,ds .
\end{align*}
This proves \eqref{scale-disk}. To see $\sigma$-finiteness, take a
countable finite-$N$ cover of the slab $0\le t\le1$. For each member
and each $n$, the shapes whose section in $t$ has length greater
than $1/n$ have finite $\mathcal H_W$ mass by the displayed formula.
These sets cover the shape space up to a null set.

Write $\ell$ for the seam length of $D_1$. Its kernel under
$\mathcal H_W$ with respect to $d\ell$ is our convention for
$\mathcal M_{0,2}^{\disk}(W;1,\ell)$. This disintegration exists even
if the projection has infinite density. Indeed any Lebesgue-null
set of ratios gives a planar null set of length pairs $(a,a\ell)$,
hence is null by the two-length disintegration in \cite[(2.2)]{Weldisk}.
First disintegrate an equivalent probability and then restore its
density. This prescription specifies the kernel up to a null set of
$\ell$ and fixes the scaling version at $a=1$.

Now undo the common scale $a$ on both cut surfaces. The
variable $\ell$ is the seam length \emph{after} scaling. The
pushforward of the unit shape measure already includes $d\ell$,
so there is no additional change of variables in the seam. The interior
kernel at $a\ell$ is $a^{q_\alpha}(S_a)_*$ of the kernel at $\ell$,
where $q_\alpha=2(\alpha-Q)/\gamma$. Thus the remaining scalar in
the disk product is $a^{\delta+q_\alpha-1}da$. The pinned LF law
has exactly this length exponent since its boundary charge is $v$.
The curve tilt is unchanged by additive rescaling. Integrating the
common scalar on $[1,2]$ and dividing by its finite positive integral
gives \eqref{general welding equation} at one.
\end{proof}

\subsection{When can one restore an erased mark?}\label{sec:marking}
We now return to a bulk charge of $\gamma$. In the ordinary disk
one can erase the bulk mark with weight equal to the reciprocal
area and then restore it by area marking. Does the same procedure
work if we change the boundary charge to $\beta$? The answer
depends on the power of the boundary derivative in the uniform
embedding. Keep the boundary root at zero, write
$F_\beta=\LF_{\mathbb H}^{(\beta,0)}$, $k(q)=\Im q/|q|^2$, and let
$\mathcal U$ denote embedding by the right Haar measure $da\,db/a^2$
on $g(z)=az/(1+bz)$, $a>0$. Other marks are carried along. We use
ordinary area marking to mean integration against unnormalized
quantum area, equivalently weighting by total area and sampling
from normalized area when it is finite. Length marking has the
analogous meaning.

\begin{Prop}[Obstruction to ordinary marking]\label{mark-obstruction}
For $\beta<Q$ the uniformly embedded marked disk of
Definition~\ref{def:general qd} satisfies
\begin{equation}\label{marked-haar}
 \mathcal U\qd_{1,1}(\gamma,\beta)(d\phi,dq)
 = F_\beta(d\phi)\, k(q)^{1-\Delta_\beta}\mu_\phi(d^2q).
\end{equation}
This marked law can be obtained by ordinary area marking of a disk with only the
boundary root, up to a positive finite constant, if and only if
$\beta=\gamma$. Moreover, for $W>\kappa/2$ with $W\ne2$, adding
two ordinary length marks to a disk with only the root cannot give
the quantum triangle of weights $2,2,W$ with the weight-$W$ vertex
at the root, even up to a positive finite constant.
\end{Prop}
\begin{proof}
In \eqref{marked-haar} put $q=g(i)$, $y=\Im q$. Then $a=1/k(q)$
and $da\,db/a^2=d^2q/(y|q|^2)$. The field factor from
Lemma~\ref{transformation rule} at $\alpha=\gamma$ is
$|q|^{2\Delta_\beta}y^{2-\Delta_\beta}=y^2a^{\Delta_\beta}$.
Indeed inversion exchanges zero and infinity and fixes $i$, with
both derivative moduli equal to one in the local charts.
The resulting density in $d^2q$ is
$k(q)^{1-\Delta_\beta}$. Use the bulk insertion identity of
Section~\ref{sec:proof of main based on conditional welding} with
boundary charge $\beta$ to obtain \eqref{marked-haar}.

If a measure on disks with one root gave this law by area marking,
let $N$ be its uniform embedding, absorbing the constant. By covariance
of area its embedded marked law would be $N(d\phi)\mu_\phi(d^2q)$.
Indeed, for each input disk one can integrate first over embeddings
and then over marks in the image chart by Tonelli. For a compact
disk $B\subset\mathbb H$ of positive radius restrict the resulting
identity to $0<\mu_\phi(B)<\infty$ and divide by $\mu_\phi(B)$.
There $N$ must have density
\[
 \frac{\int_B k(q)^{1-\Delta_\beta}\,\mu_\phi(d^2q)}{\mu_\phi(B)}
 \quad\text{with respect to }F_\beta.
\]
Two small disks on which the weight has disjoint ranges give
incompatible densities on their common full $F_\beta$-measure set.
Here local finiteness and full support hold away from the boundary,
and $F_\beta$ is nonzero and $\sigma$-finite by its zero mode.
This comparison uses only finite local mark masses. Thus
$\Delta_\beta=1$. Its two roots are $\gamma,4/\gamma$, of which
only $\gamma$ lies below $Q$. For example at $\beta=0$ the
weight takes values $1$ at $i$ and $1/2$ at $2i$, so sufficiently
small disks around these two points already yield the contradiction.
The converse follows from
\eqref{eq:ordinary-marked-field} and typical marking.

For the triangle take $\beta=\beta_W$ and choose one cyclic order
of the two added marks. In the chart with vertices $-1,0,1$ the
triangle has field law proportional to
$\LF_{\mathbb H}^{(\gamma,-1),(\beta,0),(\gamma,1)}$ by
\cite[Definition 2.17]{QT22} and a fixed conformal change of chart.
All three weights exceed $\kappa/2$. Restrict its uniform embedding
to $x=g(-1)<0<y=g(1)$, so $|b|<1$. We have
\[
 x=\frac{-a}{1-b},\qquad y=\frac a{1+b},\qquad
 dx\,dy=\frac{2a}{(1-b^2)^2}\,da\,db,\qquad a=\frac{-2xy}{y-x}.
\]
The field covariance factor is $a^{\Delta_\beta+2}/(1-b^2)^2$.
Combining with right Haar measure gives, up to a fixed constant,
\begin{equation}\label{triangle-haar}
 F_\beta(d\phi)\left(\frac{-2xy}{y-x}\right)^{\Delta_\beta-1}
                     \nu_\phi(dx)\nu_\phi(dy).
\end{equation}
Here inserting two boundary charges $\gamma$ against $dx\,dy$
is ordinary length marking on separated intervals away from zero.
For detail, regularize both exponential insertions on compact
intervals of opposite sign and use the Gaussian shift formula.
The interaction between intervals is bounded. To prove uniform integrability of the product masses
on bounded zero-mode windows, choose
$1<q<4/\kappa$ and apply covariance comparison to the sum field on
the product of the two intervals. Two independent restrictions plus
a common Gaussian of sufficiently large fixed variance dominate its
covariance, since all cross terms are bounded. The comparison moment
factors into the two finite $q$th moments times a constant. This
justifies passage to the limit, followed by exhaustion.

For two ordinary length marks the factor multiplying
$\nu_\phi(dx)\nu_\phi(dy)$ would be a single field measure.
Integrate over each of two compact rectangles with disjoint ranges
of the displayed weight and divide by the product of the interval
masses, as for area. This forces $\Delta_\beta=1$, hence $W=2$.
Ordering the marks only changes a constant on the chosen sector.
\end{proof}

For $\beta\le\gamma$, define $\qd_{0,1}(\gamma,\beta)$ as a
measure on one-root surfaces by weighting $\qd_{1,1}(\gamma,\beta)$
by inverse area and erasing the bulk point. In the pinned field
the change from boundary charge $\gamma$ to $\beta$ adds
$(\gamma-\beta)\log\min(1,|z|)\le0$ and changes the zero-mode
density by a positive finite factor at each $c$. Finiteness of area
thus follows from the ordinary marked disk, and positivity from
interior full support. Under $F_\beta$ area is also finite almost
everywhere by \eqref{marked-haar}. On infinite-area fields the
left side vanishes, whereas the positive mark weight on the right
would give positive mass if these fields had positive $F_\beta$
measure.
Projecting \eqref{marked-haar} after inverse-area weighting gives
\begin{equation}\label{erased-haar}
 \mathcal U\qd_{0,1}(\gamma,\beta)(d\phi)
 = F_\beta(d\phi)
   \frac{\int_{\mathbb H}k(q)^{1-\Delta_\beta}\mu_\phi(d^2q)}
        {\mu_\phi(\mathbb H)} .
\end{equation}
This is an identity of nonnegative measures, allowing an infinite
numerator. There is also a direct check on the transformation law.
Left composition by $g_{A,B}$ sends $(a,b)$ to $(Aa,b+aB)$,
so its pushforward multiplies right Haar measure by $A$.
Consequently any uniform embedding at the root transforms by $A$,
while $F_\beta$ alone transforms by $A^{\Delta_\beta}$.
The ratio in \eqref{erased-haar} supplies the missing power since
$k(g_{A,B}(q))=k(q)/A$. For $\beta=\gamma$ the ratio is one, and the erased law
is $\qd_{0,1}/c_{\rm disk}$ in the convention of
Theorem~\ref{welding of generalized weight}. The main welding uses
precisely this ordinary marking case, whatever the exterior weight.

\subsection{Finiteness after removing the bulk mark}\label{sec:erasure}
There are two separate questions about the ratio in
\eqref{erased-haar}. The preceding calculation shows when it
reduces to one. We next determine when its numerator is finite.
The only possible divergence occurs at the root, where the power
of $k(q)$ competes with the decay of quantum area on small shells.

Here and in the two-cut construction, $W$ denotes the
\emph{interior} weight. In Theorem~\ref{Main welding theorem}
this weight was always two, regardless of the exterior weight.

\begin{Prop}[Threshold for inverse-area erasure]\label{erase-threshold}
Let $\beta\le\gamma$, $\theta_\beta=1-\Delta_\beta\ge0$ and
\[
 \chi_\beta=\gamma(Q-\beta)-\theta_\beta .
\]
The measure $\qd_{0,1}(\gamma,\beta)$ obtained by inverse-area erasure
is $\sigma$-finite if $\chi_\beta>0$. If $\chi_\beta\le0$, every
measurable set has mass zero or infinity. Both assertions hold
also for the scaling kernel at every positive perimeter.
For $\beta=\beta_W$, $W\ge2$, the first case is exactly
\begin{equation}\label{erase-weight}
 2\le W<W_{\rm c}(\kappa),\qquad
 W_{\rm c}(\kappa)=\frac{5\kappa+\sqrt{17\kappa^2-8\kappa+16}}{2}.
\end{equation}
\end{Prop}
\begin{proof}
\emph{The integral at the root.}
Write $Z_\beta=\int k(q)^{\theta_\beta}\mu_\phi(d^2q)$ under $F_\beta$.
Away from zero $k$ is bounded and total area is finite. In the unit
half-disk $\phi=h-\beta\log|\cdot|+c$, where $h$ is the centered
free field of Section~\ref{sec: curve law}. It suffices to work at
$c=0$, since changing $c$ multiplies $Z_\beta$ by $e^{\gamma c}$.
Let $K=\{z\in\mathbb H:e^{-2}<|z|<e^{-1}\}$. Let $X_j$ be the semicircle average at radius $\exp(-j)$ and put
$h_j=h(\exp(-j)\,\cdot)-X_j$ in the unit half-disk. The Green
kernel gives $\operatorname{Cov}(X_j,X_l)=2\min(j,l)$ and $h_j$
has the law of $h$ there, independently of $X_j$. Scaling area
and using the homogeneity of $k$ yields
\begin{equation}\label{root-shell}
 \int_{\exp(-j)K} k(q)^{\theta_\beta}\mu_\phi(d^2q)
   =\exp\{\gamma X_j-j\chi_\beta\}\,Z_j,\qquad
 Z_j=\int_K k(z)^{\theta_\beta} |z|^{-\gamma\beta}\mu_{h_j}(d^2z).
\end{equation}
Here $j\ge0$. The intervening semicircles have zero area by the
local first moment in the interior. The $Z_j$ have the same positive
law, with no mutual independence required.

This law has a positive moment. Indeed the deterministic weight is
bounded on $K$. Cover its part at heights between $s$ and $2s$ by
$O(s^{-1})$ boxes of width $s$, for small dyadic $s$. Use a semicircle
of radius $4s$ about the real projection of each box center, inside
the unit half-disk. After scaling, the box lies in a fixed compact
subset of the open half-disk, where the first moment of area is
finite. Separating the independent semicircle average of variance
$2\log(1/(4s))$ gives a bound $C s^{\gamma Q t-\kappa t^2}$
for the $t$th moment of a box mass, $0<t<1$. Choose
$1/2<t<\min(1,2/\kappa)$. Then
$\gamma Q t-\kappa t^2-1=\kappa(t-1/2)(2/\kappa-t)>0$.
Subadditivity and summation over scales give the assertion, and
smaller positive moments follow as well.

If $\chi_\beta>0$, choose a smaller $t>0$ with
$\kappa t<\chi_\beta$. By independence at each individual scale,
the $t$th moments in \eqref{root-shell} sum to a finite number,
since their exponential rate is $\kappa t^2-t\chi_\beta<0$.
It follows that $Z_\beta<\infty$ almost surely.

If $\chi_\beta\le0$, choose increasing deterministic integers
$j_n$ so large that $j_{n-1}/j_n\le 2^{-n}$ and
\[
 \mathbb P\{Z_{j_n}<\exp(-\gamma\sqrt{j_n}/2)\}\le 2^{-n}.
\]
This is possible by positivity and equality of the marginal laws.
By Chebyshev and Borel--Cantelli,
$|X_{j_{n-1}}|\le\sqrt{j_n}$ eventually, and the displayed
bad events for $Z_{j_n}$ occur only finitely often. The independent
Gaussian increments $X_{j_n}-X_{j_{n-1}}$ exceed $2\sqrt{j_n}$
infinitely often, since the probabilities are bounded below by
a positive constant. Along these indices the shell integral is
at least $\exp(\gamma\sqrt{j_n}/2)$ eventually. Thus $Z_\beta$
is infinite almost surely, including at equality.

\emph{Returning to surfaces.}
Choose a representative by placing the boundary root at zero
and the next two length trisection points at $1,-1$ in cyclic
order. Length is finite, diffuse and of full support by comparison
with charge $\gamma$ on the pinned disk, since the extra multiplier
is bounded above by one and strictly positive off zero. From an embedded
field we can recover the group element taking this triple to the
observed triple, then undo it to recover the chosen representative.
These are measurable operations by quantiles and the three-point
map, using simultaneous covariance as in Section~\ref{sec:matching}.
Consequently the embedded measure in \eqref{erased-haar} is
measurably equivalent to the erased surface measure with a right
Haar coordinate, integrated in that order.

If the density in \eqref{erased-haar} is finite almost everywhere,
take a countable cover by sets of finite embedded mass. For each
set and each $n\ge1$, the surfaces for which the Haar measure of
its section exceeds $1/n$ have finite mass. These sets cover almost
all surfaces since Haar measure is nonzero. Conversely if the
density is infinite almost everywhere, the embedded measure takes
only the values zero and infinity. A surface set of finite positive
mass together with a fixed group set of finite positive Haar mass
would contradict this. This proves the dichotomy without assuming
$\sigma$-finiteness of the projection.

Finally let $j_*=2(\gamma+\beta/2-Q)/\gamma$. The perimeter kernel
of the erased law, obtained by weighting and projecting the marked
kernel, is
\[
 \qd_{0,1}(\gamma,\beta;l)
   =l^{j_*-3}(S_l)_*\qd_{0,1}(\gamma,\beta;1).
\]
Indeed inverse area supplies $l^{-2}$ and the marked kernel supplies
$l^{j_*-1}$. A set of unit shapes of finite positive mass would give
such a set at unrestricted perimeter by taking all its rescalings
over $1\le l\le2$. In the divergent case this is impossible.
Conversely, in the finite-density case let $(E_n)$ cover the
unrestricted space by sets of finite mass. By the kernel formula,
for almost every $l\in[1,2]$ all the sets $S_l^{-1}E_n$ have
finite unit mass simultaneously. Fixing one such $l$ gives the
required countable cover at perimeter one.
For $\beta=\beta_W$, use
$4\kappa\chi_\beta=4\kappa(W-\kappa/2)-(W-2)(W+2-\kappa)$
to obtain \eqref{erase-weight}.
\end{proof}

For instance, $\kappa=2$ and $W=10$ give
$\gamma(Q-\beta_W)=9$ and $1-\Delta_{\beta_W}=10$.
At $W=2$ one has $\chi_\gamma=2-\kappa/2>0$ throughout
the parameter range of the ordinary welding.

\subsection{A pinned law from two cuts}\label{sec:two-cuts}
Fix an interior weight $W>2$ and an exterior weight $W_1>0$.
We first treat $W_1\ge\kappa/2$ and return to a thin exterior
in Section~\ref{sec:thin-extension}. The intermediate weights are
\[
 w=\frac{W-2}{2},\qquad L=w+W_1,\qquad
 \beta_{2w+2}=\beta_W,\qquad \beta_{2L+2}=\beta_{2W_1+W}.
\]
The first cut separates an ordinary interior disk from an
exterior of weight $L$. A chord through that exterior leaves a
layer of weight $w$ next to the inner loop and a disk of weight
$W_1$ outside the new loop. When we forget the first interface,
the ordinary disk and the middle layer together form the new
interior. Its root charge should therefore be $\beta_W$.

This last step requires care. Theorem~\ref{Conditional Welding}
specifies a law of cuts. It does not imply that all embeddings
of the same input disks agree. We prove the comparison we need
under explicit geometric and field regularity assumptions.

\begin{Lemma}[Comparison across an interior seam]\label{seam-comparison}
Take a realization of Theorem~\ref{Conditional Welding} with exterior
weight $w>0$, outside a null set for its joint law. Suppose the same
marked pair is realized in a Jordan domain, with the bulk point and
root retained. Assume its interface is a Jordan loop in the closed
domain, parametrized by interior quantum length. Assume that the
portions of this loop in the open domain are exactly the open seam
intervals of the exterior beads, with the length identifications
of Proposition~\ref{seam-match}. In the single-bead case this means
the loop minus the root. If the second ambient field is locally
$H^{-1/8}$, the two decorated outputs agree up to conformal change
of coordinates.
\end{Lemma}
\begin{proof}
Work in bounded disk charts. In the reference sample the assertion
about open intervals follows from Lemma~\ref{closed-cuts}, including
the description of the residual contacts. Identify the two interiors
by their marked chart and each pair of corresponding exterior beads
by their strip charts. On an open seam interval the continuous
boundary values from the two adjacent pieces agree pointwise in
length by hypothesis. These maps and the map on the seam form a
homeomorphism between the open domains. Indeed at each interior
seam point choose a neighborhood avoiding the ambient boundary
and the complement of a slightly longer open seam subarc. Locally
there are just the two sides of a Jordan arc, by the Jordan--Sch\"onflies
theorem. The two continuous extensions agree there, and the same
reasoning applies to the inverse. Accumulations of distinct bead
intervals are on the ambient boundary and require no interior gluing.

The reference seam is locally conformally removable in the open
domain. To see this use the countable stopped tails in
Lemma~\ref{root-geometry}. After the stop an interior point of the
tail has a neighborhood in the remaining domain. In that chart
apply \cite[Proposition 3.14 and the paragraph following it]{DMS14}
to the one-force-point path, with $\kappa<4$ and force weight
$w-2>-2$. In the separated case use local absolute continuity
before the collision (with a countable sequence of stops with
force gap at least $1/n$ and time at most $n$), then the one-sided
restart of Lemma~\ref{root-geometry}. The collision itself is on the untouched
boundary. The local assertions hold simultaneously on an exhaustion
by the stops in that proof. Thus the homeomorphism is conformal also
across every interior seam point. Its boundary extension carries
the root to the root by continuity along the interior disk chart.

It remains to rule out a field difference on the seam. A localized
free field belongs to $H^{-s}$ almost surely for every fixed $s>0$.
Indeed the covariance on a compact interior set is bounded in
absolute value by $C(1+|\log|x-y||)$. For a smooth compact cutoff
the expected squared norm is bounded by a constant times
\[
 \int_0^\infty t^{s-1}e^{-t}(1+|\log t|)\,dt<\infty .
\]
This follows by writing $(1+|\xi|^2)^{-s}$ as the Laplace integral
of $\exp(-t|\xi|^2)$ with weight $t^{s-1}e^{-t}/\Gamma(s)$.
The heat kernel average of the localized logarithm is
$O(1+|\log t|)$ for small $t$, by scaling. One may first smooth by
the heat semigroup and then use monotone convergence of the squared
Fourier norms. Logarithmic insertions are locally square integrable.
The assertion for $s=1/8$ is preserved by smooth coordinate changes
on compact subsets, by the fractional difference norm and duality.

After the conformal identification the field difference is locally
$H^{-s}$ for $s=1/8$ and vanishes off the seam. Its possible support
in each compact subset has dimension at most $1+\kappa/8<2-2s$
by the same chordal dimension bound and countable stopped tails.
To check that this implies vanishing, cover the part of the seam
in the support of a smooth test by finitely many small balls with
$\sum_i r_i^{2-2s}$ arbitrarily small. Take the maximum of
nonnegative smooth cutoffs equal to one on these balls and supported
on their doubles. Its squared $H^s$ norm is at most
$C\sum_i r_i^{2-2s}$ by scaling, since the squared difference of
two maxima is bounded by the sum of the squared differences.
Smooth this maximum at a sufficiently small scale to keep it one
near the compact set. Multiplication by the fixed test is bounded
on $H^s$. Pairing the difference with the test times this cutoff
gives its original pairing, which must therefore be zero.
\end{proof}

\begin{Prop}[The outer loop with a retained bulk point]\label{conj:cond_gen_SLE_bubble}
Let $W>2$, $W_1\ge\kappa/2$, $w=(W-2)/2$, $L=W_1+w$ and
$v_*=\beta_{2L+2}=\beta_{2W_1+W}$. First sample an inner bubble
$\eta_I$ with force weight $L-2$ conditioned to surround $i$.
In its exterior sample a chordal
$\sle_\kappa(w-2;W_1-2)$ between the two root prime ends,
oriented with the inner loop on the left. Its image is an outer
loop $\eta_O$. Denote its probability law by $P^i_{W,W_1}$.
For a constant $c>0$, cutting
\[
 c\,\LF_{\mathbb H}^{(\gamma,i),(v_*,0)}(d\phi)\,
                P^i_{W,W_1}(d\eta_O)
\]
gives the exterior and interior pair law
\begin{equation}\label{nested-pinned}
 \int_0^\infty \mathcal M^{\disk}_{0,2}(W_1;\cdot,\ell)
       \times\qd_{1,1}(\gamma,\beta_W;\ell)\,d\ell .
\end{equation}
\end{Prop}
\begin{proof}
Since $L>\kappa/2$, the inner loop hits the ambient boundary only
at the root. The chord in its exterior is simple and does not hit
the open side of weight $W_1\ge\kappa/2$
\cite[Sections 2.2 and 2.7]{Weldisk}. Equivalently the right side
in the chordal cutting theorem is thick, whereas a further right
contact would separate two right components. In the prime end
closure the endpoints are distinct. On mapping back only the two
root ends are identified. The outer loop is therefore Jordan,
encloses the inner open disk and surrounds $i$. For instance, in
the exterior chart deform the chord to the left boundary arc
relative to its endpoints in the closed prime end disk. Its image
is a homotopy avoiding $i$, so the two loops have the same absolute
winding number about $i$. Both curves are sampled independently
of the field as a pair.

Use Theorem~\ref{Conditional Welding} at $L$, retaining the whole
inner configuration. The exterior has measure $M_L$ coupled to
an ordinary interior $U$ by the seam length $p$. Given the exterior,
the second chord has the conformally invariant law above. Apply
Theorem~\ref{Disk welding theorem} to this exterior. Call the
intermediate disk $D$ of weight $w$ and the outermost disk $O$
of weight $W_1$. Order ends as in Lemma~\ref{LCFTthree}, reversing
the chord direction for the two disk records. The lengths of $D$
are $(\ell,p)$ and those of $O$ are $(A,\ell)$, where $A$ is the
ambient boundary length. Consequently the law of $(D,U,O)$ is,
up to a finite positive constant,
\begin{equation}\label{nested-triple}
 \underbrace{M_w(dD)\,\qd_{1,1}(p(D))(dU)}_{\mathcal P_1
                    \text{ at weight }w}\,
       M_{W_1}(dO;\cdot,\ell(D)).
\end{equation}
Indeed at fixed $p,A$ the chordal theorem integrates the new seam
$\ell$ once. Integrating in $p,A$ gives \eqref{nested-triple}.
The original perimeter kernel $\qd_{1,1}(p)$ depends only on the
retained side length. Moreover the second chord, given the first
loop and field, has a law depending only on the conformal type of
the first exterior with its two ends. In its strip chart the law
is independent of the choice of the remaining horizontal translation.
Thus one may cut after projecting the first welding onto its input
pair. No division by a length density occurs.

Consider now the surface inside $\eta_O$ with its original mark $i$
and seam $\eta_I$. Its pieces are $D$ and $U$. On the side of
the first exterior facing $\eta_I$ the second cut preserves length
on each untouched subarc by simultaneous covariance. The sum of
these lengths is exactly $p$ by the fixed-side chordal identity,
so the contacts have zero length there. Each complementary arc is
the free arc of a left component of the second chord. Thus the
portions of $\eta_I$ inside $\eta_O$ correspond exactly to the
open seam intervals of $D$, with the required lengths and order by
Proposition~\ref{seam-match} for the first cut. The restricted
field is locally $H^{-1/8}$ as in Lemma~\ref{seam-comparison}.

To identify this intermediate welding, append to \eqref{nested-triple}
a reference realization drawn from $\mathsf K_1$ at weight $w$
given $(D,U)$. Its exceptional input pairs are still null after
the outer kernel is integrated, by Tonelli. There is no need to
condition $O$ to be a probability at a given length. The comparison
lemma shows that the actual surface inside $\eta_O$ agrees with
this reference surface, including the field on the seam. By the
pinned identity at $w$, forgetting the reference loop leaves
the marked field law proportional to
$\LF_{\mathbb H}^{(\gamma,i),(\beta_{2w+2},0)}$.
The outer kernel in \eqref{nested-triple} depends only on $\ell(D)$,
which is the total boundary length of that surface. Thus it remains
the same when we project out the reference loop. Since $2w+2=W$,
disintegration in this length gives \eqref{nested-pinned}.
\end{proof}

The insertion at the retained point is essential. If one omits
$(\gamma,i)$ from the ambient field while retaining $i$ as the
interior mark, the asserted cut law is false. In the pinned chart
the circular average at radius $e^{-n}$ divided by $n$ tends to
$\gamma$ on the marked disk side. For an independent loop and a
field with only the boundary insertion it tends to zero. Indeed,
conditionally on the chart the centered variance is $n+O(1)$ by
the logarithmic kernel. The smooth coordinate term and the boundary
charge are bounded near the mark. The bulk singularity contributes
$\gamma n+O(1)$ when present. Gaussian tails and Borel--Cantelli
give both limits at each fixed zero mode.

\subsection{Can the field and loop remain independent?}\label{sec:factor-test}
Fix the same $W_1\ge\kappa/2$, $W>2$ and $v_*=\beta_{2W_1+W}$ as in
Proposition~\ref{conj:cond_gen_SLE_bubble}. Put $\beta=\beta_W$.
Consider the specific input obtained by inverse-area erasure,
\begin{equation}\label{erased-input}
 \mathcal P^*(dO,dV)=M_{W_1}(dO)\,
             \qd_{0,1}(\gamma,\beta;p(O))(dV),
\end{equation}
where $p(O)$ is the matched length. Here $O$ is the exterior and $V$ is the interior after erasure.
We ask whether \emph{any} choice of welding kernel for this pair
can give the independent field and loop suggested by the ordinary
case. The answer concerns this particular erased input and the
field charge $v_*$ specified above.

\begin{Prop}[Failure of the product law after erasure]\label{no-product}
For $W>2$ and $W_1\ge\kappa/2$ no probability kernel welding the pairs in
\eqref{erased-input} to rooted Jordan bubbles has a uniformly
embedded law of the form
\begin{equation}\label{eqn:ue in conj fixed root}
 \LF_{\mathbb H}^{(v_*,0)}(d\phi)\,m_0^*(d\eta)
\end{equation}
up to a finite positive factor, with $m_0^*$ a nonzero
$\sigma$-finite loop measure independent of the field. The same
holds for a nonzero $\sigma$-finite product with moving root,
\begin{equation}\label{eqn:ue in conj}
 \LF_{\mathbb H}^{(v_*,p)}(d\phi)\,m_p^*(d\eta)\,dp .
\end{equation}
Here the root is recorded and uniform embedding is as in
Theorem~\ref{Main welding theorem}.
\end{Prop}
\begin{proof}
If $W\ge W_{\rm c}(\kappa)$, integration of a nonnegative test
against the inner kernel in \eqref{erased-input} gives only zero or
infinity by Proposition~\ref{erase-threshold}. Integration over $O$
preserves this property. Applying a welding kernel and Haar averaging
still integrates a nonnegative function of the input pair. A nonzero
$\sigma$-finite target is therefore impossible.

Suppose $2<W<W_{\rm c}(\kappa)$. We test the proposed product
by adding an ordinary area mark inside the loop. On the input side
this produces a weighted average of a nonconstant function of
position. On the proposed output side a field change supported
strictly inside the loop leaves the curve factor unchanged.
We compare the two changes of measure in the same pinned chart.
Write $\theta_\beta=1-\Delta_\beta>0$ and
\[
 R_\beta(\phi)=
 \frac{\int k(z)^{\theta_\beta}\mu_\phi(d^2z)}{\mu_\phi(\mathbb H)},
 \qquad
 \Lambda_\beta=\LF_{\mathbb H}^{(\gamma,i),(\beta,0)}.
\]
First work with the single inner disk. By \eqref{erased-haar},
embedding the erased disk and adding an ordinary area mark $q$
gives $R_\beta(\phi)F_\beta(d\phi)\mu_\phi(d^2q)$. By
\eqref{marked-haar} its density relative to the uniformly embedded
original marked disk is $R_\beta(\phi)/k(q)^{\theta_\beta}$.
This ratio is invariant under re-embedding at the root. Indeed
$k(g(z))=k(z)/a$ and area is transported. In the chart taking the
mark to $i$ the ratio becomes $R_\beta(\varphi)$, where $\varphi$
is the pinned field. Consequently the law on re-marked pinned fields
is
\begin{equation}\label{remark-density}
 R_\beta(\varphi)\,\Lambda_\beta(d\varphi),\qquad
         0<R_\beta(\varphi)<\infty\quad\Lambda_\beta\text{-a.e.}
\end{equation}
For precision, restrict the embedded point to a fixed closed disk
$B\subset\mathbb H$ of positive radius before pinning. For any
starting point $q_0$, the Haar mass of $\{g:g(q_0)\in B\}$ equals
\[
 c_B=\int_B\frac{d^2q}{\Im q\,|q|^2}\in(0,\infty)
\]
by right invariance and transitivity. Both pinned measures acquire
the same factor $c_B$. Finiteness of the density follows from
Proposition~\ref{erase-threshold} and \eqref{marked-haar} before
projection. No infinite Haar factor was cancelled.

To obtain exactly this test from the two inputs, choose a measurable
exterior weight $H(O)$ satisfying
\[
 \int H(O)\,M_{W_1}(dO;\cdot,l)=1
 \quad\text{for Lebesgue-a.e. }l>0.
\]
Take a strictly positive integrable function of $O$ under the
$\sigma$-finite $M_{W_1}$ and divide by its length density at
$p(O)$. This density is finite and positive almost everywhere by
integrability and the zero-mode change to $p(O)$, since
$0<p_0<\infty$ almost surely. Set $H=0$ on the exceptional lengths.
The inner kernels are integrated against $dl$, so these lengths
do not contribute. Starting from the uniformly embedded welding,
weight by $H(O)$, add the point with area in the interior restricted
to $B$, and record the interior field in the chart with root zero
and point $i$. Its law is $c_B$ times \eqref{remark-density}.
Indeed one can first mark the input disk, integrate the restriction
in the Haar coordinate, then integrate $H$ in the exterior kernel.
The pinned interior is the given marked input regardless of the
chosen welding. This also follows directly by Tonelli from
\eqref{erased-input}.

We next compute a necessary translation rule for this law if
\eqref{eqn:ue in conj fixed root} holds. For an interior point $q$,
boundary charge $b_0$ at zero and $f\in C_c^\infty(\mathbb H)$
real, translation $T_f:\phi\mapsto\phi+f$ has image density under
$\LF_{\mathbb H}^{(\gamma,q),(b_0,0)}$ equal to
\begin{equation}\label{interior-cm}
 \exp\{(\phi,f)_\nabla-\gamma f(q)-\tfrac12\|f\|_\nabla^2\}.
\end{equation}
Here $(\phi,f)_\nabla=(\phi,-\Delta f/(2\pi))$.
Indeed write $\bar f$ for the unit semicircle mean. Translate the
centered GFF by $f-\bar f$ and the zero mode by $\bar f$. The
latter contributes $-(\gamma+b_0/2-Q)\bar f$ in the logarithm.
The deterministic field paired with $f$ in the Dirichlet pairing
is $\gamma f(q)-(\gamma+b_0/2-Q)\bar f$ by the Green kernel.
The terms in $\bar f$ thus cancel in the Gaussian translation formula.

Under the proposed product, inserting the point gives the field
factor $\LF_{\mathbb H}^{(\gamma,q),(v_*,0)}(d\phi)\,d^2q$
restricted to $q\in B\cap D_\eta(0)$, by the area insertion
identity. Hold $q,\eta$ fixed. Let $\psi:\mathbb H\to D_\eta(0)$
send $i,0$ to $q,0$. For any real $u\in C_c^\infty(\mathbb H)$
take $f=u\circ\psi^{-1}$ in the interior and zero elsewhere. It
is smooth and supported away from the seam. The normalized chart
is measurable by the chart construction in Section~\ref{sec:matching}.
On the product side we apply the translation at fixed $(q,\eta)$
before projecting. Thus no change of measure for a field-dependent
shift is invoked. Translation leaves the cut exterior and $H(O)$
unchanged, and induces precisely $\varphi\mapsto\varphi+u$.
Conformal invariance of Dirichlet energy and harmonicity of
$\log|\psi'|$ turn \eqref{interior-cm} into
\[
 D_u(\varphi)=\exp\{(\varphi,u)_\nabla-\gamma u(i)
                         -\tfrac12\|u\|_\nabla^2\}.
\]
This expression depends only on the recorded field, hence is also
its image density after projection. For the moving-root identity
translate the root to zero first, use $q-p\in B$, and restrict
$p$ to $[0,1]$. The full Haar measure in these coordinates is
$dp$ times root-preserving right Haar measure. On the input side
the translated and pinned field does not depend on $p$, so the
restriction contributes a factor one. On the product side the
translation density $D_u$ is independent of $p$ and of the loop
once the pinned field is recorded. Integrating over both variables
therefore gives the identical test.

But $D_u$ is already the translation density of $\Lambda_\beta$
by \eqref{interior-cm}. In fact the translated measure of
\eqref{remark-density} is
$R_\beta(\varphi-u)D_u(\varphi)\Lambda_\beta(d\varphi)$.
The product prediction is
$R_\beta(\varphi)D_u(\varphi)\Lambda_\beta(d\varphi)$.
Since $D_u$ is finite and positive and the measures are
$\sigma$-finite, equality forces $R_\beta(\varphi-u)=R_\beta(\varphi)$ almost everywhere
for each fixed $u$. Choose two nonzero nonnegative smooth bumps
in small disjoint disks away from $i$ on which $k^{\theta_\beta}$
has disjoint ranges. For either bump the asserted equality implies
\[
 R_\beta(\varphi)=
 \frac{\int k^{\theta_\beta}(1-e^{-\gamma u})\,d\mu_\varphi}
      {\int (1-e^{-\gamma u})\,d\mu_\varphi}.
\]
The denominators are positive by full support. On the intersection
of the two full-measure sets the right sides have disjoint ranges.
This contradiction proves the claim.
\end{proof}
The test is specific to inverse-area erasure and the indicated
field factor. We next compute the dependence that occurs in the
two-cut construction.

\subsection{Changing the retained point}\label{sec:repin}
A different question concerns the curve alone. If the laws pinned
at different points came from one loop measure by conditioning on
enclosure, their restrictions to a common enclosure event would
be proportional. We compute the actual ratio. The same calculation
will supply a joint law of field and loop after erasure.

Use the weights of Proposition~\ref{conj:cond_gen_SLE_bubble}.
For $x>0$ denote the rooted bubble measure with force $x-2$ at zero
by $m^{[x]}$, normalized to give mass one to $E(i)$, and write
\[
 \lambda_x=1-\Delta_{\beta_{2x+2}}
           =x(x+2)/\kappa-x/2,\qquad
 m^{[x]}(E(q))=k(q)^{\lambda_x}.
\]
Here $E(q)$ means enclosure of $q$ by the loop in question and
$k(q)=\Im q/|q|^2$. For $q\in\mathbb H$ let $P^q$ be the outer
probability of Proposition~\ref{conj:cond_gen_SLE_bubble} with
$i$ replaced by $q$. This is the transport of $P^i$ by the unique
automorphism fixing zero and taking $i$ to $q$. Write $G=D_\eta(0)$
for the interior of the outer loop and let $\psi_q:\mathbb H\to G$
take $(0,i)$ to $(0,q)$. Put
\[
 K_G^q(z)=k(\psi_q^{-1}(z)),\qquad z\in G .
\]
This is a positive harmonic function, equal to one at $q$, with
continuous zero boundary values away from the root. Changing the
normalization gives $K_G^z(t)=K_G^q(t)/K_G^q(z)$, since the chart
change fixes zero. All these operations are measurable by normalized
Riemann mapping, as in Section~\ref{sec:matching}.

\begin{Lemma}[The inner loop given the outer loop]\label{reverse-cut}
In the two-cut probability at $q$, conditionally on $\eta_O=\eta$,
the curve $\psi_q^{-1}(\eta_I)$ has law $m^{[w]}(\cdot\mid E(i))$.
\end{Lemma}
\begin{proof}
By transport it suffices to take $q=i$. In the proof of
Proposition~\ref{conj:cond_gen_SLE_bubble} keep the reference loop.
Write $X$ for the field in the interior chart of the outer loop
and $J=\psi_i^{-1}(\eta_I)$. Recall that
$\Lambda_\beta=\LF_{\mathbb H}^{(\gamma,i),(\beta,0)}$ with
$\beta=\beta_W$. By Lemma~\ref{seam-comparison} the
joint law of $(X,O,J)$ is proportional to
\begin{equation}\label{keep-reference}
 \Lambda_\beta(dX)\,
 M_{W_1}(dO;\cdot,\nu_X(\mathbb R))\,
 m^{[w]}(dJ\mid E(i)).
\end{equation}
Indeed the last factor comes from the pinned theorem at $w$,
and the kernel for $O$ depends only on the free length of the
intermediate disk, now the boundary length of $X$.

We check that the embedded outer loop is determined by $(X,O)$.
First the entire outer seam matches in length. On the intervals
of $\eta_O$ off $\eta_I$ this follows from chordal length welding
\cite[Theorem 2.2 and preceding discussion]{Weldisk}, and the
identification of the free arcs of the intermediate disk with
the boundary of $X$ in the reference cut. On any such open arc
the two interior charts differ there by a map extending across the
real interval by reflection, so the same side measure is used.
The sum of their lengths on either side is $\ell(D)$ in
\eqref{nested-triple}, by the chordal welding and the pinned
free-side identity. Thus the remaining contacts have zero length
on both sides. The order of the arcs and continuity give the
identification at the contacts too.

For two such realizations of the same pair, identify their marked
interiors and exteriors conformally. Both exteriors are single disks.
The maps agree along the seam by the length identification, fixing
its ends in the prime end charts. As in Lemma~\ref{seam-comparison}
they give a homeomorphism of $\mathbb H$ carrying one loop to the
other. In the exterior of the first inner loop the second chord is
locally removable at all its interior points. Indeed on every open
excursion off the sides, localize the Loewner evolution from a
rational time with both force gaps positive, stopping at a gap
$1/n$ or time $n$. The drift is bounded up to the stop. Absolute
continuity with ordinary SLE and \cite[Proposition 3.14]{DMS14}
give local removability on the open segment in the remaining
domain. Countably many such segments cover the interior points
because a collision occurs on a side and the chord is simple.
Thus the comparison map is conformal off the first inner loop.
That loop is locally removable in $\mathbb H$ by the stopped-tail
argument of Lemma~\ref{seam-comparison}. This proves conformality
even at contacts. The automorphism fixes $i$ and zero and so is
the identity. This argument uses only one typical realization for
removability. To see measurable determination, take an equivalent
probability on the original field and curves, disintegrate on the
two normalized records and compare two conditionally independent
samples. The conditional loop law is a point mass almost surely,
which gives the claimed measurable function of the records.

Finally, independence under \eqref{keep-reference} must be transferred
to the curve probability. Restrict to $\operatorname{dist}(i,\eta)>1/n$
and multiply by $\exp[-(\phi,f_n)^2]$ for a smooth test of integral
one supported in $B(i,1/(2n))$. This test and the event are functions
of the two records since the loop and the field inside it are known.
In the ambient product the field integral is a finite positive
constant independent of both curves, by integration of the zero
mode and Gaussian exponential moments. In \eqref{keep-reference}
the last factor remains unchanged. In detail, write $H_n$ for
the distance event. Testing first with $f(\eta)g(J)$ and then
with $f(\eta)$ alone and cancelling the same finite field integral
gives, under the two-curve probability,
\[
 \mathbb E[\mathbf1_{H_n} f(\eta)g(J)]
   =\mathbb E[\mathbf1_{H_n} f(\eta)]
      \int g\,dm^{[w]}(\cdot\mid E(i))
\]
for bounded nonnegative Borel $f,g$. Now $H_n$ increases to a
full event. This proves the conditional law without normalizing
an infinite exterior kernel.
\end{proof}

\begin{Prop}[Change of point and obstruction to conditioning]\label{change-point}
Write $B_q=k(q)^{\lambda_L}P^q$. On $E(q)\cap E(z)$ one has
\begin{equation}\label{point-ratio}
 B_z(d\eta)=K_G^q(z)^{\lambda_w}\,B_q(d\eta).
\end{equation}
For $W>2$ there is no single measure on loops with
$0<m(E(q))<\infty$ and $m(\cdot\mid E(q))=P^q$ for every $q$.
In particular there is no such covariant measure even if only the
conditional at $i$ is prescribed and the others follow by covariance.
\end{Prop}
\begin{proof}
Consider $m^{[L]}$ on the inner loop followed by the chordal
probability kernel. Restricting the \emph{inner} loop to $E(q)$ and
projecting onto the outer one gives $B_q$. Restricting it to
$E(q)\cap E(z)$ in either order gives
\[
 B_q(d\eta)\,p_q^\eta(z)= B_z(d\eta)\,p_z^\eta(q),
\]
where $p_q^\eta(z)$ is the conditional probability of enclosing
$z$ in Lemma~\ref{reverse-cut}. In the fixed chart $\psi_q$ the
two probabilities are the same intersection mass under $m^{[w]}$
divided, respectively, by one and by $k(\psi_q^{-1}z)^{\lambda_w}$.
This follows by covariance of the rooted measure. Hence
\eqref{point-ratio} holds wherever this intersection mass is positive.

To remove that qualification, near each diagonal point $(t,t)$
of $G^2$ the intersection mass is positive. Indeed a loop conditioned
to enclose $i$ contains a ball of positive random radius about $i$,
and $(s,u)\mapsto\psi_s^{-1}(u)$ is continuous by changing a fixed
chart by automorphisms. Along a compact path from $q$ to $z$ in $G$
one may therefore take a finite chain from $q$ to $z$ with rational
intermediate points and positive intersection masses at each step.
There are countably many candidate chains. On the Borel set where
a given chain works, multiply the consecutive measure identities.
The harmonic ratios telescope. Disjointifying the countable cover
proves \eqref{point-ratio} on the whole overlap.

If $m$ existed, put $a_q=m(E(q))/k(q)^{\lambda_L}$. On the
overlap the restrictions of $m$ would be both $a_i B_i$ and
$a_z B_z$. For $P^i$-almost every loop, simultaneously for all
rational $z\in G$,
\[
             K_G^i(z)^{\lambda_w}=a_i/a_z .
\]
Since $\lambda_w>0$, two independent samples have identical
harmonic functions throughout their common interior, by continuity.
Their domains must coincide. Otherwise a path in one from $i$ to
a point outside the other first reaches the other's boundary in
$\mathbb H$, where just one function vanishes. This would make the
outer trace deterministic. Yet given the inner loop its preimage
is a nondegenerate chordal SLE. The trace with its endpoints
determines the driving function by capacity parametrization, and
the Brownian part with variance rate $\kappa>0$ precludes a
deterministic driving function (the force drifts have locally
finite variation). This contradiction proves the claim.
\end{proof}

There is a useful weighted substitute. Enumerate a countable dense
set of points $q_j$ and on loops enclosing $q_j$ as their first
such point set $N=B_{q_j}$ restricted to that piece and $K_G=K_G^{q_j}$.
This defines a $\sigma$-finite measure. For every $q$,
\begin{equation}\label{weighted-pins}
 B_q(d\eta)=\mathbf1_{\{q\in G\}}K_G(q)^{\lambda_w} N(d\eta).
\end{equation}
Changing the enumeration rescales the harmonic function on each
loop and compensates in $N$. The family itself is covariant,
$g_*B_q=g'(0)^{\lambda_L}B_{gq}$ for $g\in\conf(\mathbb H,0)$.
For instance $B_q(d\eta)\,d^2q/(\Im q)^2$ is a covariant infinite
measure on \emph{marked} loops. Its mass is finite over compact
point sets and infinite by integration near zero. Thus a covariant measure on marked loops is available even though
the prescribed family cannot be obtained by ordinary enclosure
conditioning on unmarked loops.

\begin{Prop}[Dependent welding after erasure]\label{dependent-cut}
For $2<W<W_{\rm c}(\kappa)$ and $W_1\ge\kappa/2$ there exists a
welding kernel for \eqref{erased-input}. Its uniform embedding with
root zero is, up to a finite positive factor,
\begin{equation}\label{dependent-law}
 F_{v_*}(d\phi)\,N(d\eta)\,
       \frac{\int_G K_G(z)^{\lambda_w}\mu_\phi(d^2z)}
            {\mu_\phi(G)} .
\end{equation}
The ratio is positive and finite almost everywhere for the product
before weighting. For a moving root translate the formula by $p$
and integrate against $dp$.
\end{Prop}
\begin{proof}
The marked and erased pair marginals are $\sigma$-finite.
For the erased inner disk this follows from
Proposition~\ref{erase-threshold}, and for the marked disk directly
from its pinned field. More explicitly, in each case disintegrate
over perimeter against Lebesgue measure as in
\eqref{nested-pinned}. A countable cover by finite-mass sets gives
a cover with finite kernel masses almost everywhere in length.
Intersect the corresponding product sets for both disks with
bounded length intervals on which both kernel masses are at most
$n$, and exhaust in $n$. This also handles infinite total masses
at fixed perimeter. The exceptional lengths are null in the
pair integral.

Weight the pinned joint law of Proposition~\ref{conj:cond_gen_SLE_bubble}
by the reciprocal interior area and forget the mark in both the
cuts and the decorated output. By the definition of erasure the
new pair marginal is proportional to \eqref{erased-input}. The
seam matching proved in Lemma~\ref{reverse-cut} is preserved.
Disintegrate as in Section~\ref{sec:prob-kernel} to obtain a
probability kernel. In this step the mark given the erased input
need not be an ordinary area sample.

For the uniform embedding keep the point until the last projection.
Exactly as in Proposition~\ref{inter Lemma on SLE tilt}, the field
and Haar factors give $F_{v_*}(d\phi)\mu_\phi(d^2q)$ times
$k(q)^{\lambda_L}$. The transported curve probability is $P^q$.
Apply \eqref{weighted-pins} and Tonelli, then divide by interior
area and integrate out $q$. This proves \eqref{dependent-law}.
The area is positive and finite since $v_*<\gamma$ and $G$ is open,
by the argument following Proposition~\ref{mark-obstruction}.

To check finiteness of the numerator, the embedded output is itself
$\sigma$-finite. Its cuts recover the input pair. Normalize the
ambient chart before averaging by the root and the two trisection
points of its free boundary. Its length is that of the free side
of $O$, finite, diffuse and of full support. These three points
recover the averaging coordinate from the embedded output by
simultaneous covariance. Restricting the pair and this coordinate
to finite-measure sets thus gives a countable finite-mass cover.
An infinite density on a set of positive product measure in
\eqref{dependent-law} is impossible. Positivity follows from full
support inside $G$.
\end{proof}

The ratio in \eqref{dependent-law} is independent of the chosen
normalization of $K_G$ when combined with $N$. It provides another
check on the obstruction for this particular welding. At fixed
loop the ratio cannot be constant in the field. Translating by
two interior bumps as in Proposition~\ref{no-product}, now where
$K_G^{\lambda_w}$ has disjoint ranges, would force the same constant
into both ranges. The translation formula without a bulk charge
follows from \eqref{interior-cm} by dropping the bulk term.
Proposition~\ref{no-product} also applies to alternative kernels.

\subsection{An exterior consisting of beads}\label{sec:thin-extension}
The threshold for the \emph{final} exterior is $W_1=\kappa/2$.
The exterior after the first cut has weight $L=W_1+w$, so it may
still be a single disk when $W_1<\kappa/2$. We must allow both
possibilities when passing from the second set of chords to an
outer loop.

\Needspace{5\baselineskip}
\begin{Prop}[The two cuts with a thin exterior]\label{thin-extension}
Proposition~\ref{conj:cond_gen_SLE_bubble}, Lemma~\ref{reverse-cut}
and Propositions~\ref{no-product}, \ref{change-point}
and \ref{dependent-cut} extend to $0<W_1<\kappa/2$ with the same
restrictions on $W$. If $L<\kappa/2$, perform the second cut
independently in every exterior bead of the first bubble. Keep
the old boundary contacts between these chords in their order.
\end{Prop}
\begin{proof}
We detail the changes since now both sides of a chord can have
additional contacts.

\emph{The curve.} In each exterior component of the first loop
draw the chord with forces $w-2,W_1-2$ as before. For a choice
independent of the field, enumerate the disjoint open ambient
arcs by their first point in a fixed enumeration of the rationals.
Use that point to fix translation in each strip chart. The product
of the chord laws is measurable in the first curve and unchanged
by any other choices of translation, even ones made using the
field. Thus the same product applies in the quantum disk charts.
Each chord is simple \cite[Section 2.7]{Weldisk}. It avoids each fixed open
side point almost surely and its contacts have zero ordinary length
in a half-plane chart. For the latter assertion localize near a
contact while the opposite force gap is bounded below. On bounded
stopped intervals the opposite drift can be removed by Girsanov,
leaving a single force, initially separated or immediate, as in
Lemma~\ref{root-geometry}. The opposite gap is strictly positive
at a positive-time collision since the two force points move
outward. Rational starting times, gap bounds and time horizons
suffice. The single-force contact bound thus applies, including
after mapping back on unvisited open real intervals, where the
map extends by reflection. The possible endpoints of previously
swallowed intervals at a rational start add only finitely many
points on the exposed sides. Dilation invariance in the chart
from zero to infinity then gives avoidance of each fixed open
side point by Tonelli. In particular the new curve avoids the
point at infinity of the ambient half-plane almost surely.

In the bounded ambient chart replace each open excursion of
$\eta_I$ off the ambient boundary by the corresponding chord
with the same ends. Distinct closed exterior beads are disjoint
except possibly at shared ends, by the crosscut description in
Section~\ref{sec:beads}. The diameters tend to zero along distinct
beads by Lemma~\ref{closed-cuts}. Parametrize each replacement on
the old time interval. The resulting map of the circle is continuous
by uniform approximation by finite replacements, and injective
since each chord is simple and meets the old contact set only at
its ends. For a single bead use the two distinct prime ends over
the root as before. Homotopy in the closed prime end disks preserves
winding about each point of the old interior, first for the finite
replacements and then by uniform convergence. Thus the new Jordan
loop encloses that interior.

\emph{Components on the two sides.}
Work first in a single closed prime end disk. A chord may touch
\emph{both} boundary sides, so closing the whole chord along
either side need not give a Jordan curve.
Figure~\ref{fig:two-sided-gaps} illustrates the separation
argument for a single gap.

\begin{figure}[htbp]
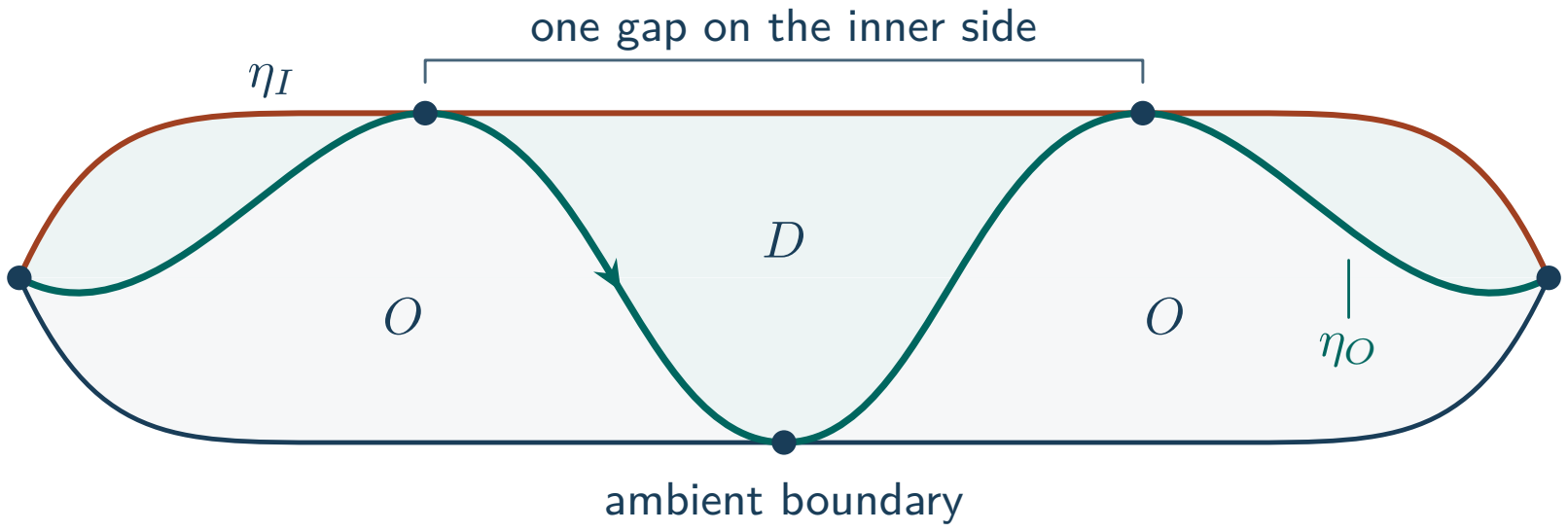

\centering\twosidesfigure
\caption[Contacts on both sides of an exterior bead]{One old
bead in its prime end chart. The new chord runs to the right,
with the intermediate disk $D$ on its left and the exterior $O$
on its right. The bracketed gap on $\eta_I$ and the chord
segment between its ends bound one component of $D$, even
though that segment hits the ambient boundary. Only a few
contacts are shown.}\label{fig:two-sided-gaps}
\end{figure}

Fix one side
and include the ends among its contacts. Contacts on this side
are visited in order, by the alternating-endpoints argument in
Section~\ref{sec:beads}. For each complementary interval on the
side, its closure and the chord segment between its ends form a
Jordan curve, even if that segment visits the opposite side.
Its interior lies in the disk. Earlier and later parts of the
chord, when present, start or end outside the Jordan region and
cannot enter it without meeting the segment or the untouched
interval. Thus the interior is a component, on the side specified
by the orientation of the chord.

These components exhaust the complement in the open disk. From
any point there take a path to infinity in the plane avoiding the
compact simple chord, possible by the planar Sch\"onflies theorem
for arcs. Its first exit from the disk is on an untouched interval,
whose inner collar belongs to the component just described.

The right components abut open ambient arcs and so are outside
$\eta_O$. The left ones abut open subarcs of $\eta_I$ disjoint
from $\eta_O$, hence lie inside by the winding argument. Old
residual contacts belong to both loops on the ambient boundary.
Thus no open components join across them. In particular the
open arcs of $\eta_I$ inside $\eta_O$ are exactly the left gaps,
and the excursions of $\eta_O$ off the ambient boundary are
exactly the chord sides of the right components.

\emph{Both length records.}
On each old side the untouched intervals inherit their lengths
by reflection in the two boundary charts and simultaneous
covariance. By the fixed-side chordal identity their sums are the
old seam length on the left and the old ambient length on the
right. Subtraction from each finite total shows that the omitted
contacts have zero mass, without any independence assumption on
these sets. This gives the ordered matching for the inner cut.
Thus \eqref{nested-triple} and the comparison at $w$ apply.

To match the outer seam, pull lengths back to the parameter
circle of $\eta_O$ based at the root. In each old bead the
chord carries the same measure from $D$ and $O$ by decorated
length welding (Theorem~\ref{Disk welding theorem}). Sum these
measures over old beads, giving the old residual set mass zero.
The resulting measure has mass $\ell(D)$. On each open arc off
$\eta_I$ it agrees with length from $X$ by the identification
with the reference cut at $w$. Indeed these arcs are the free
arcs of $D$ and the change between the two charts extends across
their preimages by reflection. They carry all of $\ell(D)$,
which is also the perimeter of $X$. Thus the measures agree on
the entire circle. In particular a right bead of seam length
$s$ starts in the $X$ coordinate at the sum of the seam lengths
of all preceding right beads and ends at that sum plus $s$.
Diffuseness and full support give the endpoint identifications
even at accumulation points.

In reconstructing the embedded outer loop in Lemma~\ref{reverse-cut}
identify each right bead separately. The complement of the open
seam intervals just identified is precisely the set mapped to
the ambient boundary. Hence the homeomorphism argument on open
domains in Lemma~\ref{seam-comparison} applies. Off $\eta_I$ there is only
one chord locally at an interior point of the outer loop. Remove
these open chord parts first and then $\eta_I$ as before. The
automorphism fixes the root by continuity along the marked
interior. This proves \eqref{keep-reference} and the same reverse
conditional law.

\emph{Change of point and erasure.} The construction is covariant
since fixed boundary poles are avoided. It is nondegenerate
conditionally on the first loop by considering any one bead.
The overlap proof of \eqref{point-ratio} now applies unchanged.
For \eqref{dependent-law} the ambient free length and its
trisections come from the concatenated free arcs of the original
exterior, whose lengths are preserved. Finally in the independent
product test the density used to define $H(O)$ is finite and
positive almost everywhere by \eqref{scale-disk} on the matched
side, also for a thin exterior. The proof uses no other
single-bead assumption.
\end{proof}

\paragraph{A geometric check of the product obstruction.}
For $2<W<W_{\rm c}(\kappa)$ there is another argument for kernels
with the open seam intervals specified in Lemma~\ref{seam-comparison}.
The proof of Proposition~\ref{no-product} above does not need this
extra hypothesis. Suppose such a kernel gives the proposed product.
Compare it with \eqref{dependent-law} by coupling
the two kernels over their common $\sigma$-finite pair measure.
The seam sampled from \eqref{dependent-law} is locally removable in the open half-plane
by the proof of Lemma~\ref{reverse-cut}, and has local dimension
at most $1+\kappa/8$ by the same stops. In passing from the marked
construction to this law we only reweight, forget a mark and
change charts. Both ambient fields are locally $H^{-1/8}$,
for the proposed product by its field marginal in the sense of
measure class. These invariant almost sure properties descend
through Haar averaging by restricting to a finite positive set of
group coordinates. For each coupled sample identify interiors
by the root and two boundary trisections, and identify the
corresponding exterior beads by their marked records. As above
the matched lengths give a homeomorphism conformal off the first
seam, hence everywhere by removability. Lemma~\ref{seam-comparison}'s
support argument rules out any field difference there. Thus both
outputs agree modulo root-preserving automorphisms. Their uniform
embeddings agree, contradicting the nonconstant field density in
\eqref{dependent-law}. Indeed equality with a product would force
the ratio there to be a function of the loop alone, by uniqueness
of densities after testing the field on a set of finite positive
$F_{v_*}$ mass. For a moving root restrict to a finite interval
of root locations and translate to zero. This gives the same
contradiction to a field-independent loop factor.

\AddToHookNext{env/Rem/before}{\Needspace{14\baselineskip}}
\newcommand{\startcorrelationsection}{\Needspace{25\baselineskip}}
\section{Conformal radius and bulk-boundary correlations}\label{sec:computation of conformal radius}
The radius ratio
$R=\mathrm{Rad}(D_\eta(0),i)/2=|\psi_\eta'(i)|$ lies in $(0,1]$.
We compute its moments by two routes. For ordinary SLE, the
random variable $-\log R$ is an exit time for a one-dimensional
diffusion. For a thin exterior, the cut identity converts the
moment into an integral over the ratio of two quantum lengths.
In both calculations we determine the range of finiteness before
using the formula outside the range of the initial transform.

\subsection{Conformal radius}
\subsubsection{An independent computation for ordinary SLE}
\begin{proof}[Proof of Proposition~\ref{main prop: conformal radius}]
We work directly with chordal SLE, for every $0<\kappa<4$.
Let $R=|\psi_\eta'(i)|$ be the ratio of the conformal radii after and
before cutting. First compute $\mathbb E[R^\xi]$ for $\xi\ge0$.
The map $z\mapsto(z-r)/z$ takes the approximating endpoints to $0,\infty$
and $i$ to $1+ir$. The free interval becomes the negative real ray.
Ratios of conformal radii are invariant under this change of coordinates.

For chordal SLE from zero to infinity set
$Z_t=g_t(1+ir)-\sqrt\kappa B_t$ with $\partial_t g_t=2/Z_t$ at the
marked point. Use the clock
\[
 u=-\log\frac{\Im Z_t}{r|g_t'(1+ir)|},
 \qquad du=\frac{4(\Im Z_t)^2}{|Z_t|^4}\,dt .
\]
It\^o's formula for $\Im\log Z_t$ gives the angle diffusion
\[
 d\theta_u=\frac{\sqrt\kappa}{2}\,d\widetilde B_u+
 \frac{\kappa-4}{4}\cot\theta_u\,du .
\]
The terminal time $\tau$ is minus the log radius ratio by kernel convergence.
The original point lies off the simple trace almost surely, so its final
radius is positive. The terminal angle is $\pi$ on enclosure and zero
otherwise. Indeed $\theta/\pi$ is the harmonic measure of the negative
real side including the left bank of the growing slit. As the simple
chord tends to infinity, exit from the final component through the other
bank or the other real ray has probability zero. For a pathwise
justification, stop an independent Brownian motion on the slit, the real
line or a large semicircle. After the chord's last exit from that
semicircle its two banks inside are fixed. The probability of exiting
through the semicircle is bounded by the probability of reaching it
before the real line, which tends to zero as the radius grows. The
tip and the starting point have zero hitting probability. Thus $\tau$ is the endpoint
hitting time in this clock.

\smallskip\noindent\emph{Enclosure probability.}
First set the discount $\xi$ to zero. The scale
density of the diffusion is $\sin^{h-1}\theta$, $h=8/\kappa-1$.
Integrating it and stopping at the endpoints gives
\[
 P_r(E_r)=\frac{\int_0^{\arctan r}\sin^{h-1}t\,dt}
                 {\int_0^\pi\sin^{h-1}t\,dt},\qquad
 m_0(E(i))=\frac{\Gamma((h+1)/2)}{h\sqrt\pi\,\Gamma(h/2)} .
\]
Here $\lambda=h$ in Corollary~\ref{conditional convergence lemma}
at $W=2$. In particular the mass is $1/4$ at $\kappa=8/3$ in the
endpoint-separation convention.

\smallskip\noindent\emph{The Laplace transform.}
Put $x=(1-\cos\theta)/2$, $c=3/2-4/\kappa$ and choose $a,b$ with
$a+b=2c-1$ and $ab=8\xi/\kappa$. The exit at $\pi$ corresponds to
$x=1$. In the $x$ coordinate the generator is
\[
 \mathcal L=\frac{\kappa}{8}
 \left(x(1-x)\frac{d^2}{dx^2}+c(1-2x)\frac{d}{dx}\right).
\]
Thus $(\mathcal L-\xi)F=0$ with unit payoff at the enclosing
endpoint gives
\[
 x(1-x)F''+c(1-2x)F'-abF=0,\qquad F(0)=0,\quad F(1)=1 .
\]
Writing $H_\xi(x)={}_2F_1(1+a-c,1+b-c;2-c;x)$, its solution is
$x^{1-c}H_\xi(x)/H_\xi(1)$. Substitution verifies the equation. Gauss's summation formula
(\href{https://dlmf.nist.gov/15.4.E20}{NIST DLMF, Eq.~15.4.20}) gives
\[
 H_\xi(1)=\frac{\Gamma(2-c)\Gamma(1-c)}
 {\Gamma(1-a)\Gamma(1-b)} .
\]
Here $1-c>0$ and $a+b=2-8/\kappa<0$. For $\xi\ge0$ the roots
are nonpositive reals or conjugates with negative real part. Thus the
denominator is finite and $H_\xi(1)$ is strictly positive. The solution is bounded and represents
$\mathbb E_x[e^{-\xi\tau}\mathbf1_{\{x_\tau=1\}}]$ by stopping first
on $[\epsilon,1-\epsilon]$ and using bounded convergence.
Divide by the solution at $\xi=0$ to condition on enclosure.
As $r\downarrow0$, the initial value of $x$ tends to zero.
The common factor $x^{1-c}$ cancels and $H_\xi(0)=H_0(0)=1$.
By Corollary~\ref{conditional convergence lemma} and kernel
convergence of the enclosing Jordan domains the conditional radius
ratios converge in law. For $\xi\ge0$ their $\xi$th powers are
bounded by one. It follows that
\[
 \mathbb E[R^\xi]=
 \frac{\Gamma(1-a)\Gamma(1-b)}{\Gamma(8/\kappa-1)} .
\]

\smallskip\noindent\emph{The first divergent moment.}
The transform also determines the negative moments. Recall that
$h=8/\kappa-1$.
Since $(1-a)+(1-b)=1+h$ and $(1-a)(1-b)=h+8\xi/\kappa$,
the exponential factors cancel in the reciprocal gamma products
(\href{https://dlmf.nist.gov/5.8.E2}{NIST DLMF, Eq.~5.8.2}), giving
\[
 \mathbb E[R^\xi]=\prod_{n=0}^\infty
 \left(1+\frac{\xi}{\omega_n}\right)^{-1},\qquad
 \omega_n=\frac{\kappa}{8}(n+1)(n+h).
\]
By uniqueness of Laplace transforms, $-\log R$ is distributed as the
sum of independent exponentials of rates $\omega_n$. The sum has finite
mean since $\sum_n1/\omega_n<\infty$. Monotone convergence gives the
same product for $-\omega_0<\xi<0$ and divergence for $\xi\le-\omega_0$
already follows from the first summand. For $-\omega_0<\xi<0$ both gamma
arguments are positive, so the same product gives the gamma ratio. For $\xi=2\Delta_\alpha-2$ take
$a=2-2\alpha/\gamma$ and $b=2\alpha/\gamma-8/\kappa$.
The two Gamma arguments are $2\alpha/\gamma-1$ and
$8/\kappa+1-2\alpha/\gamma$. Reflection $\alpha\mapsto 2Q-\alpha$
interchanges them, as required by $\Delta_{2Q-\alpha}=\Delta_\alpha$.
They are both positive exactly when
$2\Delta_\alpha-2>-\omega_0=\kappa/8-1$, which gives the stated
open interval and divergence at both endpoints.
\end{proof}

\subsubsection{Thin exterior disks}\label{subsubsec: general weight CR}
We give a fixed-perimeter version of the Mellin calculation. It separates
the normalization at $\alpha=\gamma$ from the convergence domain of a
Laplace integral. Put $0<W<\kappa/2$, $v=\gamma-2W/\gamma$,
$\delta=1-2W/\kappa=v/\gamma$, $q_\alpha=2(\alpha-Q)/\gamma$.
Define the following length coefficient for $b\in\{\gamma,v\}$ by
\[
 B_b(\alpha)=\frac{2}{\gamma}2^{-\alpha^2/2}
 \mathbb E\!\left[\nu_{h_0}(\mathbb R)^{-q_\alpha-b/\gamma}\right],
 \quad h_0=h-2Q\log|\cdot|_++\alpha G_{\mathbb H}(\cdot,i)
                 +(b/2)G_{\mathbb H}(\cdot,0).
\]
Thus the length density is $B_b(\alpha)l^{q_\alpha+b/\gamma-1}dl$.
Compare the centered chaos moment in \cite[Definition 1.5, (1.16)]{RZ22},
where the boundary insertion is at infinity. The exponent there
is $2(Q-\alpha-b/2)/\gamma$, exactly our $s_b$ below.
Here the density follows directly by integrating the zero mode. If $s_b=-q_\alpha-b/\gamma>0$, the moment
estimates of Section~\ref{sec: curve law} require
$s_b<\min(4/\kappa,2(Q-b)/\gamma)$. For $s_b\le0$ all moments needed
are available. In particular $B_b(\alpha)$ is finite and strictly
positive for $\alpha>\max(b/2,(\gamma-b)/2)$.

Let $M=\mathcal M_{0,2}^{\disk}(W)$, with matched length $L_W$ and
free length $R_W$. By scaling,
\[
 M(R_W\in dr,L_W/R_W\in dp)=r^{\delta-1}\,dr\,H_W(dp).
\]
Thus $p$ in this subsection is the ratio of the two lengths.
The measure $H_W$ is the seam-length image of the unit free-length shape law
in \eqref{scale-disk}. It is finite by the one-side length law
\cite[Lemma 2.18]{Weldisk}, or directly by the Laplace bound in
Corollary~\ref{side-sums} and \eqref{scale-disk}. Write $J_W(q)=\int p^q H_W(dp)$.

\begin{Prop}[Thin exterior disks]\label{conformal radius: general case}
Let $0<W<\kappa/2$ and $\rho=W-2$. Under the rooted
$\sle_\kappa(\rho)$ bubble law conditioned to surround $i$, for
$\gamma/2<\alpha<Q+2/\gamma$ we have
\begin{align}
 \mathcal N_W(\alpha)&=\frac{B_\gamma(\alpha)}{B_v(\alpha)}J_W(q_\alpha),
 \label{formula of C(alpha, W)}\\
 \mathbb E[|\psi_\eta'(i)|^{2\Delta_\alpha-2}]
 &=\frac{\mathcal N_W(\alpha)}{\mathcal N_W(\gamma)} .
 \label{def:renormalized CR}
\end{align}
The expectation in \eqref{def:renormalized CR} is infinite for the
remaining real values of $\alpha$. For $-\delta<q<1$,
\begin{equation}\label{thin-transform}
 J_W(q)=
 \frac{\gamma}{v\,\Gamma(1-q)\Gamma(\delta+q)}
 \int_0^\infty t^{-q}\partial_t \mathcal R(\beta_W;t,1)\,dt,
\end{equation}
where $\mathcal R$ is the boundary reflection coefficient in
\cite[(3.3)]{InteofSLE}. The fixed-perimeter definition at $q_\gamma$
applies even when the last integral diverges.
\end{Prop}
\begin{proof}
\emph{Symmetry at fixed length.}
For $\alpha>\gamma/2$, taking masses in \eqref{general welding equation}
gives an identity of nonnegative integrals,
\begin{equation}\label{mass-check}
 B_v(\alpha)\mathbb E[R^{2\Delta_\alpha-2}]
   = C_W B_\gamma(\alpha)J_W(q_\alpha),\qquad R=|\psi_\eta'(i)|.
\end{equation}
At $\alpha=\gamma$ this gives $\mathcal N_W(\gamma)=1/C_W$, since the radius
exponent is zero. To control the other moments we use two symmetries.

First, exchange the ends of the disk as in the proof of
Lemma~\ref{LCFTthree}. The map
$(r,p)\mapsto(rp,1/p)$ preserves $r^{\delta-1}dr\,H_W(dp)$.
Testing on the new scale in $[1,2]$ and then integrating out $r$ gives
\[
 \int f(p)\,H_W(dp)=\int p^{-\delta} f(1/p)\,H_W(dp),
 \qquad J_W(q)=J_W(-\delta-q).
\]
Consequently $J_W$ is finite on $[-\delta,0]$ by H\"older's inequality
and finiteness of $H_W$.

Second, let $0\le q<4/\kappa$ and $\alpha_\pm=Q\pm\gamma q/2$.
The two charges exceed $\gamma/2$ and have the same conformal dimension.
All four length coefficients are finite and strictly positive. Apply
\eqref{mass-check} twice, then use $J_W(-q)=J_W(q-\delta)$ to obtain
\begin{equation}\label{thin-recurrence}
 J_W(q)=
 \frac{B_\gamma(\alpha_-)B_v(\alpha_+)}
      {B_v(\alpha_-)B_\gamma(\alpha_+)}\,J_W(q-\delta).
\end{equation}
Only the finite positive coefficients have been divided out.
For $0<q<4/\kappa$ put $m=\lceil q/\delta\rceil$.
Successive uses of \eqref{thin-recurrence} express $J_W(q)$ as a
product of $m$ finite positive ratios times $J_W(q-m\delta)$.
The last argument belongs to $(-\delta,0]$, where the moment is
finite. End exchange extends finiteness to
$-4/\kappa-\delta<q<4/\kappa$. In particular this covers
$-4/\kappa<q_\alpha<4/\kappa$, the range corresponding to the
stated interval of charges. Dividing \eqref{mass-check} by its
normalization at $\gamma$ now proves \eqref{def:renormalized CR}.

\smallskip\noindent
\emph{The endpoint.}
At $\alpha=\gamma/2$ the same mass identity holds by Tonelli.
Here $B_v$ is finite, whereas $B_\gamma$ contains the moment of order
$s=4/\kappa-1>0$ of the boundary length. To see divergence, take
$I=[1/4,1/2]$ and $0<r<1$. On $I$ the covariance of $h(r\,\cdot)$
differs from that of $h$ by the constant $2\log(1/r)$, so the two
boundary chaoses differ in law by the usual scale factor and an
independent constant Gaussian. The bulk potential is uniformly bounded
on $rI$ and the boundary charge contributes $r^{-\kappa/2}$ to length.
It follows that
\[
 \mathbb E[\nu_{h_0}(rI)^s]\ \asymp\
 r^{s(1+\kappa/4-\kappa/2)-\kappa s^2/4}
 \mathbb E[\nu_h(I)^s]=\mathbb E[\nu_h(I)^s]\in(0,\infty).
\]
If the total $s$-moment were finite, dominated convergence on shrinking
dyadic intervals would force the left side to tend to zero.
Since $J_W(-4/\kappa)>0$, \eqref{mass-check} gives divergence at
$2\Delta_{\gamma/2}-2=\kappa/8-1$. The other cases follow from
$0<R\le1$ and the symmetry $\alpha\mapsto2Q-\alpha$.

\smallskip\noindent
\emph{Laplace representation.}
By \cite[Proposition 3.6]{InteofSLE} and end exchange,
\[
 M[e^{-t L_W-R_W}]=-(\gamma/v)\mathcal R(\beta_W;t,1).
\]
Indeed $2(Q-\beta_W)=-v$. Our ordered kernel records the seam second,
whereas this transform puts its Laplace variable first. Differentiation
at $t>0$ is justified by domination at $t/2$ and cancels the minus sign.
For $-\delta<q<1$, Tonelli gives
\begin{align*}
 \frac{\gamma}{v}\int_0^\infty t^{-q}\partial_t\mathcal R(\beta_W;t,1)\,dt
 &=\Gamma(1-q)M[L_W^q e^{-R_W}]\\
 &=\Gamma(1-q)\Gamma(\delta+q)J_W(q).
\end{align*}
The last expression is finite by the first part, since $1<4/\kappa$.
For $q\ge1$ the inner $t$-integral diverges at zero and for $q\le-\delta$
the scale integral diverges at zero. This proves \eqref{thin-transform}
and explains its narrower domain.
\end{proof}

\begin{Rem}
For comparison with \cite[(4.13)]{ARSZ23}, we have
$\beta_W=Q+v/2$ and $q_\gamma=1-4/\kappa$. The integral used
for normalization at $\alpha=\gamma$ converges as an ordinary
integral precisely when $\delta+q_\gamma=2(\kappa-2-W)/\kappa>0$.
At $W=\kappa-2>0$, for example, the scale integral diverges
logarithmically, yet $J_W(q_\gamma)=J_W(-\delta)=J_W(0)$.
In general, reflect a negative argument by end
exchange if it is below $-\delta$, apply \eqref{thin-recurrence} until
the argument is in $[-\delta,0]$, and use $J_W(-\delta)=J_W(0)$
at the left endpoint. The remaining evaluation uses
\eqref{thin-transform} inside its convergence interval.
The Mellin transform is holomorphic on the open strip
$-4/\kappa-\delta<\Re q<4/\kappa$ by domination between neighboring
real moments. The radius moment itself is holomorphic on
$\gamma/2<\Re\alpha<Q+2/\gamma$. Indeed for $\alpha=x+iy$,
\[
 \Re(2\Delta_\alpha-2)=2\Delta_x-2+y^2/2.
\]
On each compact subset choose $\xi>\kappa/8-1$ strictly below
this real part. Then $R^\xi$ dominates the integrand and, up to
constants, all fixed derivatives since $R^\varepsilon|\log R|^j$
is bounded for $\varepsilon>0$. The same proof works for ordinary
SLE by Proposition~\ref{main prop: conformal radius}.
\end{Rem}

\providecommand{\startcorrelationsection}{}
\startcorrelationsection
\subsection{Bulk-boundary correlations}
\begin{proof}[Proof of Proposition~\ref{Prop:bulk-boundary}]
Since $\gamma/2<\alpha<Q$, the area at fixed perimeter $l$ of the
one-bulk disk has inverse gamma law of shape $a$ and scale
$l^2/(4\sin(\pi\kappa/4))$ by scaling the unit-length law
of \cite[Theorem 1.2]{FZZ}.
Adding a length mark preserves this normalized area law at fixed
perimeter. As in \eqref{eq:ordinary-marked-field}, moving the mark
from $x$ to zero gives $(1+x^2)^{-1}dx$, also for charge $\alpha$
since the derivative at $i$ has modulus one. Integration gives
$\pi$, whereas forgetting a length mark multiplies by $l$. Both
are fixed scalars at perimeter $l$. With fixed-length mass
$B_\gamma(\alpha)l^{-a}$, the inverse gamma density and the
substitution $u=(k_\mu l/2)e^t$ give
\begin{align*}
 \qd_{1,1}(\alpha,\gamma;l)[e^{-\mu A_{\rm in}}]
 &=\frac{B_\gamma(\alpha)l^{-a}}{\Gamma(a)}
 \int_0^\infty u^{a-1}e^{-u-(k_\mu l)^2/(4u)}\,du\\
 &=\frac{2B_\gamma(\alpha)}{\Gamma(a)}(k_\mu/2)^a K_a(k_\mu l).
\end{align*}
Apply the unrestricted form of
Theorem~\ref{welding of generalized weight} with test
$\exp\{-\mu(A_{\rm in}+A_W)-\mu_\partial R_W\}$.
To see why area adds across the cut, condition on the independent
curve. Almost surely the trace has zero Lebesgue area and hence
zero field area, by localization away from the insertions and the
first moment of chaos. The correlation is finite since the boundary exponential alone
gives $B_v(\alpha)\int_0^\infty e^{-\mu_\partial l}
l^{q_\alpha+\delta-1}dl<\infty$ in this range. The left side is
$G_{\mu,\mu_\partial}(\alpha,v)\mathbb E[|\psi_\eta'(i)|^{2\Delta_\alpha-2}]$.
On the right insert the last display at $l=L_W$.
Dividing by the radius moment and using \eqref{mass-check} gives
\[
 \frac{C_W}{\mathbb E[R^{2\Delta_\alpha-2}]}
   =\frac{B_v(\alpha)}{B_\gamma(\alpha)J_W(q_\alpha)}
   =\frac{1}{\mathcal N_W(\alpha)} .
\]
Since $q_\alpha=-a$, the factor $B_\gamma(\alpha)$ in the
interior integral cancels. This proves
\eqref{eqn:two-pointed corr with joint law of weight W disk}.
\end{proof}

\chpt{COALESCENCE, NESTED BUBBLES AND A DISCRETE LIMIT}\label{chpt:open problems and future research}
We first ask which bubble laws arise by letting two endpoints
coalesce in the presence of a second force point. A second way to
obtain more than one interface is to weld disks successively.
Finally we return to a single bubble and study the analogous gluing
of two quadrangulations. In the discrete model the choice of root
determines the counting weight of the seam.
\section{A generalized bubble in the half-plane}
\def\ThesisRevision{1}
Two procedures might seem to define the same generalized bubble.
One keeps an interior point and draws a second interface around
the first. The other adds an inner force to a chord and lets its
endpoints coalesce. We compare their laws.

The first procedure gives the pinned probability of
Proposition~\ref{conj:cond_gen_SLE_bubble}. Its dependence on the
point is quantified by \eqref{point-ratio}, which rules out
ordinary conditioning of a single covariant loop measure.
If we erase the point on the surface side, the geometry is still
that of Figure~\ref{fig:Conj_gen_weight}. For the erased input
\eqref{erased-input}, Proposition~\ref{no-product} rules out the
independent product. The corresponding joint law in the
$\sigma$-finite range is \eqref{dependent-law}.

\begin{figure}[htbp]
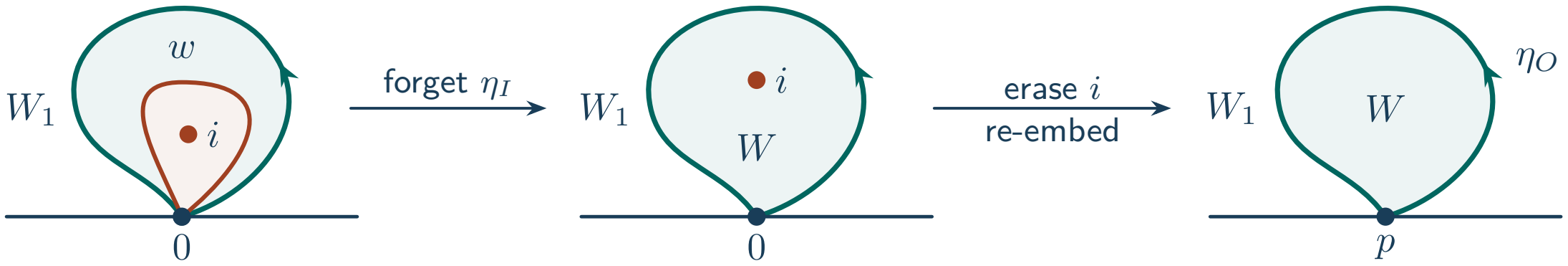

\centering
\erasedfigure
\caption[Forgetting the inner loop and erasing the mark]{The
picture shows $w,W_1\ge\kappa/2$. Forget $\eta_I$ to leave a
marked interior of weight $W=2+2w$. Weight by the reciprocal
quantum area inside $\eta_O$ and forget $i$. For
$2<W<W_{\rm c}(\kappa)$ the moving-root law is
\eqref{dependent-law} translated by $p$ and integrated against $dp$.}
\label{fig:Conj_gen_weight}
\end{figure}

For the second procedure let $x$ be the exterior weight and
$u$ the force on the short arc. We orient the chord from $0$ to
$\epsilon>0$. Thus the short boundary interval
is on its right. Write $\mathsf P^{x,u}_\epsilon$ for the chordal
$\sle_\kappa(x-2;u)$ probability with immediate force points.
Let $m_x^{\rm out}$ denote the reflected version, by
$z\mapsto-\bar z$, of the rooted bubble measure with force $x-2$
in Theorem~\ref{Thm on weak limit}. Reflection and translation
put the outer force on the left. Use
$R(\xi)=\max_{z\in\xi}|z|$ and $\lambda_x=x(x+2)/\kappa-x/2$.

\begin{Prop}[Coalescence with a nonnegative inner force]\label{collapse}
For $x>0$, $u\ge0$ there is a finite positive constant $C(x,u)$
such that for every $s>0$, on $\{R>s\}$,
\[
 \epsilon^{-\lambda_x}\mathsf P^{x,u}_\epsilon
     \ \xrightarrow{\ w\ }\ C(x,u)\,m_x^{\rm out}
      \qquad(\epsilon\downarrow0)
\]
as finite measures in the curve topology of \eqref{metric on curve}.
For the opposite orientation reflect and exchange the two forces.
\end{Prop}
\begin{proof}
We increase $u$ in increments of at most two. An auxiliary
curve supplies a random domain in which the chord has the
previous force. The essential estimate is the integrability of
the random change of endpoint separation in this domain.

We use the following coupling for three positive weights $(a,b,c)$.
The left and right curves have respective laws
\[
 \sle_\kappa(a-2;b+c-2),\qquad
 \sle_\kappa(a+b-2;c-2).
\]
They are ordered, and if $a+b\ge\kappa/2$ the left curve given
the right one is $\sle_\kappa(a-2;b-2)$ in its single left domain.
This is \cite[Theorem 1.5 and Figure 1.20]{MSinteract}.
Indeed in the half-plane from zero to infinity use initial boundary
values $-\lambda_{\rm IG}(a+b-1)$ and $\lambda_{\rm IG}(c-1)$
for the right flow line, where $\lambda_{\rm IG}=\pi/\sqrt\kappa$.
Increase the field for the left line by $b\lambda_{\rm IG}$.
The conditional right-side weight of the left line is then $b-2$.
We also use the ordering alone without the bound on $a+b$.

The case $u=0$ follows from Theorem~\ref{Thm on weak limit} by
reflection and translation. Suppose the result holds at $u$ and
fix $0<d\le2$. At separation one use $(a,b,c)=(x,2+u,d)$.
The desired chord for $u+d$ is the left curve. Its auxiliary right
curve $\xi$ has forces $(x+u;d-2)$ and avoids the open outer side.
Crucially,
\begin{equation}\label{inner-tail}
                    \mathbb E[R(\xi)^{\lambda_x}]<\infty .
\end{equation}
For $d<2$ use the coupling again with weights
$(x+u+d,2-d,d)$. Now $\xi$ is the right curve and the left one
has only the outer force $x+u+d-2$. Hence $R(\xi)$ is bounded by
the radius of that left curve, since $\xi$ stays in the closed
region between it and $[0,1]$. For $d=2$ this single-force law
is already the law of $\xi$. By scaling and the one-force limit
its radius tail is $O(t^{-\lambda_{x+u+d}})$ at infinity.
The exponent is strictly larger than $\lambda_x$, proving
\eqref{inner-tail}.

Write $R=R(\xi)\ge1$. The left domain $\Omega$ has boundary $\xi$
and the two exterior rays, a Jordan curve on the sphere, even if
$\xi$ hits the short interval. Let $g:\Omega\to\mathbb H$ have
hydrodynamic normalization $g(z)=z+O(1/z)$ and write
$A=g(0)$, $B=g(1)$, $D=B-A>0$. There is a universal $C$ with
\[
             |A|+|B|+\sup_{\overline\Omega}|g(z)-z|\le CR
\]
where the supremum omits infinity. In fact reflection makes $g$
univalent outside the radius-$R$ disk. The area theorem for the
exterior Laurent series after scaling by $R$, followed by
Cauchy--Schwarz, bounds $|g(z)-z|$ by $CR$ on $|z|\ge2R$.
The bounded part maps inside the image semicircle closed by a
real segment, so the bound holds there as well.

At separation $\epsilon$, condition on the scaled auxiliary curve
$\epsilon\xi$. In the chart $\epsilon g(\cdot/\epsilon)$ the left
chord is a translate by $\epsilon A$ of $\mathsf P^{x,u}_{\epsilon D}$.
Undoing the chart and translation moves the parametrized curve by
at most $C\epsilon R$ uniformly. For fixed $\xi$ the induction
hypothesis therefore gives the asserted restricted limit with
constant $C(x,u)D^{\lambda_x}$. One can first restrict the chart
curve to radius $>s/2$ and then use that the limiting radius has
no atom at $s$ by scaling.

For domination the induction hypothesis at radius one and scaling
give
$\mathsf P^{x,u}_t(R>s/2)\le C_s t^{\lambda_x}$ for every $t>0$,
using the probability bound for large $t$. When $C\epsilon R<s/2$
this bounds the rescaled conditional mass by $C_s D^{\lambda_x}$.
Otherwise $\epsilon^{-\lambda_x}\le C_s R^{\lambda_x}$.
Thus \eqref{inner-tail} permits integration against bounded
continuous tests. We obtain
$C(x,u+d)=C(x,u)\mathbb E[D^{\lambda_x}]\in(0,\infty)$.
More explicitly, for a target $u_*>0$ take
$m=\lceil u_*/2\rceil$ and apply the step $m$ times with
$d=u_*/m$, starting with $C(x,0)=1$.
\end{proof}

Closing the chord by its short interval and conditioning on
enclosing $i$ also gives the conditional one-force bubble (compare
the traces with a common orientation), by
the winding argument of Corollary~\ref{conditional convergence lemma}.
In particular $x=W_1$ and $u=W-2$ do not produce the new pinned
law when $W>2$. Otherwise transport of the two pinned laws at $i$
would give equality at every point, contradicting
Proposition~\ref{change-point}. The proof does not treat a negative
inner force.

\ifdefined\ThesisRevision
\section{Nested bubbles in the half-plane}
\else
\subsection{Nested bubbles in the half-plane}
\fi
We now retain two interfaces, as in Figure~\ref{fig:Conj_multi_bubble}.
The disk inside the first loop has perimeter $\ell$. The next
layer has inner and outer lengths $\ell,r$, and the remaining
exterior has matched length $r$. In this order the input measure is
\begin{equation}\label{eqn:weld three disks}
	\int_0^\infty \int_0^\infty \qd_{0,1}(\gamma,\beta_W;\ell)\times \mathcal M^{\disk}_{0,2}(W_1;\ell,r)\times\mathcal M^{\disk}_{0,2}(W_2;r,\cdot)\,dr\,d\ell
\end{equation}
for $2\le W<W_{\rm c}(\kappa)$ and $W_1,W_2>0$.
Here each layer lists lengths from the inside out. Relative to
\eqref{qs:conditionalwelding} we have reversed the two ends of the
exterior disks, using the symmetry in Lemma~\ref{LCFTthree}.
The upper bound comes from Proposition~\ref{erase-threshold}
for the erased innermost disk. In this subsection a one-force bubble
of weight $x$ means the rooted bubble of force $x-2$ in
Definition~\ref{Def of rooted SLE bubble}. 

\begin{figure}[htbp]
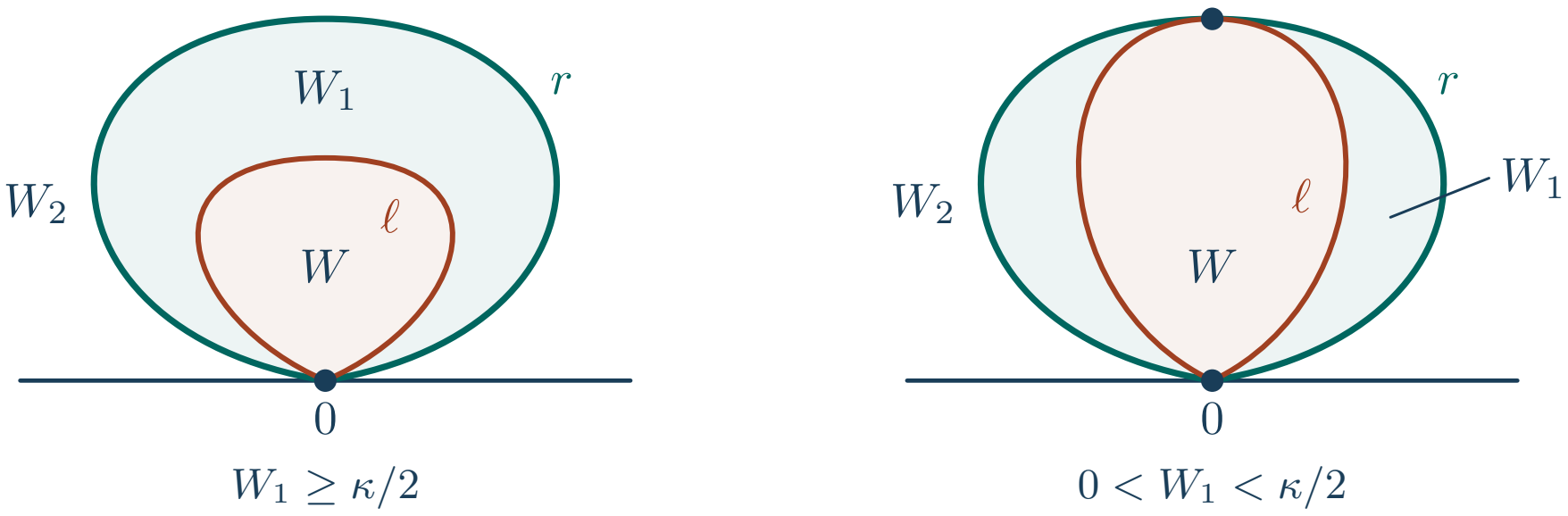

\centering
\nestedfigure
\caption[The two interfaces of a nested welding]{The inner and
outer seams have lengths $\ell$ and $r$. With $W_2\ge\kappa/2$,
the outer loop meets the ambient boundary only at the root.
The middle layer is connected on the left. On the right, an
additional contact illustrates how it separates into beads.}
\label{fig:Conj_multi_bubble}
\end{figure}

\begin{Prop}[Two nested interfaces]\label{nested-interfaces}
For $W_1,W_2>0$ put $S=W_1+W_2$.
A uniform embedding of a welding of \eqref{eqn:weld three disks}
with root zero is given by the following two steps.
\begin{enumerate}
\item Draw the field and inner loop from \eqref{dependent-law}
with weights $(W,S)$, using Theorem~\ref{Main welding theorem}
at exterior weight $S$ when $W=2$.
\item In each exterior component of the inner loop draw an independent
chordal $\sle_\kappa(W_1-2;W_2-2)$ between its two ends with the
middle layer on the left. Concatenate as in
Proposition~\ref{thin-extension} to obtain the outer loop. The chord
kernel conditional on the inner loop and field depends only on
the inner loop.
\end{enumerate}
For $W=2$ the joint curve factor is independent of the field.
For $W>2$ the joint law in this construction cannot factor as the
boundary field of charge $\beta_{W+2S}$ times a measure on the two
curves.
\end{Prop}
\begin{proof}
First keep the bulk mark, replacing $\qd_{0,1}$ in
\eqref{eqn:weld three disks} by $\qd_{1,1}$ with the same charges.
Cut out the marked inner disk by the pinned theorem for $(W,S)$
or its ordinary version. Cut the resulting exterior by
Theorem~\ref{Disk welding theorem}, bead by bead if necessary.
At the second cut we retain the kernel of the marked inner
disk at length $\ell$. This length is determined by the side of
the exterior adjacent to the first loop. Reversing the end order where necessary gives
precisely the marked triple. The geometry and the matching at
contacts follow as in Propositions~\ref{conj:cond_gen_SLE_bubble} and~\ref{thin-extension}.
Multiply by inverse \emph{innermost} area and erase. Neither the
weight nor the re-embedding changes the chord kernel. This proves
the construction, with the ordinary disk constant absorbed for $W=2$.
The triple is $\sigma$-finite by the same finite-set argument as in
Proposition~\ref{dependent-cut}, starting with the middle disk and
the two kernels at its two side lengths. Thus one may disintegrate
as there. For $W>2$ projecting away the chord would contradict
Proposition~\ref{no-product} for $(W,S)$ if the indicated product
held. For $W=2$ independence follows directly from the first step.
\end{proof}

\paragraph{Conditioning in the other order.}
There is also a reverse description for all $W_1,W_2>0$.
In this order the point to be erased is sampled in the
\emph{innermost} disk. Its area is generally different from the
area enclosed by the outer loop.
Set $T=W+2W_1$, let $(N_2,K_G)$ be the measure and harmonic
normalization of \eqref{weighted-pins} for $(T,W_2)$, and put
$b=\beta_{W+2S}$. For $q\in G=D_{\eta_O}(0)$ write
$P_G^q$ for the image by $\psi_q$ of the pinned curve for $(W,W_1)$,
using the pinned one-force bubble at $W_1$ when $W=2$. The joint
law, in the order field, outer loop, inner loop, is proportional to
\begin{equation}\label{nested-reverse}
 F_b(d\phi)\,N_2(d\eta_O)
 \int_G K_G(q)^{1-\Delta_{\beta_T}}\,
 \frac{P_G^q(d\eta_I)\,\mu_\phi(d^2q)}
      {\mu_\phi(D_{\eta_I}(0))}.
\end{equation}
In particular the outer marginal with its field is obtained by
averaging the reciprocal area against $P_G^q$ inside this integral.

To prove this, first keep the point at $i$. At $W=2$ the reverse
description of the curves is Lemma~\ref{reverse-cut} with $w=W_1$.
At $W>2$ expose the auxiliary one-force bubble of weight
$w+S$, $w=(W-2)/2$, used to generate the inner loop. In its
exterior we have exactly the two ordered chords for the three
weights $(w,W_1,W_2)$ of the coupling in Proposition~\ref{collapse},
independently in every component. Indeed, given the left chord
the right one has forces $(W_1-2;W_2-2)$ independently in each
right component. In the opposite order the right chord has forces
$(w+W_1-2;W_2-2)$ and the left one has forces $(w-2;W_1-2)$
independently in each left component
\cite[Theorem 1.5 and Figure 1.20]{MSinteract}. The component
orders and residual contacts coincide by the construction of
Proposition~\ref{thin-extension}.

Consequently the outer loop has the pinned law for $(T,W_2)$.
Given it, the auxiliary loop in the chart of its interior is
the pinned one-force bubble of weight $w+W_1$ by
Lemma~\ref{reverse-cut}. The conditional left chords in its
exterior then give precisely $P_G^i$. The ambient field is
independent of all the curves in this pinned construction.
Apply the marked Haar substitution of \eqref{dependent-law} to
the outer loop and use the reciprocal area of the \emph{inner}
loop. This gives \eqref{nested-reverse}, even when erasing the
outer mark using the outer area alone would fail the threshold
at $T$. The formula is a measure identity. A Loewner driving
equation for the marginal outer trace remains to be found.

\newcommand{\cyclebreak}{\Needspace{19\baselineskip}}
\ifdefined\ThesisRevision
\section{A disk decorated by a self-avoiding bubble}
\else
\subsection{A disk decorated by a self-avoiding bubble}
\fi
\label{sec:conj on scaling limits}
Gluing two entire disk boundaries gives a sphere
\cite[Theorem 1.1]{SLEloopviawelding}. The discrete counterpart
converges in a window of loop lengths \cite[Theorem 1.2]{SLEloopviawelding}.
Gwynne and Miller also discuss gluing boundary arcs
\cite[paragraph after Theorem 1.5]{GMdisks}. Here one disk
contributes its whole boundary and the other a proper arc.
Identifying both ends of that arc creates the root on the remaining
boundary. We derive the weights by counting rooted maps and then
prove metric convergence, including at this vertex. The integer $n$ below is a scaling parameter.
We let the perimeter grow on the scale $\sqrt n$ and leave the
number of faces random.

\paragraph{Rooting and size conventions.}
Use planar quadrangulations with a simple boundary, up to
orientation-preserving equivalence. The size $f$ counts inner
quadrangular faces. A boundary root is a vertex with the next
boundary edge determined by the orientation. Take $j,k\ge2$.
The outside disk has perimeter $2(j+k)$, starting at one endpoint
of a specified arc of $2k$ successive edges. The inside disk has
perimeter $2k$ and one boundary root. Glue in opposite boundary
orders, starting at the two roots. The result has perimeter $2j$
and a simple cycle of $2k$ edges meeting the boundary at exactly
one vertex. Root the cycle there and traverse it with its interior
on a specified side. See Figure~\ref{fig:cycle-root} for the
identification of the three marked vertices.

\begin{figure}[htbp]
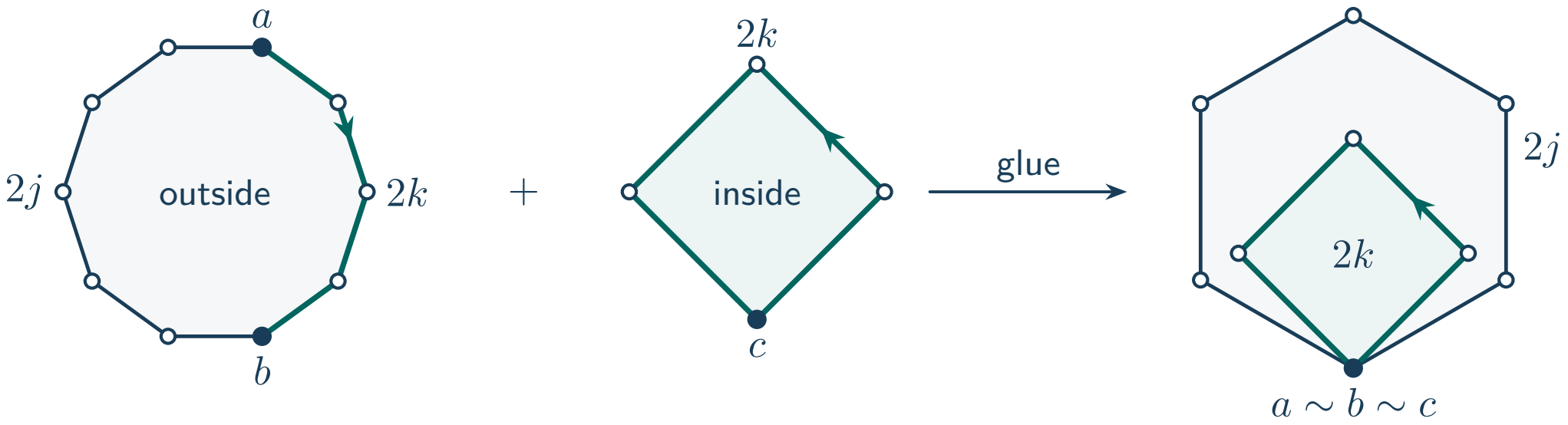

\centering\cyclefigure
\caption[Creating the common vertex of the cycle and boundary]{The
boundary edges for $j=3$, $k=2$. Match the $2k$ edges from $a$ to
$b$ to one full turn from $c$, in the indicated directions.
The three marked vertices become a single root. The $2j$ free
edges form the remaining boundary. Interior edges are omitted.}
\label{fig:cycle-root}
\end{figure}

This is a bijection. Cutting along the cycle separates its interior
and splits the outside corner at the common vertex into the two
ends of the arc. All other vertices on the cycle have one copy
on each disk. The marked corners prescribe the two boundary roots
uniquely. Conversely the gluing identifies no other vertices within
either disk, and the two arc endpoints have the same bipartite
color. The simple boundaries give the stated intersection and
the faces are preserved. Parallel edges are allowed. In particular
the two cut roots leave no cyclic shift to choose. The lower
cutoffs avoid conventions about the one-edge disk.

\begin{Prop}[The perimeter factors]\label{disk-count}
Put $g=9/2$, $c_0=2/(9\sqrt{3\pi})$. Giving each cut disk of
perimeter $2p$ weight $12^{-f}g^{-p}$ gives each glued object weight
\begin{equation}\label{bubble-weights}
 12^{-f}g^{-j-2k}
   =12^{-f}g^{-\#\partial/2}g^{-\#\eta},
\end{equation}
where $\#\partial$ and $\#\eta$ count edges. For a fixed $k$ the
normalization to probability is finite. If $k/\sqrt n\to\ell>0$,
the free half-perimeter $j/\sqrt n$ has limiting density
\begin{equation}\label{free-density}
 \tfrac32\ell^{3/2}(\ell+x)^{-5/2}\,dx,\qquad x>0.
\end{equation}
On compact seam intervals in $(0,\infty)$ the pushforward of
$n^{3/2}$ times \eqref{bubble-weights} by $k/\sqrt n$ converges
weakly to $\tfrac23 c_0^2\ell^{-4}\,d\ell$.
\end{Prop}
\begin{proof}
By \cite[(5)]{CCwalk}, the total weight of a rooted disk is
\[
 z_p=g^{-p}\sum_{\mathrm{perimeter}=2p}12^{-f}
     =2(4/27)^p\frac{(3p-3)!}{p!(2p-1)!}
     \sim c_0 p^{-5/2}.
\]
In particular $g$ is forced by cancellation of exponential growth.
The second arc endpoint is fixed by the first and $k$. The bijection
therefore gives the product $z_{j+k}z_k$, and no factor $1/(2j)$.
An extra uniformly sampled edge on the remaining boundary would
give that factor for the additionally marked object. Summing that
edge out would remove it. If size instead counts interior vertices
$v=f-p+1$ on a cut disk, the same weight is
$12\cdot12^{-v}54^{-p}$. Interchanging these size conventions at
variable perimeter changes the law exponentially.

As a check on the perimeter convention, the two factors in
vertex units contribute $54^{-(j+k)}54^{-k}=54^{-j-2k}$.
Both the exterior boundary and the cycle therefore carry weight.

Write $s_k=\sum_{j\ge2}z_{j+k}$. Integral comparison gives
$s_k\sim(2/3)c_0 k^{-3/2}$. At fixed $k$ the free half-perimeter
has probabilities $z_{j+k}/s_k$. Riemann summation gives
\eqref{free-density}, with the tail beyond $j>Rk$ bounded by
$C(1+R)^{-3/2}$. The mass at $k$ is $z_k s_k\sim
(2/3)c_0^2 k^{-4}$. The mesh in $\ell$ is $n^{-1/2}$, giving
the asserted exponent and constant. Omitting the free-boundary
factor altogether would multiply the summands at fixed $k$ by
$g^j$. Even an additional division by $2j$ would then leave
infinite mass. Conversely any extra factor $a^j$, $0<a<1$,
makes $j$ tight by comparison with a geometric series.
\end{proof}

\paragraph{The metric and its limiting law.}
As $n\to\infty$, use metric graphs, with edge distance $2^{-1/2}n^{-1/4}$,
vertex mass $\deg(v)/(18n)$ and seam traversal time
$1/(2\sqrt n)$ per edge, with linear interpolation. The duration
is retained and the curve is extended constantly outside its
interval. These are the units of \cite[Theorem 1.4]{GMdisks}.
One can equivalently assign mass $2/(9n)$ to each vertex. To see
this, match every inner face to a distinct incident vertex. For any
nonempty collection of $F$ faces consider the graph of their edges
on the sphere, with $V$ vertices, $E$ edges, $c$ components and
$H$ other faces. There are no loops, so $4F+2H\le2E$ and
$V-E+F+H=1+c$. Thus $F\le V$ and Hall's theorem gives the matching.
Move the four corner masses per inner face to its matched vertex,
over at most two edges. Only the $2j$ outer corners and $j+1$
unmatched vertices remain to be compared, giving error
$O((j+1)/n)$ in mass. This vanishes in probability in the regimes
below.

For a free Brownian disk of perimeter $p$ the distance, area and
boundary time factors relative to perimeter one are $\sqrt p,p^2,p$.
For $x\ge0$ and $\ell>0$, take independent free Brownian disks of
perimeters $x+\ell$ and $\ell$, with their boundary paths.
Form the metric quotient by matching an initial arc of length
$\ell$ to the whole second boundary in reverse order. The quotient
distance is the infimum of sums of side distances over finite
chains with zero cost for the prescribed identifications, with
zero distances collapsed. Sum the pushed-forward areas and keep
the seam. Denote this law by $\mathcal B_{x,\ell}$ and its mixture
under \eqref{free-density} by $\mathcal B_\ell$. At $x=0$ we
match both entire boundaries.

We use the Gromov--Hausdorff--Prokhorov--uniform (GHPU) topology
of \cite[Section 1.2.3]{GMdisks}. In a common metric space the compact sets must
be close in Hausdorff distance, the finite area measures in
Prokhorov distance and the parametrized curves in uniform distance.
One takes the infimum of the sum of these distances over common
isometric embeddings. We retain the duration as a separate real
coordinate. In particular, the seam is parametrized by length in
this limit, unlike the curves considered modulo time change in
\eqref{metric on curve}.

\begin{Th}[Scaling limit with a vertex root]
Under\label{disk-metric} the normalized weights \eqref{bubble-weights} with
$k/\sqrt n\to\ell>0$, the decorated disk converges to
$\mathcal B_\ell$ in the GHPU topology with duration. On $a\le k/\sqrt n\le b$, $0<a<b<\infty$,
the finite measures scaled by $n^{3/2}$ converge to
\begin{equation}\label{bubble-window}
 \tfrac23 c_0^2\int_a^b \ell^{-4}\mathcal B_\ell\,d\ell .
\end{equation}
In Brownian units (quantum perimeter and $\sqrt3$ times the
quantum area at $\gamma=\sqrt{8/3}$), $\mathcal B_\ell$ is the
metric law of the ordinary welding
with inputs $\qd_{0,2}(\cdot,\ell)^\#$ and $\qd_{0,1}(\ell)^\#$,
where $\#$ denotes normalization to probability and we use the
scaling versions in $\ell$.
\end{Th}

\begin{proof}
Each finite chain in the limiting quotient can be approximated
in the graphs. Round its switch times to seam indices and join
successive endpoints by shortest paths on the prescribed sides.
Side convergence then bounds any limiting distance from above by
the quotient distance. The difficulty is the reverse
inequality. A discrete shortest path may cross the seam more
and more often as the mesh decreases.

We first approximate short paths away from the root by paths
with a bounded number of crossings. We then follow a limiting
geodesic up to its possible visit to the root. These two steps
identify the limit as a metric quotient. In the last step we
identify that quotient with the LQG metric.

\smallskip\noindent\emph{Control on a compact part of the seam.}
First take deterministic $j/\sqrt n\to x\ge0$. We include $x=0$
for Corollary~\ref{suppressed}. In that case the limiting quotient
matches both entire boundaries, starting at their roots. We adapt
the local argument of \cite[Section 5.2]{GMdisks}. For this part use unscaled
graph distances and index the seam by $t\in[0,1]$, at edge index
$\lfloor 2kt\rfloor$. For a closed interval $J\subset(0,1)$ and
$\varepsilon>0$ there exists $r>0$ such that for any $\delta>0$
there is a finite $N$ with the following property for all sufficiently
large $k$. With probability at least $1-\varepsilon$, every pair
of seam vertices indexed in $J$ at glued distance at most $r\sqrt k$
can be joined by at most $N$ successive one-side paths of total
length at most that distance plus $\delta\sqrt k$. Paths can
switch sides at the seam. No assertion of this form at the root
is needed.

Here are details of the localization. Enlarge $J$ twice to closed
intervals $J\subset\operatorname{int}K\subset K\subset
\operatorname{int}I\subset I\subset(0,1)$.
Figure~\ref{fig:seam-chain} shows the role of these intervals.

\begin{figure}[htbp]
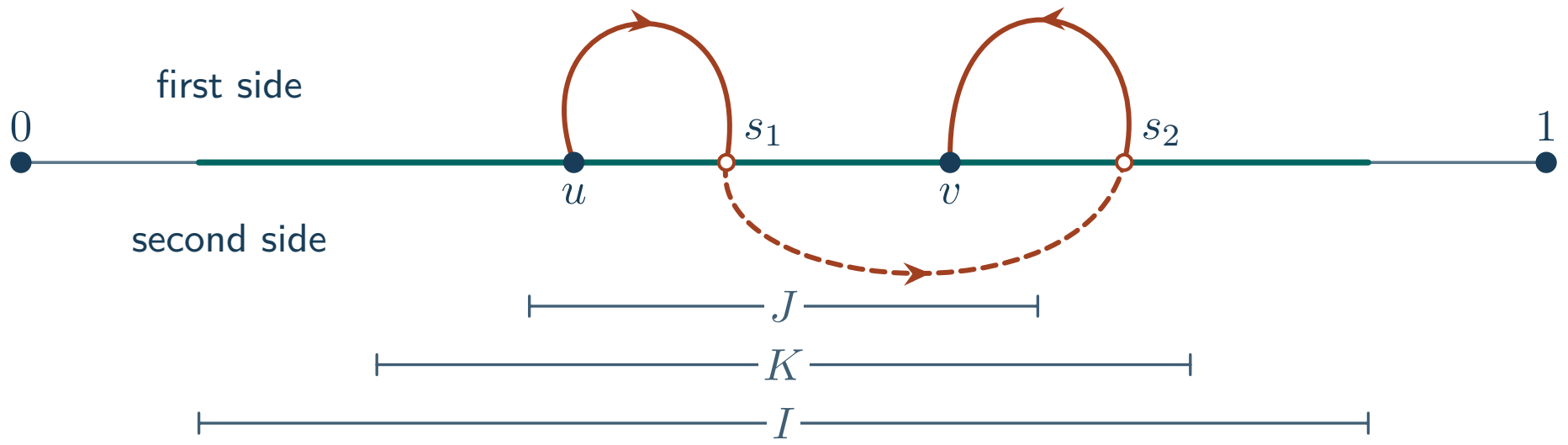

\centering\chainfigure
\caption[Short paths away from the root]{Unroll the seam at
the root, represented by both $0$ and $1$. Even with $u,v\in J$,
a path switching sides at $s_1,s_2$ can leave $J$. We explore
around $K$ and keep boundary indices in $I$. On the separation
event a sufficiently short path from $J$ cannot visit the seam
outside $K$.}
\label{fig:seam-chain}
\end{figure}

Compare separately
on each side with a uniform infinite half-plane quadrangulation
with simple boundary, lining up the edge indices. Outside an event
of arbitrarily small probability, the graph neighborhoods of the
$K$ arcs out to distance $h\sqrt k$ for some $h>0$, with the
boundary indices they meet, have joint law dominated by a fixed
multiple $C$ of the corresponding law for two independent half-planes.
We retain only observations whose boundary indices lie in $I$.

\smallskip\noindent\emph{Comparison of finite and infinite maps.}
We spell out the comparison in \cite[Lemmas 3.6, 4.2 and 5.8]{GMdisks}.
For either half-perimeter $p=k$ or $p=j+k$, choose a target edge
next to the start of the seam, with an arc of at least $ck$ edges
around it disjoint from $I$. This is possible even for $x=0$
since $I$ stays away from both endpoints. Rerooting at that edge
is a deterministic boundary shift and preserves the Boltzmann law.

By \cite[Theorem 1.4]{GMdisks} and simplicity of the limiting
boundary, the distance from $K$ to the boundary outside $I$ exceeds
$2h\sqrt k+4$ with probability arbitrarily close to one for small
$h$. Indeed these closed sets of boundary times stay separated
on the perimeter circle. Peel by layers from $K$ toward the target
to radius $\lceil h\sqrt k\rceil+1$. Stop on reaching the protected
arc and discard that history. Also discard histories in which
the neighborhood meets the boundary outside $I$. By the filled-ball
inclusions in \cite[(4.3)]{GMdisks}, the extra layer reveals every
edge incident to a vertex within $h\sqrt k$ of $K$. Every path of
length at most $h\sqrt k$ starting in $K$ is therefore visible,
so both tests are measurable at the stop. On the distance event
both tests pass. Filling holes preserves the protected arc because it is
connected to the target outside the larger ball.

Cut the boundary indexing at the target edge. Place the other
$2p-1$ edges on the boundary line of the infinite map, with
protected edges at both ends of this block. Under the event $F_p$
of \cite[Definition 3.5]{GMdisks} the block and one closing edge
bound a Boltzmann disk of perimeter $2p$. Use the closing edge
as target. Peeling by layers selects only initial edges of $K$ or
edges on the explored frontier. Thus, under $F_p$, both explorations
agree until the first time $I_p$ the infinite cluster takes an edge
outside the block. A successful stop precedes $I_p$, since the
protected arc still separates the cluster from the closing edge.
Retain the filled holes and boundary indices. We restrict the law
given $F_p$ to successful histories, keeping its mass.
If the remaining perimeter is $2p'$, the net boundary
change is $2(p'-p)$. By \cite[(3.15)]{GMdisks}, the density on
successful histories relative to the infinite exploration is
\[
 54^{-(p'-p)}\frac{Z(2p')}{Z(2p)}
   =\frac{z_{p'}}{z_p}\le C(c,x/\ell).
\]
Here $Z(2p)$ denotes the numerical expression in
\cite[(1.1)]{GMdisks}. For $p\ge2$ that expression is
$12^{p-1}g^p z_p$ by \cite[(5)]{CCwalk}. The convention matters here. The proof of
\cite[Lemma 2.8, (2.12)]{GMdisks} weights by $12^{-f}$ and
then by $12^{-v}$ up to a perimeter factor, since the number
of interior vertices is $v=f-p+1$. We use this law throughout,
including in Theorem 1.4 of that paper. The phrase \emph{interior
edges} in its arXiv v2, Section 1.2.1, would give $2f-p$
in the exponent and is incompatible with both (1.1) and (2.12). The bound follows from $2p'\ge ck$, $p\asymp k$ and
$z_m\asymp m^{-5/2}$. One may first sum over successes by a
fixed number of steps and then let that bound increase. Restricting the observation to the indexed
neighborhood preserves the domination. The two bounds multiply
by independence.

Translate the infinite boundary indices to align the starts of
the seams, reversing one orientation. These deterministic changes
preserve the half-plane law by the uniform rooting and reflection
symmetry of the finite maps defining it. Extend the successful
finite observations to
two infinite maps by the infinite conditional law given those
observations. On this subprobability the extended maps have density
at most $C$ relative to independent half-planes. Glue their entire
boundary lines. In this infinite gluing the distance between the
indices in $J$ and those in $I\setminus\operatorname{int}K$ exceeds
$4r\sqrt k$ with probability as close to one as desired for small
$r<h/4$. This follows from \cite[Theorem 1.2]{GMwalk} by uniform
convergence of the distance functions along compact time intervals
and simplicity of the limiting two-sided curve. A fixed deterministic
change of scale of time or distance makes no difference here.
Choose the failure probability smaller than $\varepsilon/(4C)$.
On this event paths of length at most $3r\sqrt k$ from $J$ transfer
in either direction. Indeed, up to the first seam visit outside
$K$, each segment from a seam vertex stays in the observed
neighborhood on its side. A first exit along the seam would have
its index in $I$ and contradict the separation in the infinite
map. This also rules out reaching the identified endpoints by
a single side path.

\smallskip\noindent\emph{From a fixed pair to all pairs.}
We give a finite-chain argument for the infinite gluing, related
to \cite[Lemma 5.6]{GMdisks}. Fix two times in $J$. Measure distance
in units of $\sqrt k$ and use index $\lfloor 2kt\rfloor$ for
$t\in\mathbb R$ after aligning the boundary orientations.
Let $D_k$ be the glued distance between the two vertices.
Take increasing finite grids $T_m$ containing both times, with
union dense in $\mathbb R$. Give each pair of grid times the
smaller of its two side distances as edge cost. The shortest
grid cost $C_{k,m}$ satisfies $D_k\le C_{k,m}$ and is realized
by at most $|T_m|-1$ one-side paths.

On two independent Brownian half-planes define $C_m$ and $D$
analogously, using the full metric quotient for $D$. Use the
same deterministic scale in both limits. Indeed taking the size
parameter $\lfloor9k^2/2\rfloor$ in the following references gives
asymptotically $2k$ edges per unit time and distance factor
$1/\sqrt{2k}$, so multiply their limiting distances by $\sqrt2$.
For fixed $m$, $C_{k,m}\Rightarrow C_m$ by independence,
\cite[Theorem 1.12]{GMhalf} and continuity of a finite minimum.
Separately $D_k\Rightarrow D$ by \cite[Theorem 1.2]{GMwalk}.
Moreover $C_m\downarrow D$ almost surely, since every finite
quotient chain can be approximated at its switch times by grid
points, by continuity of the two boundary paths.

For $\zeta,R>0$ put $b_R(s)=s\wedge(R+\zeta)$. Then
\[
 \zeta\,\mathbb P(C_{k,m}>D_k+\zeta,\ D_k\le R)
 \le \mathbb E b_R(C_{k,m})-\mathbb E b_R(D_k).
\]
The right side tends to zero on taking first $k\to\infty$ and
then $m\to\infty$. Tightness of $D_k$ removes $R$. Thus an
arbitrarily small error and failure probability are possible with
a fixed number of paths. This uses only the two marginal limits.

Choose the net first, so that every point of $J$ is within
$\min(r,\delta)\sqrt k/10$ of its net representative in one
finite side, except on an event of probability below
$\varepsilon/4$. This follows from tightness of the single-disk
boundary paths. For $\zeta<\min(r,\delta)/10$ take a common grid so that
the sum of the failure probabilities over the finite net pairs
is below $\varepsilon/(4C)$. For an original pair at distance
at most $r\sqrt k$ its finite net distance is at most
$1.2r\sqrt k$. The net geodesic transfers to the infinite map,
where the grid path thus costs at most $1.3r\sqrt k$ and transfers
back. Joining the endpoints to the net adds two paths and costs
at most four times the net error including the change of distances. Taking the initial neighborhood
failure probability below $\varepsilon/4$ proves the claim.

\smallskip\noindent\emph{Passage to the quotient and the root.}
On the disjoint union of the two limiting Brownian disks denote
the quotient pseudometric by $d_Q$. Pass to a joint subsequential
limit of both sides and the pullbacks of the rescaled glued
distances. Such limits exist. Indeed the side spaces are tight by
\cite[Theorem 1.4]{GMdisks}, and the distances are bounded by the
sum of the diameters and are $1$-Lipschitz in either endpoint on
each side. More explicitly, mark countable dense samples on each
side, including the boundary paths at rational times. One can use
independent samples from normalized area, which has full support.
For each accuracy the first sufficiently many samples form nets
with probability arbitrarily close to one by side convergence.
Extract the joint distance arrays by diagonal tightness and use a
Skorokhod coupling. Finite net approximation then extends the
limiting distances continuously to both disks. Equivalently use
common compact realizations for the converging marked sides and
extend the distance functions from each pair of sides by the
Lipschitz extension formula. This gives uniform convergence along
converging endpoints. The limiting pseudometric $d'$ has
$d'\le d_Q$ by the side bounds and prescribed identifications.
Its quotient is geodesic as a compact limit of length spaces.
The seam converges uniformly and the measures converge to the sum
of the pushed-forward measures by side convergence. At gluing the
degree sum counts the seam edges twice instead of once, an error
of total mass $4k/(18n)$ tending to zero.

For each $J$ the localization also gives positive limiting
$d'$-distance from $J$ to the endpoint, almost surely. Indeed the
short paths above cannot exit $K$, with arbitrarily high probability
for some positive radius. Moreover, almost surely there is a positive
radius on $J$ below which the two seam distances $d'$ and $d_Q$
agree. To see this, fix $\varepsilon$ and its radius $r$, taking
half that radius in the limit and converting from $\sqrt k$ to
metric units. For each fixed $\delta$ the events giving the
bounded-switch claim occur infinitely often with probability at
least $1-\varepsilon$. On that event, for any such limiting pair
pass to convergent subsequences of the at most $N$ switch times
and side choices. Side distances bound the costs of the resulting
chain from above by $d'$ plus the rescaled error. This works for
all pairs since the events were uniform. Let $\delta$ decrease
to zero. The limiting distance inequalities with decreasing errors
are nested, so the same probability bound holds for equality.
Let $\varepsilon$ decrease to zero and exhaust $(0,1)$ by countably
many $J$.

Off the seam the distance to the seam is exactly the corresponding
side distance, and distances shorter than the cost of reaching it
are local side distances. These assertions follow by first contact
in the finite graphs and uniform convergence. Hence a zero of $d'$
between different points can occur only on the seam, where the
preceding paragraph shows that it is also a zero of $d_Q$. Indeed a seam point with parameter in $(0,1)$ has positive
$d'$-distance from the root. Two such parameters lie in a common
compact interval $J\subset(0,1)$, so if their $d'$-distance is
zero the local equality on $J$ applies. Thus the continuous map from the compact $d_Q$
quotient to the $d'$ quotient is bijective and hence a homeomorphism.

\smallskip\noindent\emph{Passage through the root.}
On any compact portion of a
$d'$-geodesic avoiding the root, all its seam visits have indices
in a single such $J$, by continuity at the endpoints. Subdivide
into segments shorter than the equality radius there. Between the
first and last seam visit of a segment use the equality on $J$.
Before and after these visits use local side distances, passing
to the endpoints by continuity. A segment without visits uses
only local side distances. Summing yields $d_Q\le d'$ along this
portion. A nonconstant geodesic parametrized by distance visits the
root at most once. Approach that time from either side and use
continuity in the common topology. This proves $d'=d_Q$ everywhere
and identifies every subsequential limit.

\smallskip\noindent\emph{Mixing the free perimeter.}
This proves convergence along every deterministic sequence with
$x\ge0$ and $\ell>0$. Given $k$ the sides
are independent Boltzmann disks conditional on $j$. Couple the
random free half-perimeter using \eqref{free-density} and apply
the deterministic conclusion to bounded continuous tests by
dominated convergence. The same argument with the normalized
seam distribution on $[a,b]$ from Proposition~\ref{disk-count}
gives \eqref{bubble-window} after restoring its mass.

\smallskip\noindent\emph{Identification with the conformal welding.}
We specify the units in Theorem~\ref{disk-metric}. Keep quantum
boundary length unchanged. For a disk of perimeter $p$, a typical
area mark weights its law by the area $A$ in our field convention.
Under the normalized marked law, $A$ is inverse gamma with shape
$1/2$ and scale $p^2/(2\sqrt3)$ by
\cite[Definition 2.10 and Theorems 3.4 and 1.2]{FZZ} at
$\gamma=\sqrt{8/3}$ and $\alpha=\gamma$. Removing the bias multiplies
the density by $1/A$ before normalization, raising the shape to
$3/2$. Thus $A_{\rm Br}=\sqrt3\,A$ has the free Brownian disk
density $p^3 e^{-p^2/(2a)}\,da/(\sqrt{2\pi}\,a^{5/2})$ at $a>0$
\cite[Section 1.2.2]{GMdisks}. Boundary marks leave this conditional
area law unchanged.

Fix the distance normalization of
\cite[Corollary 1.5(i)]{MSBrownianII}, using
\cite[Corollary 1.4]{GMunique} to identify the LQG metric up to this
constant. The fixed-area, fixed-perimeter identification including
the boundary measure is recalled in \cite[Section 3.1, before
Definition 3.1]{GMmetric}. Mix it using the free density above.
A length-typical starting point and the chosen orientation give the
boundary path. At $\kappa=8/3$
the perimeter density of the unmarked disk is proportional to
$p^{-7/2}$ by \cite[Lemma 2.4]{SLEloopviawelding}. One length
mark gives $p^{-5/2}$. With two ordered length marks, integrate
the first around the boundary and use the second arc length as
coordinate for the second mark. The density in the two arc lengths
$x,\ell$ is therefore proportional to $(x+\ell)^{-5/2}$. This
gives exactly \eqref{free-density} at fixed $\ell$ and, on
multiplying by the inner law, the $\ell^{-4}$ in
\eqref{bubble-window}. The two marked disks at given lengths have
the boundary paths and matching used above.

We include the local argument identifying the two metrics, since
the seam has a boundary endpoint. By Theorem~\ref{Main welding theorem}
the uniformly embedded law at $W=2$ is proportional to
$F_{\beta_6}\otimes m_0$ with ordinary $\sle_{8/3}$ bubbles.
Take the intrinsic LQG length metric $d_h$ in the open half-plane
and its completion. By locality and conformal covariance the metrics
of the two open sides are its internal metrics there
\cite[Definition 1.1 (II--IV) and proof of Theorem 1.3 in Section 3.2]{GMcoord}.
These results apply to fixed domains and maps. Conditioning on
the independent curve fixes the side charts. Work first on relatively compact patches away from the
root, where the field is a GFF plus a continuous function, then
exhaust the sides by such patches and take internal path lengths.
Their completions are the two closed quantum disks, with their
prime end topologies. The side inclusions are contractions into
the ambient completion and agree along the open seam by continuity
of the ambient metric in the interior. They also agree at the root.
Both ends of the open seam tend to the same point in the closed
inner disk, so the two exterior ends have the same image. It follows
that the quotient maps contractively onto the ambient completion,
by compactness and density.

\smallskip\noindent\emph{Transferring short chains from a wedge.}
To prove the opposite inequality we couple the fields on a patch
and use the same interface. Stop the bubble as in the proof of
Lemma~\ref{root-geometry}. At force zero, conditional on the
prefix, the remaining curve is ordinary chordal $\sle_{8/3}$,
independent of the field. Map the remaining domain to $\mathbb H$
with tip zero and target infinity. Fix an interior ball $B$ with
a slightly larger concentric ball compactly contained in the domain.
Dilate the chart so the larger ball maps into the unit half-disk.
We compare fields in these common coordinates.

On $B$, modulo constants, the ambient field law is absolutely
continuous with respect to that of a weight-four wedge. Indeed on
the unit half-disk the circle average embedding of the wedge is
a free-boundary GFF with a logarithmic term
\cite[Section 2.2]{HMmetric}. On the larger ball each Gaussian
part modulo constants is a zero-boundary GFF plus an independent
harmonic function by the Markov property. The deterministic shifts,
including any pullback of $\log|\cdot|_+$, have locally finite
Dirichlet energy. Conditional on the harmonic part, cut off the
shifts and harmonic function to equal their original values on
$B$ and vanish near the larger boundary. Gaussian translation
gives equivalence of the restrictions modulo constants. We may
work at a fixed ambient zero mode and integrate it afterwards.

Sample an auxiliary wedge by its regular conditional law given
its restriction to $B$ modulo constants, using the observed
restriction as input. Such a kernel exists on distribution spaces,
where subtracting a smooth average fixes the constant. The wedge
marginal is absolutely continuous with respect to the original
wedge law, and the tail is still independent of it. Use this
tail as its interface. By \cite[Theorem 1.5]{GMmetric} the wedge
metric is the quotient of the two weight-two side metrics.
Rescale all three wedge metrics by the same factor to account for
the additive constant on $B$. By locality, Weyl scaling and the
coordinate rule, internal path lengths in $B$ now agree with
the ambient ones. The same holds on the open sides by
\cite[Lemma 2.3]{GMmetric}, conditioning on the curve. The sides
correspond since the chart cuts along the same oriented tail
and $B$ avoids the prefix.

Fix a seam point $z\in B$. Choose $a>0$ so both ambient and
rescaled wedge balls of radius $5a$ about $z$ lie inside $B$.
For endpoints within $a$ of $z$ in both metrics, the two
distances agree. Each is at most $2a$ and paths leaving $B$
cost at least $4a$. In the wedge take a finite quotient chain
of cost below $3a$ approximating this common distance. Each
switch is within $4a$ of $z$ since side distances dominate
wedge distance. Approximate each link by paths on its open side,
approaching its specified ends in the side completion. These paths
stay in $B$ for sufficiently small errors, by the same distance
bound applied to all preceding links and the current path.
Transfer them to the corresponding open disk side. By continuity
in the closed side charts the disk distance between the link ends
is at most the limiting path cost. At each switch the two ends
are identified in $d_Q$. Summing and letting the errors tend to
zero gives $d_Q\le d_h$ locally at $z$. This works simultaneously
throughout $B$. Countably many rational balls and stopped prefixes
cover the open seam.

Consequently $d_Q$ is bounded above locally by ambient path cost
at every point in $\mathbb H$, trivially so away from the seam.
Subdivide any compact path there into these neighborhoods and take
the infimum over paths. This gives $d_Q\le d_h$ on the open domain,
hence equality on completion by density. Area adds because an
independent area field gives zero mass to the area-null seam by
the local first moment and exhaustion. Proposition~\ref{seam-match}
identifies the parametrization. The conclusion descends from uniform
embeddings by invariance, or by restricting the averaging coordinate
to a set of finite positive Haar mass. It holds for almost every
seam length by disintegration and for each $\ell>0$ by scaling
a unit representative. Equivalently choose one good length and
obtain all kernels by rescaling from it.
\end{proof}

Formula~\eqref{bubble-window} concerns finite measures on metric
surfaces with a recorded loop. An unrestricted Haar coordinate
would add infinite mass even on a compact interval of seam lengths.
The boundary and rooting conventions in \eqref{bubble-weights}
are essential to both assertions.

\begin{Cor}[Excess boundary suppression]\label{suppressed}
At fixed $k/\sqrt n\to\ell>0$, replacing the outside disk weight
by $12^{-f}54^{-2\#\partial}$ and normalizing gives convergence
in GHPU with duration to $\mathcal B_{0,\ell}$. Its area law differs from that of
$\mathcal B_\ell$.
\end{Cor}
\begin{proof}
Here $\#\partial=2(j+k)$ on the outside disk. Relative to
\eqref{bubble-weights} this adds $(g/54^4)^j$ up to a constant
depending on $k$. The weight on the inside perimeter cancels in
normalization. Hence $j$ is tight by Proposition~\ref{disk-count}.
Thus $j/\sqrt n\to0$ in probability. The two conditional disk
laws are unchanged. Apply the deterministic argument of
Theorem~\ref{disk-metric} at $x=0$ and mix over $j$ as there.
The free arc shrinks to one point by uniform convergence of
the boundary paths, giving the full-boundary quotient of
\cite[Theorem 1.5]{GMdisks} after rescaling by $\ell$ in perimeter.
In particular the total area converges to
$\ell^2(A_1+A_2)$ for independent unit-perimeter free Brownian
disk areas $A_1,A_2$. Gluing changes the mass by $o(1)$.
Under $\mathcal B_\ell$ the area instead has law
$(\ell+X)^2 A_1+\ell^2 A_2$, with independent $X$ of density
\eqref{free-density}. This is strictly larger in the displayed
coupling, so the bounded continuous test $A\mapsto e^{-A}$ of total
mass separates the limits.
\end{proof}

\providecommand{\cyclebreak}{}
\cyclebreak
\begin{Cor}[A cycle sharing one boundary edge]\label{one-edge}
Suppose the cycle meets the boundary in exactly its root edge and
the two ends of that edge. Count cycles from that edge with the
same orientation convention. For perimeter $2j$ and cycle length
$2k$ use weight
\[
                         12^{-f}g^{-(j+2k-1)} .
\]
Then the two limits of Theorem~\ref{disk-metric} hold with the same
constants. In particular, on any larger class containing these
objects the weights $(2j)^{-1}12^{-f}54^{-2k}$ have infinite total
mass even at a single $k\ge2$.
\end{Cor}
\begin{proof}
Leave one edge of the inside disk free and glue the other $2k-1$
to an arc of the same length on a disk of perimeter $2(j+k-1)$.
The outside free arc has $2j-1$ edges. Cutting back along the
nonboundary cycle edges recovers the two rooted disks. Hence the
mass is $z_k z_{j+k-1}$. Shifting $j$ by one does not change any
of the Riemann sums. For fixed $k$, omitting the free factor
produces a tail proportional to $g^j z_{j+k-1}/(2j)$ even with
the displayed division by $2j$, proving divergence.

On compact seam intervals in $(0,1)$ the indices change by at
most one, so the same neighborhood and bounded-crossing estimates
apply. The unglued edge has vanishing duration and diameter.
Its endpoints therefore give a single limiting root, with the
same quotient identifications and the same geodesic argument
away from the root. The mass correction is $2(2k-1)/(18n)=o(1)$.
\end{proof}

\end{mainf}
\begin{bibliof}
\setlength{\bibsep}{.86\baselineskip}
\renewcommand{\bibfont}{\raggedright\interlinepenalty=10000}
\bibliography{bibliography}
\end{bibliof}
\end{document}